\documentclass[10pt,a4paper]{article}

\usepackage[leqno]{amsmath}
\usepackage{amsfonts,amssymb,amsthm,mathtools,mathrsfs,enumerate}
\usepackage{booktabs,tabularx,xcolor}
\usepackage{hyperref}

\usepackage{geometry}
\allowdisplaybreaks[4]
\newcommand{\ms}{\medskip}
\newcommand{\no}{\noindent}
\newtheoremstyle{thry}
{}      
{}      
{\sl}   
{}      
{\bf}   
{.}     
{.5em}  
{}      
\theoremstyle{thry}
\newtheorem{theorem}{Theorem}[section]
\newtheorem{proposition}[theorem]{Proposition}
\newtheorem{corollary}[theorem]{Corollary}
\newtheorem{lemma}[theorem]{Lemma}

\def\ns{\noalign{\smallskip} }

\def\ds{\displaystyle}

\theoremstyle{definition}
\newtheorem{definition}[theorem]{Definition}
\newtheorem{remark}[theorem]{Remark}
\newtheorem{example}[theorem]{Example}

\def\punct{}
\newtheoremstyle{dotless}{}{}{\rm}{}{\bf}{\punct}{.5em}{}
\theoremstyle{dotless}
\newtheorem{taggedassumptionx}{}
\newcommand{\hypanchor}[1]{%
\raisebox{1.15em}[0pt][0pt]{\hypertarget{ass.#1}{}}}
\newenvironment{taggedassumption}[1]
{\renewcommand\thetaggedassumptionx{\textbf{(#1)}}%
\taggedassumptionx\leavevmode
\llap{\hypanchor{#1}\hspace{3.25em}}\ignorespaces}
{\endtaggedassumptionx}
\newcommand{\weakitem}[2]{\par\smallskip\no\hypanchor{#1}\textbf{(#1) #2.}}
\DeclareRobustCommand{\hypref}[1]{\hyperlink{ass.#1}{\textbf{(#1)}}}

\makeatletter

\@addtoreset{equation}{section}

\makeatother

\newcommand{\R}{\mathbb R}
\newcommand{\E}{\mathbb E}
\newcommand{\Prob}{\mathcal P}
\newcommand{\LL}{\mathcal L}
\newcommand{\FF}{\mathcal F}
\newcommand{\TV}{\mathrm{TV}}
\newcommand{\supp}{\operatorname{supp}}
\newcommand{\argmin}{\operatorname*{arg\,min}}
\newcommand{\law}{\operatorname{Law}}
\newcommand{\dlink}[2]{\href{https://doi.org/#1}{#2}}
\DeclareRobustCommand{\prooflink}[2]{\hyperlink{proof.#1}{#2}}
\DeclareRobustCommand{\proofanchor}[1]{\hypertarget{proof.#1}{}}
\newcommand{\BB}{\mathcal B}
\newcommand{\BUC}{\mathrm{BUC}}
\newcommand{\diam}{\operatorname{diam}}
\newcommand{\pr}{\mathbb P}
\newcommand{\diag}{\mathrm{diag}}
\newcommand{\pp}{\partial}
\newcommand{\proj}{\operatorname{proj}}

\newcommand{\D}{\mathsf D}
\newcommand{\PP}{\mathcal P}
\newcommand{\X}{\mathsf X}
\newcommand{\Y}{\mathsf Y}
\newcommand{\HS}{\mathrm{HS}}
\newcommand{\uc}{{\mathrm{uloc}}}
\newcommand{\cN}{\mathcal N}
\newcommand{\cK}{\mathcal K}
\newcommand{\prf}[1]{\leavevmode\proofanchor{#1}\textbf{Proof of Theorem~\ref{#1}.}\enspace}
\newcommand{\step}[1]{\par\smallskip\no\textit{#1.}\enspace}
\newcommand{\stopprf}{\hfill$\blacksquare$\par}
\newcommand{\Ka}{\mathcal K}
\newcommand{\Rs}{\mathscr S}
\newcommand{\Graph}{\mathscr G}
\hypersetup{pdftitle={Well-Posedness of Degenerate Equilibrium Hamilton-Jacobi-Bellman Equations},
pdfauthor={Qi L\"u, Bowen Ma, Hanxiao Wang},
pdfsubject={Non-exponential discounting with controlled and possibly singular covariance},
pdfkeywords={equilibrium HJB, set-valued solutions, time inconsistency, controlled diffusion, non-exponential discounting},
colorlinks=true,linkcolor=black,citecolor=black,urlcolor=black,pdfborder={0 0 0},bookmarksnumbered=true}
\begin{document}
\title{\bf Well-Posedness of Degenerate Equilibrium\\
Hamilton--Jacobi--Bellman Equations}
\author{Qi L\"u\thanks{School of Mathematics, Sichuan University,
Chengdu 610064, China. Email: \texttt{lu@scu.edu.cn}.}
\qquad Bowen Ma\thanks{School of Mathematical Sciences, Chengdu
University of Technology, Chengdu 610059, China.
Email: \texttt{albertmabowen@gmail.com}.}
\qquad Hanxiao Wang\thanks{School of Mathematical Sciences, Shenzhen
University, Shenzhen 518060, China. Email: \texttt{hxwang@szu.edu.cn}.}}
\date{}
\maketitle

\begin{abstract}
This paper studies the equilibrium Hamilton-Jacobi-Bellman equation for a time-inconsistent stochastic optimal control problem with non-exponential discounting, where the diffusion coefficient may be degenerate and may depend on the control. We first show that, even for smooth data and a Hamiltonian uniformly convex in the control, a continuous equilibrium need not exist. This motivates us to introduce a graph solution, which assigns to each initial pair a set of cost profiles; each profile records the cost of a given control as a function of the evaluation time. Under a compact control set, bounded uniformly continuous data, and dynamics uniformly Lipschitz in the state, we establish the existence of a greatest graph solution that contains every other graph solution. If the discount function is continuously differentiable in the evaluation time, single-valued graph solutions are precisely the continuous equilibria. Under this additional assumption, we prove the existence of a continuous equilibrium when the diffusion is locally uniformly elliptic outside a closed set on which both the drift and the diffusion vanish. We also give sufficient conditions for uniqueness and continuous dependence on the data. Finally, we show that a smooth positive normalized discount function common to the running and terminal costs is multiplicative if and only if every admissible choice of the remaining data yields a unique continuous equilibrium on the time triangle.
\end{abstract}

\ms
\no\textbf{Keywords.} Equilibrium HJB equation, non-exponential discounting,
controlled degenerate diffusion, set-valued solution, occupation measure.

\ms
\no\textbf{AMS subject classifications.} 93E20, 49L12, 35K65, 60H10, 91A13.

\section{Introduction}\label{sec:intro}
Let $0<T<\infty$. For any initial pair
$(t,x)\in[0,T]\times\R^{n}$, consider the control system
\begin{equation}\label{eq:SDE}
\left\{\begin{aligned}
dX(s)&=b(s,X(s),u(s))\,ds+\sigma(s,X(s),u(s))\,dW(s),
                &&s\in[t,T],\\
X(t)&=x .
\end{aligned}\right.
\end{equation}
Here $W(\cdot)$ is an $m$-dimensional Brownian motion with respect to a
filtration $\mathbb F^0$ on a probability space. The control
$u(\cdot)$ belongs to the set $\mathcal U[t,T]$ of all $U$-valued
$\mathbb F^0$-progressively measurable processes on $[t,T]$.
For $u\in U$ and a smooth function $\varphi$, set
\[
Q(s,x,u)=\sigma(s,x,u)\sigma(s,x,u)^\top,\qquad
\LL^u\varphi(s,x)=b(s,x,u)\cdot D_x\varphi+\tfrac12 Q(s,x,u):D_x^2\varphi .
\]
We use the Frobenius inner product $Q:P=\operatorname{tr}(Q^\top P)$
and the associated norm. We denote by $\mathbb S^n$ the real symmetric
$n\times n$ matrices ordered by positive semidefiniteness and by $I_n$
the identity matrix. Unless otherwise specified, $C$ denotes a generic
positive constant.

For $0\le\tau\le t$, the cost functional is given by
\begin{equation}\label{eq:product}
J(\tau;t,x;u(\cdot))=
\E_{t,x}\!\left[\int_t^T\lambda(\tau,s)f^0(s,X(s),u(s))\,ds
                     +\lambda(\tau,T)H_0(X(T))\right].
\end{equation}
Here $\E_{t,x}$ denotes expectation given the initial state $x$ at
time $t$, and $\tau$
is the evaluation time. For a given control $u(\cdot)$, we call
the function $p(\tau)=J(\tau;t,x;u(\cdot))$, $0\le\tau\le t$, its
\emph{cost profile}. The decision maker at $t$ compares the
values $p(t)$, whereas the decision maker at $\tau<t$ evaluates
the same control by $p(\tau)$. The running cost $f^0$ and the
terminal cost $H_0$ are independent of $\tau$. For a stationary
discount $\lambda(\tau,s)=D(s-\tau)$, two examples of interest are
\begin{equation}\label{eq:economic}
D_{\rm h}(s-\tau)=\frac{1}{1+\beta(s-\tau)},\qquad
D_{\rm m}(s-\tau)=\theta e^{-r_1(s-\tau)}+(1-\theta)e^{-r_2(s-\tau)},
\end{equation}
with $\beta>0$, $0<\theta<1$ and $0\le r_1<r_2$. We allow
general positive $\lambda(\tau,s)$ with $\lambda(s,s)=1$.

For $\tau<t<s$ we have
$D_{\rm h}(s-\tau)>D_{\rm h}(t-\tau)D_{\rm h}(s-t)$.
Thus a control optimal at $\tau$ may cease to be optimal at $t$.
To deal with this time inconsistency, we regard the decision makers
at different times as players in a game. Each player may change
the control on a short interval, keeping the strategies of the
subsequent players unchanged.

The equilibrium Hamilton--Jacobi--Bellman (HJB) equation for this
game was studied under uniform ellipticity in \cite{LMW}.
\emph{If the controlled diffusion is allowed to degenerate, in what
sense is the equation well-posed?}

\weakitem{A1}{Dynamics}
$(U,\mathbf d_U)$ is a nonempty compact metric space. The functions
$(b,\sigma):[0,T]\times\R^{n}\times U\to\R^{n}\times\R^{n\times m}$
are bounded and uniformly continuous, with
\[
\sup_{(s,u)\in[0,T]\times U}\bigl[|b(s,x,u)-b(s,y,u)|+
    |\sigma(s,x,u)-\sigma(s,y,u)|\bigr]\le K|x-y| .
\]
\weakitem{A2}{Costs}
$f^0\in\BUC([0,T]\times\R^{n}\times U;\R)$, $H_0\in\BUC(\R^{n};\R)$ and
$\lambda\in C(\{0\le\tau\le s\le T\};\R)$, with the positivity
and normalization above. Here $\BUC(S;E)$ denotes the space of bounded uniformly
continuous maps from $S$ to $E$.
\weakitem{A3}{Differentiability in the evaluation time}
$\partial_\tau\lambda$ exists in the interior and extends
continuously to the closed triangle.

\smallskip
We impose \hypref{A1}--\hypref{A2} throughout and assume \hypref{A3}
whenever we differentiate in $\tau$. To compare profiles with different
initial times, we extend $\lambda$ continuously to $[0,T]^2$, keeping
$\partial_\tau\lambda$ continuous under \hypref{A3}.
For smooth data we take a smooth extension. Only the values of a
profile on $[0,t]$ enter the control problem at $(t,x)$.
Write $\X=C([0,T];\R)$ with the sup norm, or $\X=C^1([0,T];\R)$
with $\|p\|_\X=\|p\|_\infty+\|p'\|_\infty$ under \hypref{A3}.
For vector-, matrix- and product-valued profiles, $\|\cdot\|_\X$ uses
the Euclidean, Frobenius and Euclidean product norms, respectively.
Write $\|\cdot\|_{\infty,\X}$ for the supremum of this norm over
the remaining variables. Set
\begin{equation}\label{eq:dateclass}
F(s,x,u)(\tau)=\lambda(\tau,s)f^0(s,x,u),\qquad
h(x)(\tau)=\lambda(\tau,T)H_0(x).
\end{equation}
Thus $F(s,x,u)(s)=f^0(s,x,u)$. A prime on a profile denotes
differentiation in $\tau$. Let $\Prob(U)$ denote the set of
probability measures on $U$. For $\nu\in\Prob(U)$ set
\[
(b^\nu,Q^\nu,f^{0,\nu},F^\nu)(s,x)
=\int_U(b,Q,f^0,F)(s,x,u)\,\nu(du).
\]
The operator $\LL^\nu$ has drift $b^\nu$ and covariance $Q^\nu$.

For a continuation field $\mathbf V$ with values in $\X$, write
\[
\Theta(\tau,s,x)=\mathbf V(s,x)(\tau),\qquad V(s,x)=\Theta(s,s,x),
\qquad q_{\mathbf V}(s,x)=\Theta_\tau(s,s,x)
\]
whenever the derivative exists. For a smooth field, the
equilibrium HJB equation takes the form
\begin{equation}\label{eq:ehjb}
\left\{\begin{aligned}
&\Theta_s(\tau,s,x)+\LL^\pi\Theta(\tau,s,x)+F^\pi(s,x)(\tau)=0,\\
&\Theta(\tau,T,x)=h(x)(\tau),\\
&\supp\pi(s,x)\subset
   \argmin_{u\in U}\bigl[\LL^{u} V(s,x)+f^0(s,x,u)\bigr].
\end{aligned}\right.
\end{equation}
Here $\pi$ is a relaxed feedback. In $\LL^\pi$ and $F^\pi$ we take
$\nu=\pi(s,x)\in\Prob(U)$. The symbol $\Theta_s$ denotes the
derivative in the second time variable with $\tau\in[0,T]$ fixed.
Since $V_s(s,x)=\Theta_s(s,s,x)+\Theta_\tau(s,s,x)$, we obtain
\begin{equation}\label{eq:scalar}
\left\{\begin{aligned}
&V_s(s,x)+\min_{u\in U}\bigl[\LL^{u} V(s,x)+f^0(s,x,u)\bigr]=q_{\mathbf V}(s,x),\\
&V(T,x)=H_0(x).
\end{aligned}\right.
\end{equation}
For a given $q_{\mathbf V}$, \eqref{eq:scalar} is an ordinary Bellman
equation. However, $q_{\mathbf V}$ itself depends on the solution of
\eqref{eq:ehjb}. Moreover, the minimizing control in
\eqref{eq:scalar} determines the leading coefficients of
\emph{all} the equations in \eqref{eq:ehjb}.

The first difficulty is existence. In the example of
Theorem~\ref{thm:border}(i), the data are smooth and the Hamiltonian
is uniformly convex in the control. For each prescribed gradient
and Hessian, its minimizer is unique.
Nevertheless, two controls minimizing the cost at the same
initial pair $(t,x)$ give different costs at some earlier time
$\tau<t$. As the initial state approaches $x$ along a line, the two one-sided
limits of $p(t)$ agree, whereas those of $p(\tau)$ differ.
Thus there is no continuous equilibrium. Our starting
point is to retain the limiting cost profiles at each initial
pair.

\subsection{Graph solutions and continuous equilibria}\label{sec:def}
Fix $t\le r\le T$. We use the uniform topology on the state path
space $C([t,r];\R^n)$ and the narrow topology on the space
$\mathcal V_{t,r}$ of finite nonnegative Borel measures on
$[t,r]\times U$ with time marginal~$ds$. A $\Prob(U)$-valued relaxed
control $\rho(\cdot)$ defines a random measure $M^\rho(ds,du)=\rho(s,du)\,ds$
in $\mathcal V_{t,r}$. Thus $M^\rho(I\times D)=\int_I\rho(s,D)\,ds$
for Borel sets $I\subseteq[t,r]$ and $D\subseteq U$.

An ordinary control $u(\cdot)\in\mathcal U[t,T]$ in \eqref{eq:SDE}
gives $\rho(s)=\delta_{u(s)}$ on $[t,r]$. For rapidly oscillating controls,
the weak limit of the associated measures need not be induced
by an ordinary control. We average the drift $b$, covariance $Q$
and running cost $f^0$ against $\rho(s)$.
Under a feedback $\pi$, $\rho(s)=\pi(s,X(s))$.

For an ordinary control, $\LL^{\rho(s)}=\LL^{u(s)}$ and
It\^o's formula gives the martingale property below. In the weak
formulation of \eqref{eq:SDE} we work with the joint law $\pr$ of
$(X,M^\rho)$ on $C([t,r];\R^n)\times\mathcal V_{t,r}$.
Let $\PP_{t,x}^r$ denote the set of all such laws under which $X$
is continuous, $X(t)=x$ and, for any $\psi\in C_c^\infty(\R^n;\R)$,
the process
\[
\psi(X(v))-\psi(x)-
   \int_t^v[\LL^{\rho(s)}\psi](s,X(s))\,ds,\qquad t\le v\le r,
\]
is a martingale for the raw filtration $\mathbb F=\{\FF_v\}_{t\le v\le r}$
generated by the state and the control measure up to $v$.
Initial randomization is allowed. We write $\E^{\pr}$ for expectation under $\pr$.

To compare controls on $[t,r]$, we fix $\phi\in C_b(\R^n;\X)$.
Here $\phi(y)(\tau)$ is the cost from $(r,y)$ to $T$ evaluated
at $\tau$. For $\pr\in\PP_{t,x}^r$, define the operator
$B_{t,r}^{\pr}[\cdot](x):C_b(\R^n;\X)\to\X$ by
\begin{equation}\label{eq:continue}
\big(B_{t,r}^{\pr}[\phi](x)\big)(\tau)
=\E^{\pr}\!\left[\int_t^r\lambda(\tau,s)f^{0,\rho(s)}(s,X(s))\,ds
             +\phi(X(r))(\tau)\right],\qquad \tau\in[0,T].
\end{equation}
For $\pr\in\PP_{t,x}^T$, set $p_{\pr}=B_{t,T}^{\pr}[h](x)$.
If $\pr$ is induced by an ordinary control $u(\cdot)$, we recover
\eqref{eq:product}, that is, $p_{\pr}(\tau)=J(\tau;t,x;u(\cdot))$
for $0\le\tau\le t$. For a continuation field
$w\in C_b([0,T]\times\R^n;\X)$, we take $\phi=w(r,\cdot)$.
In particular, the continuation cost at $r$ for the player at $t$
is $w(r,X(r))(t)$.

Let $\mathbf V\in C_b^{1,2}([0,T]\times\R^n;\X)$ and suppose that
$\pr\in\PP_{t,x}^r$ uses the feedback $\pi$. Taking
$\phi=\mathbf V(r,\cdot)$ in \eqref{eq:continue} gives
$\phi(y)(\tau)=\Theta(\tau,r,y)$. By It\^o's formula with $\tau$ fixed,
\[
\big(B_{t,r}^{\pr}[\mathbf V(r,\cdot)](x)\big)(\tau)-\Theta(\tau,t,x)
=\E^{\pr}\!\int_t^r\big[(\Theta_s+\LL^\pi\Theta)(\tau,s,X(s))
          +F^\pi(s,X(s))(\tau)\big]\,ds.
\]
Thus the first equation in \eqref{eq:ehjb} gives
$\mathbf V(t,x)=B_{t,r}^{\pr}[\mathbf V(r,\cdot)](x)$. This integral identity
makes sense for bounded continuous $\mathbf V$. The minimization condition
on $\pi$ is imposed separately.

To approximate the game, we compare controls on short random
intervals. We take as decision times after $t$ the arrivals of
an independent Poisson process of rate $N\ge1$. From any initial
time $t$, the waiting time to the next arrival is exponential
with mean $1/N$.

Given $w$ with $w(T)=h$, the player at $z=(t,x)$ chooses a law
$\pr\in\PP_{t,x}^T$ without knowing the first arrival time $T_1$.
If $T_1\wedge T=r$, we use $\pr$ up to $r$ with continuation
profile $w(r,X(r))$. By \eqref{eq:continue}, the resulting cost profile
is $B_{t,r}^{\pr}[w(r,\cdot)](x)$, where $\pr$ also denotes its
restriction to $[t,r]$. Averaging over $T_1$ with the same law
$\pr$ for all $r$, we obtain
\[
\begin{aligned}
R_N^{\pr}[w](t,x)
&{}\coloneqq\E_{T_1}\!\left[B_{t,T_1\wedge T}^{\pr}[w(T_1\wedge T,\cdot)](x)\right]\\
&=e^{-N(T-t)}p_{\pr}
  +\int_t^T Ne^{-N(r-t)}B_{t,r}^{\pr}[w(r,\cdot)](x)\,dr ,
\end{aligned}
\]
where $\E_{T_1}$ denotes expectation with respect to $T_1$ alone.
The first term corresponds to $T_1\ge T$.
Substituting \eqref{eq:continue} and changing the order of integration, we have
\begin{equation}\label{eq:review}
R_N^{\pr}[w](t,x)=\E^{\pr}\!\left[e^{-N(T-t)}h(X(T))+
\int_t^T e^{-N(s-t)}
   \big(F^{\rho(s)}(s,X(s))+Nw(s,X(s))\big)\,ds\right].
\end{equation}
Here $Ne^{-N(s-t)}$ is the density of the next arrival time.
The running cost at $s$ enters with weight
$e^{-N(T-t)}+\int_s^T Ne^{-N(r-t)}\,dr=e^{-N(s-t)}$,
the probability of no arrival in $(t,s)$.
The discount in the running cost remains $\lambda(\tau,s)$.

Let $\mathbf V\in C_b^{1,2}([0,T]\times\R^n;\X)$ with $\mathbf V(T)=h$.
Take $w=\mathbf V$ in \eqref{eq:review}
and apply It\^o's formula to $e^{-N(s-t)}\Theta(\tau,s,X(s))$.
The two terms involving $N\Theta$ cancel and we obtain
\[
\big(R_N^{\pr}[\mathbf V](t,x)\big)(\tau)-\Theta(\tau,t,x)
=\E^{\pr}\!\int_t^T e^{-N(s-t)}
\big[(\Theta_s+\LL^{\rho(s)}\Theta)(\tau,s,X(s))
   +F^{\rho(s)}(s,X(s))(\tau)\big]\,ds.
\]
If $\pr$ uses the feedback $\pi$, the first equation in \eqref{eq:ehjb}
gives $R_N^{\pr}[\mathbf V](t,x)=\mathbf V(t,x)$ for every $N$.
For $t<T$, take $\rho(s)=\delta_u$ with $u\in U$.
Since $X(s)\to x$ as $s\downarrow t$, $\lambda(t,t)=1$ and
$Ne^{-N(s-t)}\,ds\rightharpoonup\delta_t$ on $[t,T]$, we have
\[
\lim_{N\to\infty}N\big[\big(R_N^{\pr}[\mathbf V](t,x)\big)(t)-V(t,x)\big]
=\Theta_s(t,t,x)+\LL^u V(t,x)+f^0(t,x,u).
\]
The sum of the last two terms is precisely the expression minimized in \eqref{eq:ehjb}.

With $w$ fixed, let $\pr$ vary in \eqref{eq:review}.
Denote by $\Ka_N[w](z)$ the set of all cost profiles
$p=R_N^{\pr}[w](t,x)$ so obtained. The minimum cost for the
player at $t$ is
\[
\min_{\pr\in\PP_{t,x}^T}\big(R_N^{\pr}[w](t,x)\big)(t)
=\min_{p\in\Ka_N[w](z)}p(t).
\]
Two laws attaining this minimum may give different continuation
costs $p(\tau)$ for a player at $\tau<t$. We therefore retain the
whole profile of each minimizing law. To construct continuous
approximations, we also allow nearly minimizing laws and denote
the set of their profiles by $\Rs_{N,\epsilon}[w](z)$. More
precisely, for $\epsilon>0$, let
\begin{equation}\label{eq:setsN}
\begin{aligned}
\Ka_N[w](z)&=\{R_N^{\pr}[w](t,x):\pr\in\PP_{t,x}^T\},\\
\Rs_{N,\epsilon}[w](z)&=
\{p\in\Ka_N[w](z):\,p(t)\le\min_{k\in\Ka_N[w](z)}k(t)
                              +\epsilon(1+|x|)/N\}.
\end{aligned}
\end{equation}
The maps $\pr\mapsto R_N^{\pr}[w](t,x)$ and $p\mapsto p(t)$ are
continuous and affine. Thus both sets are compact and convex by
Lemma~\ref{lem:laws}. We call an element of $\Rs_{N,\epsilon}[w](z)$
an approximate profile. We scale the error at $t$ by the mean time
$1/N$ between arrivals and allow it to grow linearly in $|x|$.

So far the continuation field $w$ has been given. We now seek
$w$ such that, at each $(t,x)$, some nearly minimizing law $\pr$
satisfies $R_N^{\pr}[w](t,x)=w(t,x)$.

\begin{definition}[Approximation]\label{def:approx}
Let $N\ge1$ and $\epsilon>0$. A field $w\in C_b([0,T]\times\R^n;\X)$
with $w(T)=h$ is called an $(N,\epsilon)$ approximation if
\begin{equation}\label{eq:coS}
       w(z)\in\Rs_{N,\epsilon}[w](z)
                   \quad\text{for every } z\in[0,T]\times\R^{n} .
\end{equation}
\end{definition}

By \eqref{eq:setsN}, condition \eqref{eq:coS} means that for each
$z=(t,x)$ there is a law $\pr\in\PP_{t,x}^T$ such that
\[
\left\{\begin{aligned}
w(t,x)&=R_N^{\pr}[w](t,x),\\
w(t,x)(t)&\le
\min_{\widetilde{\pr}\in\PP_{t,x}^T}
\big(R_N^{\widetilde{\pr}}[w](t,x)\big)(t)
+\frac{\epsilon(1+|x|)}{N}.
\end{aligned}\right.
\]
Thus the same law $\pr$ realizes $w(t,x)(\tau)$ for all $\tau$.
Only the minimization at $t$ is approximate, with error $o(1/N)$
locally uniformly in $z$ as $N\to\infty$ and $\epsilon\to0$.

In general, we cannot expect these approximations to converge
locally uniformly to a continuous equilibrium
(Theorem~\ref{thm:border}(i)). We therefore consider all limiting
profiles near each initial pair $z$. For a given continuation $w$,
several laws may be nearly optimal at $t$. We retain all their
profiles and let the initial pair vary to include one-sided limits
at a discontinuity.

\begin{definition}[Graph solution]\label{def:general}
Let $\{w_j\}_{j\ge1}$ be a sequence of $(N_j,\epsilon_j)$ approximations with
\[
N_j\to\infty,\qquad \epsilon_j\to0.
\]
For each $z=(t,x)\in[0,T]\times\R^n$, consider all sequences of
initial pairs $z_j$ and approximate profiles~$p_j$~satisfying
\begin{equation}\label{eq:limgraph}
z_j\to z,\qquad p_j\in\Rs_{N_j,\epsilon_j}[w_j](z_j).
\end{equation}
We denote by $\mathscr C(z)$ the set of all subsequential limits
$p$ in $\X$ of such sequences $\{p_j\}_{j\ge1}$. \mbox{The set-valued map}
\[
\mathscr C:[0,T]\times\R^n\rightrightarrows\X
\]
so obtained is called a \emph{graph solution}, or simply a \emph{solution}.

Notice that the sequence $\{w_j\}_{j\ge1}$ is fixed for the whole
graph, whereas the subsequence may depend on $(z,p)$. In particular,
by \eqref{eq:coS}, we may take $z_j=z$ and $p_j=w_j(z)$. Thus every
subsequential limit of $\{w_j(z)\}_{j\ge1}$ belongs to $\mathscr C(z)$.

Equivalently, writing $\operatorname{Gr}$ for the graph, we can
express the upper limit determined by \eqref{eq:limgraph} as
\[
\operatorname{Gr}(\mathscr C)
=\bigcap_{m=1}^\infty\overline{\bigcup_{j\ge m}
 \operatorname{Gr}\big(\Rs_{N_j,\epsilon_j}[w_j]\big)} .
\]
The closure is taken in $[0,T]\times\R^n\times\X$. In particular,
$\mathscr C$ has a closed graph.

Letting the sequence vary with the data fixed, we set
\[
\Graph(z)=\bigcup_{\mathscr C\ \text{a graph solution}}\mathscr C(z).
\]
A solution $\mathscr C_*$ is called the \emph{greatest graph solution}
if $\mathscr C(z)\subseteq\mathscr C_*(z)$ for every solution $\mathscr C$
and every $z$. Such a solution exists if and only if $\Graph$ itself
can be obtained from a single sequence as in \eqref{eq:limgraph},
in which case $\mathscr C_*=\Graph$.
We say that there is \emph{uniqueness} if $\Graph(z)$ is a singleton
for every $z$.
\end{definition}

\begingroup
\samepage
\begin{definition}[Continuous equilibrium]\leavevmode\label{def:direct}%
A field $\mathbf V\in C_b([0,T]\times\R^n;\X)$ with $\mathbf V(T,\cdot)=h$ is called
a \emph{continuous equilibrium} if the following two conditions hold.
\begin{enumerate}[(i)]
\item There exists a Borel relaxed feedback
\[
\pi:[0,T]\times\R^n\to\Prob(U)
\]
such that, for every initial pair $(t,x)$, there is a law
$\pr^\pi_{t,x}\in\PP_{t,x}^T$ under which
$\rho(s)=\pi(s,X(s))$ for $ds\,d\pr^\pi_{t,x}$-almost every $(s,\omega)$ and
\begin{equation}\label{eq:actual}
\mathbf V(v,X(v))=\E^{\pr^\pi_{t,x}}\!\left[h(X(T))+\int_v^T F^{\rho(s)}(s,X(s))\,ds
                  \,\middle|\,\FF_v\right],\qquad t\le v\le T .
\end{equation}
Thus $\mathbf V(v,X(v))(\tau)$ is the conditional expected cost from $v$
to $T$, evaluated at $\tau$, when the feedback $\pi$ is used.

\item Fix $(t,x)$ with $t<T$. If all players follow $\pi$, the cost
to the player at $t$ under $\pr^\pi_{t,x}$ is
\[
V(t,x)=\mathbf V(t,x)(t).
\]
Suppose that this player changes the control on $[t,t+\delta]$,
where $0<\delta\le T-t$, while the subsequent players continue to
use $\pi$. For any $\pr\in\PP_{t,x}^{t+\delta}$, the resulting cost
to the player at $t$ is, by \eqref{eq:continue},
\[
\begin{aligned}
&\big(B_{t,t+\delta}^{\pr}[\mathbf V(t+\delta,\cdot)](x)\big)(t) =\E^{\pr}\!\left[
\int_t^{t+\delta}\lambda(t,s)f^{0,\rho(s)}(s,X(s))\,ds
+\mathbf V(t+\delta,X(t+\delta))(t)\right].
\end{aligned}
\]
Notice that the continuation cost is still evaluated at $t$.
We require that no such deviation reduce the cost to first order, namely,
\begin{equation}\label{eq:direct}
\liminf_{\delta\downarrow0}\ \inf_{\pr\in\PP_{t,x}^{t+\delta}}
\frac{\big(B_{t,t+\delta}^{\pr}[\mathbf V(t+\delta,\cdot)](x)\big)(t)-V(t,x)}{\delta}\ge0 .
\end{equation}
\end{enumerate}
\end{definition}

By \eqref{eq:actual}, the restriction of $\pr^\pi_{t,x}$ to
$[t,t+\delta]$ gives exactly $V(t,x)$. Thus \eqref{eq:direct} means
that the largest possible reduction in cost by a short deviation
is $o(\delta)$ as $\delta\downarrow0$.

The continuity in Definition~\ref{def:direct} is required of $\mathbf V$.
The feedback $\pi$ need only be Borel measurable. In
Definition~\ref{def:general}, no such feedback is assumed to exist.
The relation between these two notions is given in
Theorem~\ref{thm:existgraph}(ii) below.
\par
\endgroup

\subsection{Main results}\label{sec:basicresults}

\begin{theorem}[\prooflink{thm:existgraph}{Existence and interpretation}]\label{thm:existgraph}
Assume that \hypref{A1}--\hypref{A2} hold.
\begin{enumerate}[(i)]
\item The greatest graph solution $\Graph$ exists and has connected
values. Every graph solution $\mathscr C$ has nonempty compact values
$\mathscr C(t,x)\subseteq\{p_{\pr}:\pr\in\PP_{t,x}^T\}$.
The set $\{p|_{[0,t]}:p\in\Graph(t,x)\}$ is independent of the
extension of $\lambda$ to $[0,T]^2$.

\item Under \hypref{A3}, $\mathbf V$ is a continuous equilibrium if and
only if $z\mapsto\{\mathbf V(z)\}$ is a graph solution. In particular,
every bounded classical solution of \eqref{eq:ehjb} with bounded
derivatives gives a continuous equilibrium.
If $\Graph(z)=\{\mathbf V(z)\}$ for all $z$, all approximate profiles
converge locally uniformly to $\mathbf V$ along every sequence in
Definition~\ref{def:general}.
\end{enumerate}
\end{theorem}

For stability, let the data in \eqref{eq:limgraph} vary with $j$
on fixed spaces, with common bounds and moduli in
\hypref{A1}--\hypref{A3}, including the Lipschitz bound in $x$
for $b$ and $\sigma$. Assume that
\[
\begin{aligned}
(b_j,\sigma_j,f_j^0,H_{0,j})&\longrightarrow(b,\sigma,f^0,H_0)
   &&\text{locally uniformly},\\
(\lambda_j,\partial_\tau\lambda_j)&\longrightarrow
   (\lambda,\partial_\tau\lambda)
   &&\text{uniformly on }[0,T]^2.
\end{aligned}
\]
Let $\Graph^{\mathrm{st}}(z)$ be the set of all subsequential limits
of $p_j$ in $\X$ over such data and approximations.
Here and below $N_j\to\infty$ and $\epsilon_j\to0$.

Let $Z\subseteq\R^n$ be closed and $O=\R^n\setminus Z$. Assume that
\begin{equation}\label{eq:openell}
\begin{gathered}
b(s,z,u)=0,\qquad Q(s,z,u)=0\qquad (s\in[0,T],\ z\in Z,\ u\in U),\\
\inf_{s\in[0,T],\,y\in K,\,u\in U}\lambda_{\min}(Q(s,y,u))>0
         \quad\text{for each nonempty compact }K\subset O .
\end{gathered}
\end{equation}

\begin{theorem}[\prooflink{thm:open}{Existence of a continuous equilibrium}]\label{thm:open}
Under \hypref{A1}--\hypref{A3} and \eqref{eq:openell}, a continuous
equilibrium exists and, for every $(t,x)\in[0,T]\times\R^n$,
\begin{equation}\label{eq:openrepresentation}
\Graph^{\mathrm{st}}(t,x)=\Graph(t,x)=
    \{\mathbf V(t,x):\mathbf V\text{ is a continuous equilibrium}\}.
\end{equation}
Every sequence of approximations has a subsequence along which all
approximate profiles converge locally uniformly to a continuous
equilibrium. For varying data as above, \eqref{eq:openell} is required
only in the limit. For $z\in Z$, every continuous equilibrium satisfies
$\mathbf V(t,z)=\mathbf V_Z(t,z)=\Theta_Z(\cdot,t,z)$, where
\begin{equation}\label{eq:zeroU}
\Theta_Z(\tau,t,z)=h(z)(\tau)+
   \int_t^T\lambda(\tau,s)\min_{u\in U} f^0(s,z,u)\,ds .
\end{equation}
\end{theorem}

\begin{remark}\leavevmode\label{rem:open}%
Theorem~\ref{thm:open} requires no convexity in $u$ or prescribed
rate of degeneracy at $Z$.
\end{remark}

\begin{taggedassumption}{H1}
There is a bounded nonnegative Lipschitz function $\ell$ on $\R^n$
such that, for some $0<\kappa\le K$,
\begin{equation}\label{eq:elldynamics}
b(s,x,u)=\ell(x)\,\bar b(s,x,u),\qquad Q(s,x,u)=\ell(x)^2\bar Q(s,x,u),\qquad
   \kappa I_n\le\bar Q(s,x,u)\le K I_n .
\end{equation}
The normalized coefficients $\bar b,\bar Q$ are bounded and
Lipschitz in $(s,x)$ uniformly in $u$, and continuous in $u$.
The data $f^0,H_0,\lambda$ have smooth bounded extensions with
bounded derivatives in time and state, uniformly in $u$.

For $\zeta=(p,P)\in\R^n\times\mathbb S^n$, let
\begin{equation}\label{eq:scaledselector}
\mathcal M(s,x,\zeta)=\argmin_{u\in U}
\bigl[\bar b(s,x,u)\cdot p+\tfrac12\bar Q(s,x,u):P+f^0(s,x,u)\bigr].
\end{equation}
Assume that there is a map $D_*$ such that for each $R<\infty$
there exists $L_R$ satisfying
\begin{equation}\label{eq:mincoeff}
\begin{cases}
\{(\bar b(s,x,u),\bar Q(s,x,u),f^0(s,x,u)):u\in\mathcal M(s,x,\zeta)\}=\{D_*(s,x,\zeta)\},\\
\ns\ds |D_*(s,x,\zeta)-D_*(s',x',\zeta')|
\le L_R(|s-s'|+|x-x'|+|\zeta-\zeta'|),\qquad |\zeta|,|\zeta'|\le R .
\end{cases}
\end{equation}
\end{taggedassumption}

The assumptions of Theorem~\ref{thm:slice} imply those of
Theorem~\ref{thm:open}, since \eqref{eq:elldynamics} gives
\eqref{eq:openell} with $Z=\{x\in\R^n:\ell(x)=0\}$.

\begin{theorem}[\prooflink{thm:slice}{Uniqueness and stability}]\label{thm:slice}
Under \hypref{A1}--\hypref{A3} and \hypref{H1}, there is a unique
continuous equilibrium $\mathbf V$, and
\[
\Graph^{\mathrm{st}}(t,x)=\Graph(t,x)=\{\mathbf V(t,x)\},
  \qquad (t,x)\in[0,T]\times\R^n .
\]
For varying data as above, all approximate profiles converge locally
uniformly to $\mathbf V$ along the whole sequence if the limit satisfies
\hypref{H1}.

On $\{\ell>0\}$, $\mathbf V$ is a classical solution of \eqref{eq:ehjb}.
Set $V(s,x)=\mathbf V(s,x)(s)$. Under any law $\pr$ realizing $\mathbf V$ as in
\eqref{eq:actual}, we have $ds\,d\pr$-a.e., with $x=X(s)$,
\begin{equation}\label{eq:scaledfeedback}
\supp\rho(s)\subseteq
\begin{cases}
\mathcal M\big(s,x,(\ell(x)D_xV(s,x),\ell(x)^2D_x^2V(s,x))\big),
 &\ell(x)>0,\\
\ds\argmin_{u\in U} f^0(s,x,u), &\ell(x)=0 .
\end{cases}
\end{equation}
\end{theorem}

\begin{example}\leavevmode\label{ex:sine}%
For either discount in \eqref{eq:economic}, take $n=1$, $L,\mu_f>0$,
$\epsilon\in\R$ and
\begin{equation}\label{eq:sine}
U=[0,1],\enspace b=0,\enspace \sigma(s,x,u)=\sin x\sqrt{1+Lu},\enspace
f^0(s,x,u)=\tfrac{\mu_f}2(u-1/2)^2,\enspace H_0(x)=\epsilon\cos x .
\end{equation}
Here $\ell(x)=|\sin x|$, $\bar b=0$, $\bar Q=1+Lu$ and
$\mathcal M(s,x,(p,P))=\{\proj_{[0,1]}(1/2-LP/(2\mu_f))\}$.
The minimizer is Lipschitz in $P$, so Theorem~\ref{thm:slice}
applies for every $L>0$.
\end{example}

\medskip
\begingroup
\samepage
By Theorem~\ref{thm:border}(ii), a smooth positive normalized discount
$\lambda$ yields a unique continuous equilibrium on $0\le\tau\le t\le T$
for \emph{every} model \eqref{eq:product} under
\hypref{A1}--\hypref{A2} if and only if
\[
\lambda(t,r)=\lambda(t,s)\lambda(s,r)
             \qquad(0\le t\le s\le r\le T).
\]
If this identity fails, a smooth one-dimensional model can have
two classical solutions with distinct current values.
\par
\endgroup

\medskip\no\textbf{Related work.}\enspace
Yong \cite{Yong} introduced the equilibrium HJB equation by means
of a sequence of multi-person differential games. In proving
well-posedness, he assumed that the diffusion coefficient is
independent of the control. This assumption also enters the
well-posedness results for recursive costs by Wei, Yong and Yu
\cite{WYY} and for stochastic switching systems by Mei and Yong
\cite{MY}. Under the same restriction, Wang and Yong \cite{WY}
treated costs given by backward stochastic Volterra integral
equations, and Wang, Yong and Zhou \cite{WYZ} studied control
problems for forward--backward stochastic differential equations.
For an extended HJB system and a verification theorem,
see Bj\"ork, Khapko and Murgoci \cite{BKM}.

Lei and Pun \cite{LPJ,LP} studied fully nonlinear nonlocal
parabolic equations. For the equilibrium HJB equation, they
proved local well-posedness with controlled diffusion and global
well-posedness for a class of quasilinear equations with
uncontrolled diffusion \cite[Proposition~5.1]{LP}. See also
\cite[Theorem~4.2]{LP} for a continuation criterion and
\cite{LPG} for related systems arising in stochastic differential
games.

For the fully nonlinear equilibrium HJB equation with control
in the diffusion, L\"u, Ma and Wang \cite{LMW} proved existence
and uniqueness of a classical solution on any finite time
interval under uniform ellipticity and suitable regularity
assumptions. In the present paper the controlled diffusion
may degenerate.

For relaxed equilibria of time-inconsistent Markov decision
processes, see \cite{BHWZ}. Wang, Yu, Zhang and Zhou \cite{WYZZ}
obtained existence by vanishing entropy regularization for a
model with uncontrolled diffusion. In \eqref{eq:review} the
maturity is fixed and the decision times are randomized.
For maturity randomization in stochastic control, see \cite{BKT}.

Our formulation is also motivated by the use of forward
equations and sets of attainable values in mean field games
\cite{CGPT,IZ} and by the set-valued HJB equations in \cite{IZH}.
Here the components of a profile correspond to different
evaluation times of the same decision maker. The requirement
that all components be realized by one state-control law
leads to \eqref{eq:coS} and the family of scalar viscosity
inequalities in Section~\ref{sec:intrinsic}.

\subsection{Main ideas of the proofs}\label{sec:strategy}
The player at $t$ minimizes $p(t)$. How can we determine $p(\tau)$ for all $\tau<t$?\par\nopagebreak[4]

For fixed $N$ and $\epsilon$, we choose nearly minimizing laws
continuously in $(t,x)$ and obtain an $(N,\epsilon)$ approximation
$w$ by a contraction argument. Concatenation at successive decision
times realizes each approximate profile by a single law. Compactness
in $\tau$ and a diagonal argument yield $\Graph$ without spatial
equicontinuity.

Assume \hypref{A3}. For each $(N,\epsilon)$ approximation $w$, we use
a single scalar control problem. For $q\in C_b([0,T]\times\R^n;\R)$ set
\begin{equation}\label{eq:qcost}
\begin{cases}
\ds J_q(\pr) =\E^{\pr} \left[H_0(X(T))+
\int_t^T\big(f^{0,\rho(s)}(s,X(s))-q(s,X(s))\big)\,ds\right],\\[4pt]
B_q(t,x) =\min_{\pr\in\PP_{t,x}^T}J_q(\pr).
\end{cases}
\end{equation}
Let $\pr$ be a concatenated law realizing $p\in\Rs_{N,\epsilon}[w](t,x)$.
With $q_w(s,y)=\left.\partial_\tau[w(s,y)](\tau)\right|_{\tau=s}$,
Lemma~\ref{lem:nearclock} gives
\begin{equation}\label{eq:preview}
p=p_{\pr},\qquad p(t)=J_{q_w}(\pr)+o(1),\qquad
J_{q_w}(\pr)=B_{q_w}(t,x)+o(1)
\end{equation}
as $N\to\infty$ and $\epsilon\to0$, locally uniformly in $(t,x)$.
The term $q_w$ arises from the change of evaluation time.
When we sum the local comparisons at successive decision times
$r<s$, the continuation at $y=X(s)$ contributes
\[
w(s,y)(r)-w(s,y)(s)=-\int_r^s\partial_\tau[w(s,y)](\tau)\,d\tau.
\]
Averaging over the arrival times gives $-q_w$ in
\eqref{eq:qcost} up to a vanishing error.

Under \eqref{eq:openell}, local ellipticity controls the oscillation
of the profiles off $Z$. On $Z$ the state is fixed and the excess
running cost controls the error in the whole profile. These estimates
give a continuous subsequential limit $\mathbf V$. Passing to the limit in
\eqref{eq:preview} yields $V=B_{q_{\mathbf V}}$. We then construct one feedback
for all evaluation times and verify \eqref{eq:direct}.

Under \hypref{H1}, the change of variables $y=x+\ell(x)\xi$ restores
uniform ellipticity on a fixed ball for $\ell(x)>0$. Comparing the
minimizing triples on successive short intervals backwards from $T$
yields uniqueness.

\smallskip
Section~\ref{sec:main} gives further results,
Sections~\ref{sec:basic}--\ref{sec:estimates} the proofs,
and Section~\ref{sec:limits} counterexamples.

\section{Further Results and Applications}\label{sec:main}
Throughout this section assume \hypref{A1}--\hypref{A3}.
We first record two consequences of the definition which refer
only to the original coefficients. We then give alternative
conditions for identifying the graph and examples showing
where the conclusions fail.

\subsection{Criteria for graph solutions and uniqueness}\label{sec:intrinsic}
For $\pr\in\PP_{t,x}^r$, let $\mu_s$ be the law of $X(s)$ under
$\pr$. Its expected state-action occupation measure $\gamma$ is given by
\[
\int_{[t,r]\times\R^n\times U}\phi(s,y,u)\,d\gamma
=\E^{\pr}\!\int_t^r\!\int_U\phi(s,X(s),u)\,\rho(s,du)\,ds
\]
for every bounded Borel function $\phi$.
Equivalently, with $\Prob(\R^{n})$ carrying the narrow topology,
\begin{equation}\label{eq:FP}
\begin{aligned}
& \mu_t=\delta_x,\quad \mu\in C([t,r];\Prob(\R^n)), \quad 
\gamma(ds,dy,U) =ds\,\mu_s(dy),\\ 
& \langle\phi(v),\mu_v\rangle-\phi(t,x)
=\int_{[t,v]\times\R^n\times U}(\partial_s+\LL^u)\phi(s,y)\,d\gamma
\end{aligned}
\end{equation}
for $t\le v\le r$ and $\phi\in C_b^{1,2}([t,r]\times\R^n;\R)$.
Write $M_\gamma(ds,dy)=ds\,\mu_s(dy)$. For $r=T$, set
\[
\begin{cases}
\ds p_\gamma =\langle h,\mu_T\rangle+
         \int_{[t,T]\times\R^n\times U}F(s,y,u)\,d\gamma,\\
\ns\ds J_q(\gamma) =\langle H_0,\mu_T\rangle+
         \int_{[t,T]\times\R^n\times U}\bigl[f^0(s,y,u)-q(s,y)\bigr]\,d\gamma .
\end{cases}
\]
The pair $(\mu,\gamma)$ will often be denoted by $\gamma$, since
continuity fixes $\mu$ including its endpoints. In these costs at $(t,x)$,
$\gamma$ ranges over the set $\mathcal A_{t,x}$ of feasible
forward pairs from $(t,x)$ to $T$.
For $\pr\in\PP_{t,x}^T$ and its forward pair $\gamma\in\mathcal A_{t,x}$
we have $p_{\pr}=p_\gamma$ and $J_q(\pr)=J_q(\gamma)$.

Let $\mathscr C$ be a closed graph with nonempty fibres in a common
compact subset of $\X$ and terminal value $\{h\}$.
A label $k$ attached to $(s,y)$ must belong to $\mathscr C(s,y)$.
For $0\le\psi\in C^1([0,T];\R)$ set
\[
D_\psi(s,k)=-\psi'(s)k(s)-\psi(s)k'(s).
\]
The following two tests will be used also on graphs for which
an approximating sequence has not been specified.

\step{Forward test}
For each $p\in \mathscr C(t,x)$ require a feasible pair to $T$ with
a labelled occupation $\widehat\gamma(ds,dy,du,dk)$ projecting
to $\gamma$. At every $r\in(t,T]$ there must be a labelled
endpoint law $\xi(r)$ projecting to $\mu_r$ such that
\begin{equation}\label{eq:Bprofile}
p=\int_{[t,r]\times\R^n\times U} F(s,y,u)\,d\gamma
   +\int_{\R^n\times\X} k\,\xi(r,dy,dk) .
\end{equation}
For any competing pair to $r$, require a labelled occupation
$\varpi$ and endpoint $\xi$ with those projections, simultaneously
for all $\psi$, satisfying
\begin{equation}\label{eq:wdev}
\begin{aligned}
\psi(t)p(t)\le &\psi(r)\int_{\R^n\times\X} k(r)\,\xi(dy,dk) +\int_{[t,r]\times\R^n\times U\times\X}
    \bigl[\psi(s)f^0(s,y,u)+D_\psi(s,k)\bigr]\,d\varpi .
\end{aligned}
\end{equation}
For the chosen pair require equality with $\widehat\gamma|_{[t,r]},\xi(r)$.
The same label occurs in both terms of $D_\psi$.

\step{Viscosity test}
For $j\in\X^*$ and $k\in\X$, write $\langle j,k\rangle=j(k)$.
We apply $j$ to $\X$-valued functions pointwise, e.g.,
$j(F)(s,y,u)=\langle j,F(s,y,u)\rangle$.
For a scalar function $g=g(s,y,u)$, set
\[
\mathfrak F_g[v](s,y)=-v_s(s,y)-\min_{u\in U}\bigl[\LL^{u}v(s,y)+g(s,y,u)\bigr].
\]
Put
\begin{equation}\label{eq:supports}
\begin{aligned}
L_{\psi,j}(s,y)&=\min_{k\in \mathscr C(s,y)}\bigl[\psi(s)k(s)+\langle j,k\rangle\bigr],&
\overline V(s,y)&=\max_{k\in \mathscr C(s,y)} k(s),\\
d_\psi^-(s,y)&=\min_{k\in \mathscr C(s,y)}D_\psi(s,k),&
d_\psi^+(s,y)&=\max_{k\in \mathscr C(s,y)}D_\psi(s,k).
\end{aligned}
\end{equation}
For all such weights and all $j\in\X^*$ require
\begin{equation}\label{eq:twosupports}
\mathfrak F_{\psi f^0+j(F)+d_\psi^-}[L_{\psi,j}]\ge0,
\qquad
\mathfrak F_{\psi f^0+d_\psi^+}[\psi \overline V]\le0 .
\end{equation}
The sources are evaluated at the contact point. Tests at $s=0$
are relative to the closed half strip.

\begin{theorem}[\prooflink{thm:intrinsic}{Two consequences of the graph definition}]\label{thm:intrinsic}
Every solution satisfies the forward test, which implies the
viscosity test. The classes passing the respective tests have
greatest graphs $\mathscr C^{\mathrm{fwd}},\mathscr C^{\mathrm{vis}}$, with compact convex
fibres, and
\begin{equation}\label{eq:incl}
\begin{aligned}
\Graph(t,x)&\subseteq\Graph^{\mathrm{st}}(t,x)
\subseteq\mathscr C^{\mathrm{fwd}}(t,x)
\subseteq\mathscr C^{\mathrm{vis}}(t,x) \subseteq\{p_\gamma:\gamma\text{ feasible from }(t,x)\}.
\end{aligned}
\end{equation}
For singleton graphs each test is equivalent to
Definition~\ref{def:direct}. For a solution, \eqref{eq:Bprofile}
can be supplemented by the averaged restart identity
\eqref{eq:markrestart} below.
\end{theorem}

In particular a single-valued field is characterized by scalar
viscosity tests. It solves \eqref{eq:scalar} and satisfies
$\mathfrak F_{j(F)}[j(\mathbf V)]\ge0$ for every signed $j$. For a multivalued
graph we will use the inclusions in \eqref{eq:incl} without
assuming equality.

We next give a condition under which the inclusions between
the four graphs in \eqref{eq:incl} are equalities. For
$q\in\BUC([0,T]\times\R^{n};\R)$ and $\varepsilon\ge0$, define
\begin{equation}\label{eq:face}
\begin{cases}
\ds \cK_q(t,x;\varepsilon) =\{p_\gamma:\gamma\in\mathcal A_{t,x},\ J_q(\gamma)\le B_q(t,x)+\varepsilon\},\\
\ns\ds b_q(\varepsilon) =\sup_{(t,x)\in[0,T]\times\R^n}\diam\{p'(t):p\in\cK_q(t,x;\varepsilon)\}.
\end{cases}
\end{equation}
The set $\cK_q(t,x;0)$ is the image of the optimal face of the
ordinary problem. If $b_q(0)=0$, put
\begin{equation}\label{eq:qop}
  (\Gamma q)(t,x)=p'(t),\qquad p\in\cK_q(t,x;0).
\end{equation}

\begin{taggedassumption}{H2}
Starting with $q_0=0$, for $q_{i+1}=\Gamma q_i$ require
\begin{equation}\label{eq:osgood}
b_{q_i}(\varepsilon)\le\omega(\varepsilon)\quad (i\ge0,\ \varepsilon\ge0),\qquad
\int_{0+}^1 \frac{d\varepsilon}{\omega(\varepsilon)}=\infty ,
\end{equation}
where $\omega$ is continuous nondecreasing, $\omega(0)=0$ and
$\omega(\varepsilon)>0$ for $\varepsilon>0$.
\end{taggedassumption}

\begin{theorem}[\prooflink{thm:faceall}{Recovery of the entire optimal face}]\label{thm:faceall}
Under \hypref{H2} the iterates are uniformly continuous and
converge uniformly to a source $q$ satisfying
\begin{equation}\label{eq:oneq}
\sup_{(t,x)\in[0,T]\times\R^n}\ \sup_{p\in\cK_q(t,x;\varepsilon)}
               |p'(t)-q(t,x)|\le\omega(\varepsilon).
\end{equation}
Alternatively one may verify \eqref{eq:oneq} directly at a single
$q\in\BUC([0,T]\times\R^n;\R)$, with the same integral condition. In either case
\begin{equation}\label{eq:fullequality}
\Graph(t,x)=\Graph^{\mathrm{st}}(t,x)=\mathscr C^{\mathrm{fwd}}(t,x)=
        \mathscr C^{\mathrm{vis}}(t,x)=\cK_q(t,x;0) .
\end{equation}
Every profile there gives $p(t)=B_q(t,x)$ and $p'(t)=q(t,x)$.
The following are equivalent.
\begin{enumerate}[(i)]
\item Every solution gives the same single-valued field.
\item $\cK_q(t,x;0)$ is a singleton for every $(t,x)$.
\item For every start $(t,x)$ and every $\tau$ in a fixed countable
dense subset of $[0,T]$, the ordinary minimum
\begin{equation}\label{eq:costtilt}
           \min_{\gamma\in\mathcal A_{t,x}}\bigl[J_q(\gamma)+z p_\gamma(\tau)\bigr]
\end{equation}
is differentiable at $z=0$.
\end{enumerate}
When they hold, this field is the unique continuous equilibrium
and is stable under the data convergence of Section~\ref{sec:basicresults}.
The equivalence also holds with profiles and dense tests
restricted to $[0,t]$ at each initial pair.
\end{theorem}

The slope condition alone determines the current value and
its evaluation derivative. The extra test in (ii) concerns
all earlier costs. In particular \eqref{eq:fullequality} recovers
profiles which no scalar perturbation singles out.

\subsection{Uniqueness under non-exponential discounting}\label{sec:discount}
In addition to $D_{\rm m}$ in \eqref{eq:economic}, we consider
the generalized hyperbolic discount
$D_\xi(z)=(1+\beta z)^{-\xi}$, $\xi>0$, with $D_1=D_{\rm h}$.
See \cite[Eq.~(3)]{BDoG} and \cite{EP} for these discounts.
Use the same formula for $D_{\rm m}$ on the square. In $D_\xi$
replace $z$ by a smooth function equal to $z$ for
$z\ge-1/(4\beta)$ and bounded below by $-1/(2\beta)$.

It is convenient to express a player's costs in units of the
terminal payment. More generally, for $L(\tau)>0$ of class $C^1([0,T];\R)$,
the transformation
\begin{equation}\label{eq:units}
\widehat p(\tau)=\frac{p(\tau)}{L(\tau)},\quad
(\lambda(\tau,s), f^0(s,x,u),H_0)\mapsto
\left(\lambda(\tau,s)\frac{L(s)}{L(\tau)},
            \frac{f^0(s,x,u)}{L(s)},\frac{H_0}{L(T)}\right)
\end{equation}
preserves the greatest graph in the corresponding units.
For a continuation field $\mathbf V$ we write
\[
\begin{gathered}
\widehat\Theta(\tau,s,x)=\frac{\Theta(\tau,s,x)}{L(\tau)},\qquad
\widehat{\mathbf V}(s,x)=\widehat\Theta(\cdot,s,x),\qquad
\widehat V(s,x)=\frac{V(s,x)}{L(s)},\\
q_{\widehat{\mathbf V}}(s,x)=\left.\partial_\tau\widehat\Theta(\tau,s,x)\right|_{\tau=s}
=\frac{q_{\mathbf V}(s,x)}{L(s)}-\frac{L'(s)V(s,x)}{L(s)^2}.
\end{gathered}
\]
Take $L(\tau)=D(T-\tau)$. Let $\widehat q$ be a source in these units.
For a feasible forward pair $(\mu,\gamma)$ from $(t,x)$ write
\begin{equation}\label{eq:paymentmeasure}
\begin{aligned}
C_\gamma(ds)&=\int_{\R^n\times U} f^0(s,y,u)\,\gamma(ds,dy,du),
   & h_\gamma&=\int_{\R^n} H_0(y)\,\mu_T(dy),\\
K(\tau,s)&=\frac{D(s-\tau)}{D(T-\tau)},
   & \widehat p_\gamma(\tau)&=h_\gamma+\int_t^T K(\tau,s)\,C_\gamma(ds),\\
\widehat J_{\widehat q}(\gamma)&=h_\gamma+\int_t^T\frac{C_\gamma(ds)}{D(T-s)}
                  -\int_{[t,T]\times\R^n}\widehat q(s,y)\,dM_\gamma ,
   & S_t(\gamma)&=\int_t^T K_\tau(t,s)\,C_\gamma(ds).
\end{aligned}
\end{equation}
Here $C_\gamma$ is a signed measure of expected running payments,
$M_\gamma$ is the state occupation, and $K_\tau$ denotes the derivative in the first variable.
Thus $S_t(\gamma)=\widehat p_\gamma'(t)$. We write
$\widehat B_{\widehat q}(t,x)=\min_{\gamma\in\mathcal A_{t,x}}\widehat J_{\widehat q}(\gamma)$.
For $0\le t\le s\le T$, with $\theta_1(t)=\theta e^{-r_1(T-t)}/D_{\rm m}(T-t)$,
\begin{equation}\label{eq:paymentweights}
\begin{cases}
\ds K_\tau^{\rm h}(t,s) =\frac{\beta^2(T-s)}{[1+\beta(s-t)]^2},\\
\ns\ds K_\tau^{\rm m}(t,s) =(r_2-r_1)\theta_1(t)(1-\theta_1(t)) (e^{r_2(T-s)}-e^{r_1(T-s)}).
\end{cases}
\end{equation}
On the same triangle, for $D_\xi$, $K_\tau(t,s)=\xi \bigl[\tfrac{1+\beta(T-t)}{1+\beta(s-t)}\bigr]^{\xi-1}
K_\tau^{\rm h}(t,s)$. Thus $S_t$ involves only running payments.

Starting with $\widehat q_0=0$, minimize $\widehat J_{\widehat q_j}$.
Let $\mathcal O_j(z,\varepsilon)$ be its $\varepsilon$-optimal pairs, with
$\varepsilon\ge0$, and put $\widehat q_{j+1}(z)=S_t(\gamma)$ for any
$\gamma\in\mathcal O_j(z,0)$. The test is
\begin{equation}\label{eq:paymenttest}
\sup_{\substack{j=0,1,\ldots\\z=(t,x)\in[0,T]\times\R^n}}\ \sup_{\gamma,\gamma'\in\mathcal O_j(z,\varepsilon)}
      |S_t(\gamma)-S_t(\gamma')|\le\omega(\varepsilon),\qquad
      \int_{0+}^1\frac{d\varepsilon}{\omega(\varepsilon)}=\infty ,
\end{equation}
with $\omega$ as in \hypref{H2}. For any feasible pair put
\begin{equation}\label{eq:totalpayment}
\Pi_\gamma=C_\gamma+h_\gamma\delta_T,\qquad
A_\gamma(s)=\Pi_\gamma([t,s]),\quad t\le s\le T .
\end{equation}
We say that a real function changes sign at most once if, after
possibly changing its sign, all its positive values precede all
its negative values. In particular, the value at $T$ is included.

\begin{theorem}[\prooflink{thm:discounts}{Uniqueness of the evaluation family}]\label{thm:discounts}
Suppose that \eqref{eq:paymenttest} holds. Then $\widehat q_j\to\widehat q$
uniformly and \eqref{eq:fullequality} holds in the units
of \eqref{eq:paymentmeasure}. The following conclusions hold
also if \eqref{eq:oneq} is verified directly in these units.
\begin{enumerate}[(i)]
\item For $D_{\rm m}$, the solution is unique.
\item For $D_\xi$, the solution is unique if and only if,
at each $(t,x)$, all minimizers of $\widehat J_{\widehat q}$ give the same $C_\gamma$.
It suffices that $A_\gamma-A_{\tilde\gamma}$ change sign at most
once for each pair of minimizers. Two changes of sign do not
suffice, even with a linear modulus in \eqref{eq:oneq}.
For $\xi=1$ the counterexample also satisfies \eqref{eq:paymenttest}
with a linear modulus.
\item For $D_\xi$ and every $t<r<T$,
$\Graph(r,y)$ is a singleton for $\mu_r$-almost every $y$, where
$\mu_r$ is the marginal of \emph{any} minimizer from $(t,x)$.
Consequently, another sufficient condition for uniqueness is that
any two minimizers from the same $(t,x)$, $t<T$, satisfy
\begin{equation}\label{eq:noseparate}
\limsup_{r\downarrow t}(\mu_r^1\wedge \mu_r^2)(\R^{n})>0,\qquad
(\mu_r^1\wedge \mu_r^2)(\R^{n})=1-\tfrac12\|\mu_r^1-\mu_r^2\|_{\TV}.
\end{equation}
Here $\mu\wedge\nu=\tfrac12(\mu+\nu-|\mu-\nu|)$ for finite nonnegative
measures $\mu,\nu$ on the same space, and $\|\nu\|_{\TV}=|\nu|(\R^n)$
for a finite signed measure on $\R^n$.
\end{enumerate}
\end{theorem}

The sign condition in (ii) includes ordered cumulative running
costs, irrespective of the terminal costs. In fact, for \emph{any}
two feasible pairs satisfying the sign condition, the difference
$\Delta p=p_\gamma-p_{\tilde\gamma}$ in the original units satisfies,
without \hypref{H2},
\begin{equation}\label{eq:twojet}
|(\Delta p)'(\tau)|\le |(\Delta p)'(t)|+2(\xi+1)\beta |\Delta p(t)|,\qquad 0\le\tau\le t .
\end{equation}
In particular the earlier costs are controlled by two numbers
at $t$. Part (iii) only involves one-time marginals. If uniqueness
fails at $(t,x)$, two optimal laws must have marginals separating
in total variation as $r\downarrow t$.

For $D_{\rm m}$ one recovers the original evaluation family from
two scalar functions. Since
$\theta_1'(t)=-(r_2-r_1)\theta_1(t)(1-\theta_1(t))$, one has
\begin{equation}\label{eq:twocomp}
   \Theta(\tau,t,x)=D_{\rm m}(T-\tau)
   \left[\widehat B_{\widehat q}(t,x)+\frac{\theta_1(\tau)-\theta_1(t)}{\theta_1'(t)}\widehat q(t,x)\right].
\end{equation}

\step{A one-sided condition}
We now dispense with the estimate of the slope by the loss
of optimality. In the original units put
$M=1+\|h'\|_\infty+T\sup_{(s,x,u)\in[0,T]\times\R^n\times U}\|(F(s,x,u))'\|_\infty$.
For $z=(t,x)$ let $\mathscr D(z)$ consist of the limits in $\X$
of attainable cost profiles $p_i=p_{\gamma_i}$ from $z_i\to z$
such that, for some $q_i\in C_b([0,T]\times\R^{n};\R)$, $\|q_i\|_\infty\le M$,
\begin{equation}\label{eq:ordinaryrange}
J_{q_i}(\gamma_i)-B_{q_i}(z_i)
            +|p_i(t_i)-B_{q_i}(z_i)|\longrightarrow0 .
\end{equation}
No fixed point condition is imposed on the sources. A stronger
but simpler test uses all feasible profiles in place of $\mathscr D$.

\begin{theorem}[\prooflink{thm:order}{One-sided comparison}]\label{thm:order}
Suppose that for some $L\ge0$, at every $z=(t,x)$,
\begin{equation}\label{eq:order}
p,\tilde p\in\mathscr D(z),\quad \Delta p=p-\tilde p,\quad \Delta p(t)\ge0
       \quad\Longrightarrow\quad (\Delta p)'(t)\ge-L\Delta p(t).
\end{equation}
Then all solutions agree in their current values and evaluation
derivatives at $t$. For uniqueness it suffices that $\Delta p(t)=(\Delta p)'(t)=0$
imply $\Delta p=0$ on this set. This last condition is automatic for
$D_{\rm m}$. For $D_\xi$ it suffices to impose the sign condition
of Theorem~\ref{thm:discounts}(ii) on pairs in $\mathscr D(z)$
with equal current values. The same conclusions hold for
$\Graph^{\mathrm{st}}$ if the data in \eqref{eq:ordinaryrange} may vary as in
Section~\ref{sec:basicresults}, with a common $M$.
\end{theorem}

In particular, for $D_\xi$ suppose that whenever $\Delta p(t)\ge0$,
the positive values of $A_\gamma-A_{\tilde\gamma}$ precede
the negative ones, with either set possibly empty. Then
\eqref{eq:order} holds with $L=0$ by \eqref{eq:singlecross}
below, and uniqueness follows. The order matters here.
At a tie one applies \eqref{eq:order} in both directions.
Example~\ref{ex:order} below satisfies this criterion
while both scalar estimates in Theorem~\ref{thm:discounts} fail.

\step{Different discounts for the two costs}
Replace the terminal factor $\lambda(\tau,T)$ in \eqref{eq:product}
by a positive function $\Lambda\in C^1([0,T];\R)$ with $\Lambda(T)=1$.
Use $h(x)(\tau)=\Lambda(\tau)H_0(x)$. The proofs of
Theorems~\ref{thm:existgraph}, \ref{thm:intrinsic},
\ref{thm:faceall} and~\ref{thm:order} use only the regularity
of $h$ and $h(x)(T)=H_0(x)$. The following rules apply once
the current values and derivatives agree, for example by
\hypref{H2} or \eqref{eq:oneq} with $L=\Lambda$ in \eqref{eq:units},
or by \eqref{eq:order} in the original units.
\begin{enumerate}[(i)]
\item If only the terminal cost is discounted, $\Lambda'(t)\ne0$
for $t<T$ suffices for uniqueness. Indeed profiles lie in the
span of $1,\Lambda$. Uniqueness also holds for mixtures of the same two exponentials
with different weights, by the nonzero Wronskian.
\item Let the running and terminal discounts be $D_\xi(s-\tau)$
and $[1+\beta_T(T-\tau)]^{-\xi}$, respectively, with $\beta_T>0$.
In the sign condition and \eqref{eq:twojet}, use the cumulative
cost on the smallest interval containing $[t,T]$ and $T_*$,
formed from
\begin{equation}\label{eq:shiftcost}
T_*=T+\beta_T^{-1}-\beta^{-1},\qquad
\Pi_\gamma^*=C_\gamma+(\beta/\beta_T)^\xi h_\gamma\delta_{T_*}.
\end{equation}
Replace $\beta$ in the bound by $\max(\beta,\beta_T)$.
\item If only the running cost is discounted by $D_\xi$, use
the cumulative running cost through $T$, followed by the terminal
mean $h_\gamma$ as a separate last entry. The same sign test
and bound \eqref{eq:twojet} hold. In particular ordering the
cumulative running costs suffices, with no restriction on $H_0$.
\end{enumerate}

For a class of problems with controlled covariance we can
verify uniqueness directly from the coefficients, without
comparing the payment streams of optimal controls. Consider
\begin{equation}\label{eq:separate}
\E_{t,x}\!\left[\int_t^T\lambda(\tau,s)g(s,u(s))\varphi(X(s))\,ds
               +\Lambda(\tau)h_0\varphi(X(T))\right],
\qquad h_0\ge0 .
\end{equation}
In particular $\Lambda(\tau)=\lambda(\tau,T)$ gives \eqref{eq:product}.
Taking $\Lambda=1$ or $\lambda=1$ discounts only the running
or only the terminal cost, respectively.

\begin{taggedassumption}{H3}
Let $U$ be compact in a Euclidean space, $h_0\ge0$,
$\varphi\in C_b^2(\R^n;\R)$ positive and $g,r_\varphi\in C([0,T]\times U;\R)$
nonnegative. Assume that $b,Q,r_\varphi$ are uniformly Lipschitz in $u$ and
\begin{equation}\label{eq:eigenfunc}
|D\varphi|+|D^2\varphi|\le C\varphi,\qquad
          (\LL^{u}\varphi)(s,x)=-r_\varphi(s,u)\varphi(x).
\end{equation}
Put $R=1+\|\Lambda\|_\infty h_0+T\|\lambda\|_\infty\|g\|_\infty$.
For $s\in[0,T]$, $0\le z\le R$, let $\alpha=\alpha(s,z)$ minimize
$G(s,u,z)=g(s,u)-z r_\varphi(s,u)$ over $U$. Assume that there exist
bounded Lipschitz functions $b_0,Q_0$ of $x$, with $Q_0$ uniformly positive definite,
a bounded nonincreasing function $k_0:[0,T]\to[0,\infty)$,
a function $k:[0,T]\times[0,R]\to[0,\infty)$ and constants $0<c\le C$ such that
\begin{equation}\label{eq:eigendata}
\begin{gathered}
G(s,u,z)-G(s,\alpha,z)\ge c|u-\alpha|^2\quad (u\in U),\\
(b(s,x,\alpha),Q(s,x,\alpha))=k(s,z)(b_0,Q_0)(x),\qquad
c[k_0(s)+z]\le k(s,z)\le C[k_0(s)+z].
\end{gathered}
\end{equation}
\end{taggedassumption}

Thus, for a prescribed $z$, the minimizing coefficients give a
time change of a fixed diffusion. The other controls can give
covariances of arbitrary rank. Condition \eqref{eq:eigendata}
does not involve the solution or an equilibrium strategy.

\begin{theorem}[\prooflink{thm:activation}{Uniqueness for discounted running and terminal costs}]\label{thm:activation}
Under \hypref{H3}, there is a unique solution to the following
Volterra integral equation with $0\le v\le R$,
\begin{equation}\label{eq:voltage}
\begin{aligned}
u_*(s)&=\alpha(s,v(s)),\qquad
E_*(t,s)=\exp\left(-\int_t^s r_\varphi(\ell,u_*(\ell))\,d\ell\right),\\
\vartheta(\tau,t)&=\Lambda(\tau)h_0 E_*(t,T)+
   \int_t^T\lambda(\tau,s)g(s,u_*(s))E_*(t,s)\,ds,\qquad
v(t)=\vartheta(t,t).
\end{aligned}
\end{equation}
Moreover,
\begin{equation}\label{eq:productunique}
\Graph^{\mathrm{st}}(t,x)=\Graph(t,x)=\{\mathbf V(t,x)\},\qquad
           \Theta(\tau,t,x)=\varphi(x)\vartheta(\tau,t).
\end{equation}
The field $\mathbf V$ is classical. Under any law $\pr$ realizing $\mathbf V$
as in \eqref{eq:actual}, $\rho(s)=\delta_{u_*(s)}$ for $ds\,d\pr$-almost every
$(s,\omega)$. The stability assertion allows perturbations satisfying
\hypref{A1}--\hypref{A3} with
common bounds and moduli, without the factorization in
\eqref{eq:separate} or \hypref{H3}. For a separate terminal
discount use convergence of $\Lambda$ in $C^1([0,T];\R)$.
\end{theorem}

\begin{corollary}[\prooflink{cor:matrixcost}{All covariance ranks}]\label{cor:matrixcost}
Let $U=\{u\in\mathbb S^{n}:0\le u\le I_{n}\}$,
$p_i(x)=\tanh x_i$, and
\begin{equation}\label{eq:sech}
\begin{gathered}
\varphi(x)=\prod_{i=1}^{n}(\cosh x_i)^{-1},\qquad
b(s,x,u)=\tfrac12\bigl[u+\diag(u_{11},\ldots,u_{nn})\bigr]p(x),\\
\sigma(s,x,u)=u^{1/2},\qquad
g(s,u)=c(s)+\tfrac12 \mu_f(s)|u|^2,\qquad
r_\varphi(s,u)=\tfrac12\operatorname{tr}u ,
\end{gathered}
\end{equation}
where $c,\mu_f$ are continuous, $c\ge0$ and $\mu_f>0$. Then
Theorem~\ref{thm:activation} holds with
\begin{equation}\label{eq:sechcontrol}
 u_*(s)=\min\bigl(1,v(s)/(2\mu_f(s))\bigr)I_{n} .
\end{equation}
The covariance vanishes precisely when $h_0+\int_s^T c(\ell)\,d\ell=0$.
For $D_\xi$ in both costs, $c=0$, $\mu_f$ constant and
$0<h_0<2\mu_f$, neither \eqref{eq:paymenttest} nor the alternative
\eqref{eq:oneq} in terminal units holds.
\end{corollary}

In the last case the equilibrium differs from the optimal control
for the initial player. There is no restriction on $\beta T$.
The same existence and uniqueness result holds for $D_{\rm m}$
and for nonstationary discounts.

\subsection{Occupation measures and controlled covariances}\label{sec:controlled}
Near-optimal controls can differ by the square root of the
error, in which case \eqref{eq:osgood} may fail. We therefore
compare their occupation measures. In the results under
\hypref{H4} or \hypref{H5} and their proofs we use \eqref{eq:units}
with $L(\tau)=\lambda(\tau,T)$. Since $L(T)=1$, the data become
\[
\begin{aligned}
f_L^0(s,x,u)&=\frac{f^0(s,x,u)}{L(s)},&
\lambda_L(\tau,s)&=\frac{L(s)}{L(\tau)}\lambda(\tau,s),\\
F_L(s,x,u)(\tau)&=\lambda_L(\tau,s)f_L^0(s,x,u)
                  =\frac{F(s,x,u)(\tau)}{L(\tau)},&
h_L(x)(\tau)&=\frac{h(x)(\tau)}{L(\tau)}=H_0(x).
\end{aligned}
\]
In particular $\lambda_L(s,s)=\lambda_L(\tau,T)=1$, and
\[
\partial_\tau\lambda_L(\tau,s)
=\frac{L(s)}{L(\tau)}
\left(\partial_\tau\lambda(\tau,s)
     -\frac{L'(\tau)}{L(\tau)}\lambda(\tau,s)\right).
\]
For an approximation $w_N$, set $V_N(s,x)=w_N(s,x)(s)$ and
$q_N=q_{w_N}$. Under \eqref{eq:units},
\[
\widehat w_N(s,x)(\tau)=\frac{w_N(s,x)(\tau)}{L(\tau)},\qquad
\widehat V_N=\frac{V_N}{L},\qquad
\widehat q_N=q_{\widehat w_N}=\frac{q_N}{L}-\frac{L'V_N}{L^2}.
\]
Here $L,L'$ in the last two identities are evaluated at $s$.
In these units we suppress the hats on $w_N,V_N,q_N,p_\gamma,J_q,B_q,
\Gamma,\mathbf V,\Theta,V,q_{\mathbf V}$ and $\Graph$ unless comparing the two units.

For a forward pair \eqref{eq:FP} write $M_i(ds,dy)=ds\,\mu_s^i(dy)$
for the state occupation and $\gamma_i$ for the state-action
occupation. When $U$ is a compact convex subset of a Euclidean
space, take two such pairs from the same point to $r$. Let
$\bar u(s,y)$ be the conditional mean of $u$ given $(s,y)$
under $(\gamma_1+\gamma_2)/2$ and put
\begin{equation}\label{eq:energy}
\mathcal E_{t,r}=\sum_{i=1}^2\int_{[t,r]\times\R^n\times U} |u-\bar u(s,y)|^2\,d\gamma_i .
\end{equation}
For $r=T$ write $\mathcal E=\mathcal E_{t,T}$.
For a finite signed measure $\mu$ on a measurable space $E$,
write $\|\mu\|_{\TV}=\int_E d|\mu|$.
\begin{taggedassumption}{H4}
$U$ is compact convex in a Euclidean space, $b(s,x,u),Q(s,x,u)$ are affine
in $u$ and $f_L^0(s,x,u)-\mu_f|u|^2/2$ is convex in $u$, with $\mu_f>0$.
For some $K<\infty$, $\nu>0$ and every two feasible pairs
from the same start require
\begin{equation}\label{eq:occ}
   \|M_1-M_2\|_{\TV,[t,r]}
                     \le K(r-t)^\nu\sqrt{\mathcal E_{t,r}} .
\end{equation}
Assume either that $f_L^0$ is uniformly Lipschitz in $u$ or that
\begin{equation}\label{eq:roughcost}
        |\langle H_0,\mu_T^1-\mu_T^2\rangle|\le K\sqrt {\mathcal E} .
\end{equation}
\end{taggedassumption}

\begin{theorem}[\prooflink{thm:occ}{Uniqueness by occupations}]\label{thm:occ}
Under \hypref{H4}, for each initial pair $(t,x)$ and each bounded continuous
$q$, $J_q$ has a unique optimal forward pair
$(\mu^q,\gamma_q)=(\mu^{q;t,x},\gamma_q^{t,x})$.
For this start the control is strict, i.e., for some Borel map $c_q:[t,T]\times\R^n\to U$,
\[
\gamma_q(ds,dy,du)=ds\,\mu_s^q(dy)\,\delta_{c_q(s,y)}(du).
\]
For sufficiently large $\beta$, the map
$(\Gamma q)(t,x)=p_{\gamma_q^{t,x}}'(t)$ is a contraction on the closed
ball $\|q\|_\infty\le T\sup_{(s,x,u)\in[0,T]\times\R^n\times U}\|(F_L(s,x,u))'\|_\infty$ in
$C_b([0,T]\times\R^{n};\R)$ with respect to the norm $N_\beta$ given by
\begin{equation}\label{eq:timeiteration}
N_\beta(q)=\sup_{(t,x)\in[0,T]\times\R^n}e^{-\beta(T-t)}|q(t,x)|,\qquad
N_\beta(\Gamma q_1-\Gamma q_2)\le C\beta^{-\nu} N_\beta(q_1-q_2).
\end{equation}
At its fixed point, $\Graph(t,x)=\{p_{\gamma_q^{t,x}}\}$. All
realizing occupations coincide. For two costs with common
hypotheses and fixed dynamics, if the sup error of $F_L,h_L$ in
$\X$ is at most $\delta\le1$, the equilibria satisfy
\begin{equation}\label{eq:coststab}
\sup_{(t,x)\in[0,T]\times\R^n}
\bigl[\|\mathbf V_1(t,x)-\mathbf V_2(t,x)\|_\X+\sqrt{\mathcal E}+
          \|M_1-M_2\|_{\TV}\bigr]\le C\sqrt\delta .
\end{equation}
With varying dynamics and costs and uniform hypotheses, all
approximate profiles converge locally uniformly and their occupations converge
narrowly at moving starts.
\end{theorem}

We give two ways to verify \eqref{eq:occ}. The second allows
control of the covariance in a time-dependent subspace.
\begin{taggedassumption}{H5}
For integers $n_1\ge1$, $k\ge0$, put $n=(k+1)n_1$ and
\begin{equation}\label{eq:frame}
\begin{aligned}
B(s)&=(I_{n_1},sI_{n_1},\ldots,s^k I_{n_1}/k!)^\top,\qquad
\D \varphi=(D_{B_1}\varphi,\ldots,D_{B_{n_1}}\varphi),\quad \D^2\varphi=B^\top D_x^2\varphi B,\\
b(s,x,u)&=B\zeta(s,x,u),\qquad
Q(s,x,u)=BC(s,x,u) B^\top+\eta I_{n},\qquad 0\le\eta\le1 .
\end{aligned}
\end{equation}
Here $B_i$ is column $i$.
The maps $\zeta(s,x,u),C(s,x,u)$ are bounded uniformly continuous, uniformly
Lipschitz in $x,u$, and for some $\mu\ge1$,
\begin{equation}\label{eq:smallC}
\begin{gathered}
    \mu^{-1}I_{n_1}\le C_0(s,x)\le\mu I_{n_1},\quad
    |C_0(s,x)-C_0(s,y)|\le \omega_0(|x-y|),\\
\sup_{(s,x,u)\in[0,T]\times\R^n\times U}|C(s,x,u)-C_0(s,x)|\le\delta_Q,\qquad
              0\le\delta_Q<1/(2\mu).
\end{gathered}
\end{equation}
Here $C_0$ is Borel and $\omega_0:[0,\infty)\to[0,\infty)$ is
nondecreasing with $\omega_0(0)=\omega_0(0+)=0$. We take
$\sigma(s,x,u)=(B(s)C(s,x,u)^{1/2},\sqrt\eta\,I_n)$, so $m=n_1+n$.
\end{taggedassumption}

At $\eta=0$ the rank is $n_1$.
For example, $n_1=k=1$ gives the noise direction $(1,s)^\top$.
Set
\begin{equation}\label{eq:Y}
\Y \varphi=(\D \varphi,\sqrt\eta\,D_x\varphi).
\end{equation}
Set $D=n_1(k+1)^2$. For $\eta=0$ the determinant of the integrated
covariance $G_{s,v}$ in \eqref{eq:R} is of order $(v-s)^D$.
The lower bound holds uniformly for $0\le\eta\le1$.
For $p>2(D+2)$, $\varphi:[0,T]\times\R^n\to\R$ and
$f:[0,T]\times\R^n\to E$, where $E$ is a finite-dimensional real normed space, write
\begin{equation}\label{eq:norm}
\begin{aligned}
|f|_{p,\uc}&=\sup_{\xi\in\R^{n}}
\left(\int_0^T\!\int_{B_1(\xi)}|f(s,x)|^p\,dx\,ds\right)^{1/p},\\
\|\varphi\|_{\mathbb W_p^\eta}&=
   \|\varphi\|_\infty+\|\Y \varphi\|_\infty+
    |\D^2 \varphi|_{p,\uc}+|(\pp_s+\tfrac\eta2\Delta)\varphi|_{p,\uc}.
\end{aligned}
\end{equation}
The distributional derivatives in the last two terms are required
only on the open time interval. The field and $\Y \varphi$ have continuous
versions on the closed strip. We will also use $\mathbb W_{p/2}^\eta$.
For $\eta=0$ the derivatives transverse to the instantaneous noise
space are not required.

\begin{corollary}[\prooflink{cor:occ}{Verifiable occupation bounds}]\label{cor:occ}
Assume the affine and convexity conditions in \hypref{H4}.
\begin{enumerate}[(i)]
\item If $Q(s,x,u)=Q(s,x)$, $b(s,x,u)=b_0(s,x)+G(s,x)u$ and $GG^\top\le L^2 Q$,
\eqref{eq:occ} holds with $\nu=1$ and \eqref{eq:roughcost}
holds for every bounded terminal cost, with arbitrary rank of $Q$.
\item Under \hypref{H5}, for $\delta_Q\le\delta_Q^*(n_1,k,\mu,p)$,
\eqref{eq:occ} holds with $\nu=\tfrac12-\tfrac{D+2}{2p}$. In this
case \eqref{eq:roughcost} holds for $H_0\in C_b^2(\R^{n};\R)$.
Consequently the conclusion of Theorem~\ref{thm:occ} holds
for a controlled $C$ if $f_L^0$ is Lipschitz in the action or
$H_0\in C_b^2(\R^{n};\R)$. In the former case $H_0\in\BUC(\R^{n};\R)$ suffices.
\end{enumerate}
\end{corollary}

\begin{theorem}[\prooflink{thm:frame}{Time-dependent diffusion directions}]\label{thm:frame}
Assume \hypref{H5} with $\delta_Q\le\delta_Q^*$, decreasing the positive
threshold if needed. There is a continuous equilibrium. All
sequences have locally uniformly converging subsequences as in
Theorem~\ref{thm:open}, now for perturbations within
\hypref{H5} with common bounds, including $\eta\to0$.
If $H_0\in C_b^2(\R^{n};\R)$, and all minimizers of
\[
\zeta(s,x,u)\cdot p_0+\tfrac12 C(s,x,u):P+f_L^0(s,x,u)
\]
have the same $(\zeta,C,f_L^0)(s,x,u)$, globally Lipschitz in
$(p_0,P)\in\R^{n_1}\times\mathbb S^{n_1}$ uniformly in $(s,x)$, all solutions give the same
field $\mathbf V$. The minimizing triple $(\bar\zeta,\bar C,\bar f)$ at
$(\D V,\D^2 V)$ is unique in occupation. For each fixed $\tau\in[0,T]$,
$V$ and $\Theta(\tau,\cdot,\cdot)$ belong to $\mathbb W_p^\eta$ and satisfy
\[
\left\{\begin{aligned}
&(\pp_s+\tfrac\eta2\Delta)V+\bar\zeta\cdot\D V+\tfrac12\bar C:\D^2 V+\bar f=q_{\mathbf V},\\
&(\pp_s+\tfrac\eta2\Delta)\Theta+\bar\zeta\cdot\D\Theta
   +\tfrac12\bar C:\D^2\Theta+\lambda_L(\tau,s)\bar f=0,\\
&V(T,x)=\Theta(\tau,T,x)=H_0(x),
\end{aligned}\right.
\]
with the differential equations understood a.e.\ in $(s,x)$.
\end{theorem}

For $k\ge1$ and $\eta=0$ the diffusion directions span a proper
subspace at every time. The smallness condition in \eqref{eq:smallC}
concerns only the variation within this subspace.

We return to the original units in \eqref{eq:product}.
The common scale in \eqref{eq:elldynamics} prevents one action
from turning off all noise while another preserves ellipticity
at the same state. We now allow every rank, and prove an estimate
against perturbations which can also move the zero set.

We identify a
physical action with its pair of characteristics and write
\begin{equation}\label{eq:wideA}
\begin{aligned}
U_{\rm ph}&=\{u=(b,Q): |b|\le1,\ 0\le Q\le I_{n}\},\\
\mathfrak j v&=(D_xv,D_x^2v),\qquad
(b,\tfrac12 Q)\cdot\mathfrak j v=b\cdot D_xv+\tfrac12 Q:D_x^2v .
\end{aligned}
\end{equation}
For a pair use the Euclidean product norm, with Frobenius norm
on matrices. The diffusion factor is $Q^{1/2}$.

\begin{taggedassumption}{H6}
Let $\mathcal C\subset U_{\rm ph}$ be nonempty, compact and convex.
Assume that for some $\kappa>0$, $C\ge\kappa I_n$ for every $c=(\xi,C)\in\mathcal C$.
Let $0\le \omega\le1$ on $\R^{n}$. Assume smooth bounded extensions
with bounded derivatives for $\omega(x),H_*(x),f_*(s,x,c),\lambda$,
and, for $\mu_0>0$,
\[
              c\longmapsto f_*(s,x,c)-\tfrac12\mu_0|c|^2
           \quad\text{is convex on }\mathcal C .
\]
\end{taggedassumption}

Put $H_0=\omega^2H_*$. In a first problem choose $c\in\mathcal C$,
with physical action and ordinary cost
\begin{equation}\label{eq:wcmodel}
    u=\omega(x)c,\qquad f^0(s,x,c)=\omega(x)^2 f_*(s,x,c).
\end{equation}
In the second problem allow every $u\in U_{\rm ph}$. Let
$c_{u}=\proj_{\mathcal C}(u/\omega)$ for $\omega>0$, take any $c_{u}$ for
$\omega=0$ and put $e=u-\omega{}c_{u}$. Define
\begin{equation}\label{eq:wcextend}
f^0(s,x,u)=\omega^2 f_*(s,x,c_{u})+L \omega|e|+\tfrac12 |e|^2 .
\end{equation}
Thus the cost is continuous at $\omega=0$ but can have a corner
on the boundary of $\omega\mathcal C$.

For another problem on the same action space satisfying
\hypref{A1}--\hypref{A3}, use tildes and write
\begin{equation}\label{eq:wdist}
\delta=\|b-\tilde b\|_\infty+\|Q-\widetilde Q\|_\infty+
   \|h-\tilde h\|_{\infty,\X}+\|F-\widetilde F\|_{\infty,\X}
                  \le1 .
\end{equation}
In \eqref{eq:wcmodel} we use the pseudometric
$\mathbf d_x(c,c')=\omega(x)|c-c'|$, and in \eqref{eq:wcextend}
we use the Euclidean distance $\mathbf d_x(u,u')=|u-u'|$ between
physical actions. Let
$\widetilde p$ be any limit of approximate profiles and $\widetilde\gamma$
the corresponding limiting concatenated occupation. In the following
estimates $U=\mathcal C$ in \eqref{eq:wcmodel} and $U=U_{\rm ph}$
in \eqref{eq:wcextend}, with $u,u_*$ in the respective action coordinates.
\begin{equation}\label{eq:weighted-result}
\|\widetilde p-\mathbf V(t,x)\|_\X\le C\bigl[\delta+\omega(x)\sqrt\delta\bigr],
\qquad
\int_{[t,T]\times\R^n\times U} \mathbf d_y(u,u_*(s,y))^2\,d\widetilde\gamma\le C\delta .
\end{equation}

\begin{theorem}[\prooflink{thm:wide}{Comparison with unrestricted deviations}]\label{thm:wide}
Under \hypref{H6} the problem \eqref{eq:wcmodel} has a unique
solution $\mathbf V$. It is classical, with
\begin{equation}\label{eq:widejets}
\|\mathbf V\|_\X+\|\mathbf V_s\|_\X+\sqrt {\omega}\,\|D_x\mathbf V\|_\X+
                   \omega\|D_x^2 \mathbf V\|_\X\le C \omega^2 .
\end{equation}
For $\omega(x)>0$ the physical action is $\omega(x)c_*(s,x)$, with
\begin{equation}\label{eq:wideopt}
c_*(s,x)\in\argmin_{c=(\xi,C)\in\mathcal C}
\left[\frac{\xi\cdot D_xV(s,x)+\tfrac12 C:D_x^2V(s,x)}{\omega(x)}
         +f_*(s,x,c)\right].
\end{equation}
The minimizer is unique by strong convexity. For $\omega(x)=0$, we take
$c_*$ to be any fixed element of $\mathcal C$. The physical action is then zero.
For all $L\ge L_*$
with $L_*$ finite and determined by the data in \hypref{H6},
\eqref{eq:wcextend} has the same unique solution and physical
action. Both problems satisfy \eqref{eq:weighted-result}.
More explicitly, the second estimate reads
\[
\begin{aligned}
\int_{[t,T]\times\R^n\times\mathcal C} \omega(y)^2|c-c_*(s,y)|^2\,\widetilde\gamma(ds,dy,dc)
&\le C\delta &&\text{in \eqref{eq:wcmodel}},\\
\int_{[t,T]\times\R^n\times U_{\rm ph}} |u-\omega(y)c_*(s,y)|^2\,\widetilde\gamma(ds,dy,du)
&\le C\delta &&\text{in \eqref{eq:wcextend}}.
\end{aligned}
\]
\end{theorem}

The variation within $\mathcal C$ and the size of the payments
are unrestricted. Outside $\omega\mathcal C$ the penalty in
\eqref{eq:wcextend} is chosen to enforce a gap. The next example
uses a smooth quadratic cost and requires small amplitude instead.

\begin{theorem}[\prooflink{thm:matrix}{A smooth matrix model}]\label{thm:matrix}
Let $0\le \omega\le1/2$, $\gamma_0\in\R^{n}$ and
$U=\{u\in\mathbb S^{n}:0\le u\le I_{n}\}$.
Take
\begin{equation}\label{eq:matrix}
\begin{aligned}
& b(s,x,u)=(u-\omega I_n)\gamma_0,\qquad \sigma(s,x,u)=u^{1/2},\qquad Q(s,x,u)=u,\qquad
H_0 =\epsilon \omega^2 H_*,\\
& f^0(s,x,u)=\tfrac12|u-\omega I_n|^2+
  \epsilon \omega B_*(s,x):(u-\omega I_n)+\epsilon \omega^2 f_*(s,x).
\end{aligned}
\end{equation}
For smooth bounded $\omega,H_*,B_*,f_*,\lambda$ with bounded
derivatives and $B_*$ symmetric, if $|\epsilon|$ is sufficiently
small, there is a unique solution. It satisfies
\eqref{eq:widejets}, \eqref{eq:weighted-result} with the
Frobenius distance, and has feedback
\begin{equation}\label{eq:matrix-action}
\begin{gathered}
u_*=\omega I_{n}-\epsilon \omega B_*-\mathcal J V,\qquad
\mathcal J v=\tfrac12 D_x^2v+
      \tfrac12(D_xv\otimes\gamma_0+\gamma_0\otimes D_xv),\\
               \tfrac12 \omega I_{n}\le u_*\le\tfrac32 \omega I_{n} .
\end{gathered}
\end{equation}
\end{theorem}

Take $\gamma_0=0$ and $\omega=0$ on $x_1\le0$,
$\omega=\exp(-1/x_1^2)/2$ on $x_1>0$. At $x_1=0$ the equilibrium
freezes the state, whereas $u=I_{n}$ reaches both half-spaces.
Where $\omega>0$ the Hessian of the solution enters the chosen
covariance. With $B_*=0$ and a nonzero Hessian of $\omega^2H_*$
this effect already appears at the terminal limit for nonzero
$\epsilon$. The competitor in \eqref{eq:weighted-result} need
have neither a smooth field nor any degeneracy at the zeros of $\omega$.

\step{Limitations of the preceding results}
We conclude this section with three examples for \eqref{eq:product}.

\begin{theorem}[\prooflink{thm:border}{Existence and uniqueness obstructions}]\label{thm:border}
\leavevmode
\begin{enumerate}[(i)]
\item For smooth bounded data in \eqref{eq:product} there need
not exist a continuous equilibrium. One can take
a smooth strictly decreasing and strictly convex stationary
discount, zero drift in the plane, a smooth affine controlled
covariance of rank at most one and a uniformly strongly convex
action Hamiltonian at every jet.
\item For a smooth positive normalized discount on the time
triangle, the multiplicative identity
\begin{equation}\label{eq:mult}
\lambda(t,r)=\lambda(t,s)\lambda(s,r)
                     \qquad(0\le t\le s\le r\le T)
\end{equation}
holds if and only if every model \eqref{eq:product} under
\hypref{A1}--\hypref{A2} has exactly one continuous equilibrium on
$\tau\le t$. In the sufficiency assertion use the multiplicative
extension to the square, or retain only evaluations on $[0,t]$.
If \eqref{eq:mult} fails there is a smooth one-dimensional
problem with strongly convex ordinary cost and controlled
covariance admitting different classical solutions with
different current values. In this example there are ties in
the action Hamiltonian at the solution jets.
\end{enumerate}
\end{theorem}

For equilibria on the triangle use
\eqref{eq:actual} for $\tau\le v$ at the cut $v$, with one law
for all these coordinates. Multiplicativity is a uniform
guarantee over all models. It is unnecessary for the preceding
uniqueness theorems.

\begin{proposition}[\prooflink{prop:interval}{The entire graph at the discontinuity}]\label{prop:interval}
For the example in Theorem~\ref{thm:border}(i) the following
holds for \emph{every} graph solution. Use the units obtained
by dividing the cost at $\tau$ by $L(\tau)$, as specified
in the proof. Let $x_y=(e^y,0)$. For $0<|y|$ sufficiently small,
$\mathscr C(4,x_y)=\{p_y\}$. Denote the one-sided limits in $\X$ by
\[
p_-=\lim_{y\uparrow0}p_y,\qquad p_+=\lim_{y\downarrow0}p_y.
\]
For $0\le t\le4$ and $x_0=(1,0)$ the fibre is the line segment
\begin{equation}\label{eq:filled}
\mathscr C(t,x_0)=\{(1-\alpha)p_-+\alpha p_+:0\le\alpha\le1\}.
\end{equation}
Here $p_-\equiv0$, $p_+(0)=c/2$ and $p_+(4)=0$.
The constant $c>0$ can be prescribed. Thus a player at time
zero has precisely the interval $[0,c/2]$ of diagonal values,
whereas the diagonal value at time four is unique. The two
one-sided current limits at zero time along $x=(e^y,0)$ are
$0$ and $c/2$. In the original units the latter endpoint is
$L(0)c/2$.
\end{proposition}

We use the notation and units of Proposition~\ref{prop:interval}
with $L(\tau)=e^{\beta(\tau-12)}$ as in Section~\ref{sec:limits}.
Since the state is fixed
after time $5$ and effort is costly, any equilibrium requires
zero effort thereafter. For $4\le t\le s\le5$ we have
$\lambda(t,s)L(s)/L(t)=\lambda(t,12)/L(t)=1$.
Thus, in these units, all players on $[4,5]$ face the same
time-consistent control problem, with running cost $u^2/2$ and
terminal cost $H_0(X(5))$. In particular, $k'(s)=0$ for every
$k\in \mathscr C(s,x)$ and $4<s<5$. Take $\psi=1$ and $r=5$ in the
normalized form of \eqref{eq:wdev}. For each $p\in \mathscr C(4,x)$,
$p(4)$ is then no greater than the cost of any admissible control,
with equality for the control realizing $p$ in \eqref{eq:Bprofile}.
Hence any continuous equilibrium would induce an optimal control
on $[4,5]$.

For such $y\ne0$, it follows from
\eqref{eq:short-hopf} and \eqref{eq:profilejump} that
\[
p_y(4)=\min_{z\in\R}\bigl[\Phi(z)-yz+y^2/2\bigr],\qquad
p_y(0)=p_y(4)+\tfrac c2[z(y)-y]^2 ,
\]
where $z(y)$ is the minimizer in the first equality. Only the
weight of the running cost $[z(y)-y]^2/2$ changes, from $1$ to
$1+c$. Since $\Phi\ge0$ vanishes only at $0$ and $1$, the term
$-yz$ selects the minimum near $0$ for $y<0$ and near $1$ for
$y>0$. At $y=0$ the two minimizers give the profiles $p_-$ and
$p_+$. In \eqref{eq:filled}, $\alpha$ is the probability of choosing
the second minimizer.

For general product costs the equivalence in
Theorem~\ref{thm:border}(ii) also holds with the assertion that
all graph solutions agree and are single-valued for $\tau\le t$.
Indeed the normalization in its proof preserves the definition,
as verified below.

\begin{theorem}[\prooflink{thm:boundary}{A unique solution which is unstable under a change of directions}]\label{thm:boundary}
There is a fixed model \eqref{eq:product} in dimension two with
$U=[-1,1]$ and
\begin{equation}\label{eq:mixdisc}
                  \lambda(\tau,s)=[1+e^{-(s-\tau)}]/2
\end{equation}
satisfying Corollary~\ref{cor:occ}(i), and thus having a unique
field, with the following properties. There are smooth
uniformly elliptic problems, individually also in that corollary,
with the same $\lambda,U,H_0$, the same first coordinate dynamics,
and exactly the same cost differences between actions, such that
\begin{equation}\label{eq:instab}
\|b_j-b\|_\infty+\|\sigma_j-\sigma\|_\infty+
             \|f_j^0-f^0\|_\infty\longrightarrow0 ,
\qquad
 V_j(0,0,0)\not\longrightarrow V(0,0,0).
\end{equation}
The ordinary action costs have a common positive convexity constant.
One can realize a nontrivial interval of different limits at that
start. If the drift and costs are kept fixed and only independent
constant noise is added to the inactive coordinate, the solution
is unchanged.
\end{theorem}

The drift domination constants of Corollary~\ref{cor:occ}(i)
diverge in \eqref{eq:instab}. The approximations also need
not have a common spatial Lipschitz bound. This example concerns
uniform convergence of the coefficients alone. It does not
assert failure of stability within the families of
Theorem~\ref{thm:occ}.

\section{Construction and Characterization of Graph Solutions}\label{sec:basic}

\subsection{Admissible laws and construction of graph solutions}\label{sec:construct}
\begin{lemma}\label{lem:laws}
Under \hypref{A1}, $\PP_{t,x}^r$ is nonempty, convex and compact,
with occupation measures characterized by \eqref{eq:FP}.
For converging initial pairs and terminal times, and locally
uniformly converging coefficients with common bounds in
\hypref{A1}, the admissible laws are relatively compact, all
limits are admissible, and each limiting admissible law can be
approximated. Along any convergent sequence of these laws, the
profiles in \eqref{eq:continue} converge in $\X$ to the corresponding
limit profile if the running costs $F_j$ and continuation functions
$\phi_j$ are uniformly bounded and converge locally uniformly in
the norm of $\X$. Under \hypref{A3} this includes their first
$\tau$-derivatives.
\end{lemma}

\begin{proof}
Extend paths constantly outside the time interval and control
measures by zero. The topology is uniform on states and narrow
on measures. Testing coordinates and products with cutoffs
identifies the semimartingale characteristics. Consequently
for each $j\ge2$,
\begin{equation}\label{eq:moment}
  \E\sup_{v\le s\le v+h}|X(s)-X(v)|^j\le C_j h^{j/2}.
\end{equation}
This gives tightness. Since the time marginals are atomless,
the martingale identities against bounded continuous functions
of the past pass to weak limits. A constant control gives
nonemptiness, and mixing gives convexity. For vector integrands
use tightness and finite-rank approximation on compact sets.
Disintegration gives $\gamma(ds,dy,du)=ds\,\mu_s(dy)\,\pi(s,y,du)$.
Conversely, the superposition principle
\cite[Theorem~2.5]{Trevisan} applied to \eqref{eq:FP} with the
bounded Borel coefficients $b^\pi,Q^\pi$ yields a process with
marginals $\mu_s$. Adjoin $\rho(s)=\pi(s,X(s))$.

To approximate a given law, note that
$S(x)=(\int_U Q(s,x,u)\,\rho(du))^{1/2}$ is Lipschitz uniformly in
$s,\rho$. Factor $S^2=L_xL_x^*$ with
$L_xv=\int_U\sigma(s,x,u)v(u)\,\rho(du)$ on $L^2(\rho;\R^{m})$.
For self-adjoint finite-rank operators $P_1,P_2$ write
$|P_i|=(P_i^*P_i)^{1/2}$ for the operator absolute value in this argument.
Expansion in their two eigenbases gives
$\||P_1|-|P_2|\|_{\HS}\le\|P_1-P_2\|_{\HS}$, where
$\|\cdot\|_{\HS}$ denotes the Hilbert--Schmidt norm.
Applying this to the symmetric block operators with off-diagonal
blocks $L_x,L_x^*$ gives
$\|S(x)-S(y)\|_{\HS}\le\sqrt2\|L_x-L_y\|_{\HS}\le C|x-y|$.
Continuity of the matrix square root gives local uniform
convergence of $S$ uniformly in $\rho$.

Left averages against a countable determining class give a
predictable version of $\rho$. For the state martingale $M$,
let $S$ denote the square root above at $(s,X(s),\rho(s))$.
For any matrix $A$, $A^+$ denotes its Moore--Penrose inverse.
With an independent $n$-dimensional Brownian motion $W'$, set
\[
d\widetilde W(s)=S^+\,dM(s)+(I_{n}-S^+S)\,dW'(s).
\]
Then $\widetilde W$ has identity bracket and $dM(s)=S\,d\widetilde W(s)$. Solve the perturbed
equations with the same $\rho,\widetilde W$ on the common interval, adding
a fixed control and independent increments where needed.
Stopping on large balls, \eqref{eq:moment} and Gronwall's inequality
give uniform convergence in probability. The control measures
converge as well.
\end{proof}

For a bounded continuous scalar running cost $g$ we use
$g^\nu(s,x)=\int_U g(s,x,u)\,\nu(du)$ for $\nu\in\Prob(U)$.
Given a bounded continuous terminal cost $k$, set
\begin{equation}\label{eq:ordinary}
\BB_{t,r}(g,k)(x)=
 \inf_{\pr\in\PP_{t,x}^r}\E^{\pr}\left[k(X(r))+\int_t^r g^{\rho(s)}(s,X(s))\,ds\right].
\end{equation}
This operator
is continuous by Lemma~\ref{lem:laws}. It satisfies dynamic
programming by disintegration at a deterministic date and
concatenation. A measurable minimizing continuation exists since
the graph of feasible laws is closed with compact sections and
the cost is continuous there. We use the Borel selection theorem
for Borel sets with $\sigma$-compact sections \cite{Kechris},
as in the general dynamic programming framework of \cite{EKT}.
The usual local application of It\^o's formula to a test function therefore gives
$\mathfrak F_g[\BB]=0$ with the prescribed endpoint.

We record the precise scalar comparison consequence used below.
For continuous bounded $v,g$,
\begin{equation}\label{eq:cut}
\mathfrak F_g[v]\ge0
\quad\Longleftrightarrow\quad
v(t,x)\ge\BB_{t,r}(g,v(r,\cdot))(x)\quad(t<r).
\end{equation}
The reversed inequalities also correspond. To see the direction
from left to right compare on $[0,r]$. In the doubled maximum
argument of \cite{CIL} use equal times and spatial penalty
$|x-y|^2/(2\epsilon)+\gamma(\langle x\rangle+\langle y\rangle)$,
$\langle x\rangle=(1+|x|^2)^{1/2}$, with a strict time penalty.
At fixed $\gamma$ the points stay in a compact set. Testing the
matrix inequality with pairs of columns of $\sigma$ at the
same action bounds the diffusion and drift differences together
by $C|x-y|^2/\epsilon+O(\gamma)$. The first term tends to zero
and the cost difference tends to zero locally uniformly in the
action. Removing $\gamma$ gives the comparison. One can first
compare for positive starting times, adding a vanishing singular
penalty at zero, then use continuity. When one compares a
semicontinuous subsolution with a continuous value at zero,
a strictly upward jump from the upper interior limit is
impossible. Otherwise on a small ball maximize
$w(0,y)-M|y-x|^2$ with $M$ large enough for an interior
maximizer. The corresponding upper test, extended in time
by $-Lt$, still touches from above for sufficiently small
positive times by the strict jump. Letting $L$ grow contradicts
the subsolution sign. Reverse the argument for a lower
semicontinuous supersolution. Here tests at zero are relative
to the closed half strip. Conversely use a lower
touch in the right hand side with a nearly minimizing law on
$[t,t+h]$, error $h^2$, or an upper touch and each constant
action in the reversed inequality. It\^o's formula and
\eqref{eq:moment} give the desired sign. Local touches can be
cut off away from the point using the fourth moment. This also
shows that checking the subsolution sign only with constant-action
short intervals suffices.

We next show how to choose a single feedback strategy that
realizes all the evaluations of a continuous field.
\begin{lemma}\label{lem:common}
For a bounded continuous field $\mathbf V$ with terminal $h$, the
following are equivalent.
\begin{enumerate}[(i)]
\item For every cut $t<r\le T$,
\begin{equation}\label{eq:common}
      \mathbf V(t,x)\in\{B_{t,r}^{\pr}[\mathbf V(r,\cdot)](x):\pr\in\PP_{t,x}^r\}.
\end{equation}
\item For each $j\in\X^*$,
\begin{equation}\label{eq:signed}
   j(\mathbf V)(t,x)\ge\BB_{t,r}(j(F),j(\mathbf V)(r,\cdot))(x)\quad(t<r),
          \qquad\text{equivalently}\quad
                     \mathfrak F_{j(F)}[j(\mathbf V)]\ge0 .
\end{equation}
\item From every start there is a law under which
\begin{equation}\label{eq:mart}
            \mathbf V(s,X(s))+\int_t^s F^{\rho(v)}(v,X(v))\,dv
\end{equation}
is a martingale. The laws can be chosen as a Markov family
with a common Borel relaxed feedback.
\end{enumerate}
\end{lemma}
\begin{proof}
The equivalence of (i) and (ii) follows by separation of the
compact convex set in \eqref{eq:common} and \eqref{eq:cut}.
On nested partitions of $[t,T]$ with dense union, concatenate
measurable choices realizing \eqref{eq:common} on successive
intervals. Such choices exist by the closed graph and compact
sections. At partition times \eqref{eq:mart} is a martingale.
Take a weak limit and test its increments on the dense set
against bounded continuous functions of the past. Continuity,
the monotone class theorem and a countable norming subset of
$\X^*$ give the martingale identity at all times. Taking
expectations gives the converse.

We adapt Krylov's Markov selection \cite{Krylov} to obtain
simultaneously
\begin{equation}\label{eq:markov}
\rho(s)=\pi(s,X(s))\quad ds\,d\pr_{t,x}\text{-a.e.},\qquad
\E^{\pr_{t,x}}[f(X(r))\mid\FF_s]=\E^{\pr_{s,X(s)}} f(X(r)),\quad s\le r,
\end{equation}
for bounded Borel $f$ in the raw state-control filtration.
The continuous martingale in \eqref{eq:mart} remains a martingale
after usual augmentation. Its laws form nonempty compact sets
$\mathcal K_0(t,x)$ with Borel graph by the countable tests above.
At deterministic $s$, conditional future laws belong to
$\mathcal K_0(s,X(s))$ almost surely. Conversely, pasting any
Borel choice from these sets preserves \eqref{eq:mart}, by
subtracting the integral up to $s$.

Choose countably many bounded continuous functions determining
probability measures on $\R^{n}$ and a countable uniformly dense
set in $C(U;\R)$. Enumerate the functionals
\[
\pr\longmapsto\E^{\pr}\int_t^T v^k\!\int_U
                 \phi(X(v),u)\,\rho(v,du)\,dv,\qquad
                   k=0,1,\ldots ,
\]
where $\phi$ ranges over the state tests and the action tests
separately. Retain successively the maximizers of each functional
on the preceding set. At each step the graph is Borel with
nonempty compact sections by continuity of the functional and
the measurable projection and selection theorems in \cite{Kechris}.
Conditioning and concatenation are preserved. Indeed a conditional
law failing to maximize on a set of positive probability could
be replaced there by a measurable maximizer, improving the
integral without changing any preceding maximum. The converse
follows by additivity.

Choose a Borel family $\pr_{t,x}$ in the nested intersection.
Polynomial approximation in time gives equality of the expected
control measures and, by continuity, of all one-time state
marginals for laws in this intersection at the same initial pair.
Conditioning gives the second identity of \eqref{eq:markov}.

For $s<T$ put $h_{j}=\min(1/j,T-s)$ and define Borel probabilities
\[
\pi_{j}(s,y)=\frac1{h_{j}}\E^{\pr_{s,y}}\int_s^{s+h_{j}}\rho(v)\,dv .
\]
Take the weak limit where it exists, using one fixed probability
elsewhere and at $T$. This gives a Borel $\pi$. For any selected
law, deterministic $s$ and action test $f$ on the list,
\[
\langle f,\pi_{j}(s,X(s))\rangle=\E\left[
   \left.\frac1{h_{j}}\int_s^{s+h_{j}}\langle f,\rho(v)\rangle\,dv\right|\FF_s\right]
                                  \quad\text{almost surely}.
\]
For almost every $s$, the Lebesgue differentiation theorem and Fubini's theorem yield
almost sure convergence inside the conditional expectation to
the $\FF_s$-measurable $\langle f,\rho(s)\rangle$. Bounded conditional convergence
and the countable tests give the first identity of
\eqref{eq:markov} with the same Borel kernel for all initial pairs.
\end{proof}

\begin{lemma}\label{lem:diagonal}
Assume \hypref{A3}. For a field satisfying \eqref{eq:common}
the following are equivalent to \eqref{eq:direct}.
\begin{enumerate}[(i)]
\item Inequality \eqref{eq:direct} holds for each constant action.
\item $V=B_{q_{\mathbf V}}$, or equivalently $V$ solves \eqref{eq:scalar}
in the viscosity sense.
\item For every cut and every feasible pair,
\begin{equation}\label{eq:conditional}
V(t,x)\le\langle V(r),\mu_r\rangle+
                     \int_{[t,r]\times\R^n\times U}\bigl[f^0(s,y,u)-q_{\mathbf V}(s,y)\bigr]\,d\gamma .
\end{equation}
\end{enumerate}
For any realizing law in Lemma~\ref{lem:common} there is equality
in \eqref{eq:conditional}. For $\mathbf V\in C_b^{1,2}([0,T]\times\R^{n};\X)$,
Definition~\ref{def:direct} is equivalent to \eqref{eq:ehjb}
for some Borel $\pi$.
\end{lemma}

\begin{proof}
Under a realizing law, apply the martingale identity with
evaluation time fixed at the left endpoint of each piece of a
partition, and add the change in evaluation time at its right endpoint.
Continuity into $C^1([0,T];\R)$, path continuity and dominated convergence
give the martingale
\[
V(s,X(s))+\int_t^s \bigl[f^{0,\rho(v)}(v,X(v))-q_{\mathbf V}(v,X(v))\bigr]\,dv .
\]
For any deviation up to $r=t+\delta$, the difference between
$(B_{t,r}^{\pr}[\mathbf V(r,\cdot)](x))(t)$ and
$\E^{\pr}[V(r,X(r))+\int_t^r(f^{0,\rho(s)}(s,X(s))-q_{\mathbf V}(s,X(s)))\,ds]$ is
\[
\E^{\pr}\int_t^r\left[
F^{\rho(s)}(s,X(s))(t)-f^{0,\rho(s)}(s,X(s))
+q_{\mathbf V}(s,X(s))-\Theta_\tau(s,r,X(r))\right]\,ds=o(\delta).
\]
The estimate is uniform on compact sets of starts and over
deviations, by \eqref{eq:moment}. The constant-action tests
therefore give the scalar subsolution property. Along the
realizing law there is equality at all cuts, giving the other
sign. Formula \eqref{eq:cut} gives (iii) and the displayed estimate recovers \eqref{eq:direct}. Scalar comparison gives
the uniqueness in (ii).

For smooth $\mathbf V$ put $R^{u}=\mathbf V_s+\LL^{u} \mathbf V+F(s,x,u)$. By \eqref{eq:signed},
$\min_{u\in U} j(R^{u})\le0$ for all $j$. Separation shows that the compact
convex set of averages of $R^{u}$ contains zero. Choose a Borel
averaging kernel by compactness. Expansion of \eqref{eq:direct}
for each constant action gives $R^{u}(s,x)(s)\ge0$. Thus the
kernel is supported on the minimizers in \eqref{eq:ehjb}.
Conversely, the conditions in \eqref{eq:ehjb} imply the viscosity signs
in \eqref{eq:signed} and the equation in (ii). This argument
does not need solvability of the martingale problem for a
prescribed discontinuous minimizing selector.
\end{proof}

We now construct the greatest graph solution. In doing so,
we allow a slight generalization of \eqref{eq:review}. Let the
successive waiting times be $\mathcal T_i/N$, independent of the controls
chosen at the corresponding decision times. The $\mathcal T_i$ are i.i.d.
with survival function $S$ and density $g$,
\begin{equation}\label{eq:renew}
S(v)=\exp\left(-\int_0^v \alpha_{\rm w}(\ell)\,d\ell\right),\qquad
g=\alpha_{\rm w}S,\qquad 0<\alpha_-\le \alpha_{\rm w}(v)\le \alpha_+<\infty ,
\end{equation}
where $\alpha_{\rm w}$ denotes a Borel hazard rate. We then have
\begin{equation}\label{eq:RN}
\begin{aligned}
R_N^{\pr}[w](t,x)=\E^{\pr}\bigg[&S_N(T-t)h(X(T))
   +\int_t^T S_N(s-t)F^{\rho(s)}(s,X(s))\,ds\\
   &+\int_t^T g_N(s-t)w(s,X(s))\,ds\bigg],
\end{aligned}
\end{equation}
where $S_N(v)=S(Nv)$ and $g_N(v)=Ng(Nv)$. Definition~\ref{def:general}
corresponds to $\alpha_{\rm w}=1$. We use the same hazard in each construction.
All results of Sections~\ref{sec:intro} and~\ref{sec:main} hold
with \eqref{eq:RN}. The greatest graph is thus independent of
the hazard under \eqref{eq:openrepresentation} or
\eqref{eq:fullequality}. We make no such claim in general.

\no\prf{thm:existgraph}
We prove (i) here and complete (ii) in Section~\ref{sec:reduction}.
By Lemma~\ref{lem:laws}, $\Ka_N[w]$ is Hausdorff continuous in
$(t,x,N)$. For measurable $g$ use continuity of translations
and dilations in $L^1(\R;\R)$ and the fixed time marginal.
The same holds for $\Rs_{N,\epsilon}[w]$, since boundary
points can be approximated by mixing with a minimizer to
obtain a strict inequality.

Equip $\X$ with the equivalent strictly convex norm
$|v|_*^2=\|v\|^2+\sum_{i\ge1}2^{-i}|\langle j_i,v\rangle|^2$, with $(j_i)$
a countable norming subset of the dual unit ball. Projection
onto a compact convex set is unique and depends continuously
on both the point and the set, by sequential compactness.
We shall also use an affine embedding of the laws in $\ell^2(\mathbb N;\R)$
by integrating a countable determining class of bounded continuous
tests of norm one with weights $2^{-i}$. On compact sets the
inverse is continuous. Projecting a given law in this embedding
onto the admissible sets of Lemma~\ref{lem:laws} extends it
to a continuous admissible kernel. Consequently any strict
continuous error bound convex in the law and feasible at each
point can be met by a continuous kernel. Indeed extend locally
and use a locally finite partition of unity. For exact attainment
of a given continuous field we use the Borel selection theorem.

\step{Finite-rate existence}
In \eqref{eq:RN} leave the terminal term unchanged and replace
the lower integration limit by $(t+\delta)\wedge T$, $\delta>0$.
Use the notation $R_{N,\delta}^{\pr}$. In the resulting compact convex
attainable set keep the profiles within $\epsilon/(3N)$ of
the minimal current cost. Denote that set by $D[v](z)$ for a
given continuation $v$. In the strictly convex norm solve
\begin{equation}\label{eq:delay}
         v(z)=\proj_{D[v](z)}0 .
\end{equation}
Solve backwards on strips of length $\delta$, since the right hand
side uses only times at least $\delta$ later. Hausdorff continuity
gives continuity up to the endpoints. By strip induction
$d(t)=\sup_{x\in\R^n}\|v(t,x)\|$ is finite and satisfies
$d(t)\le C+C_N\int_t^T d(s)\,ds$, uniformly in $\delta$.

At each start a plan realizing the projection has
$\|R_N^{\pr}[v]-v\|\le C_N \delta$ and excess cost at most
$\epsilon/(3N)+2C_N\delta$. By the local extension and mixing argument
choose a continuous kernel $\pr_z$ with these bounds, increasing
$C_N$ by one. Solve
\begin{equation}\label{eq:meanlaw}
          w(z)=R_N^{\pr_z}[w](z).
\end{equation}
On $C_b([0,T]\times\R^n;\X)$ this is a contraction with constant at most $1-S(NT)$,
hence $\|w-v\|_\infty\le C_N \delta/S(NT)$. Choose $\delta$ small enough
that the final error is at most $\epsilon/N$. This proves
\eqref{eq:coS} with exact attainment. The choice of $\delta$ need
not be uniform in $N$.

\begin{lemma}\label{lem:unroll}
For any approximation $w$, any approximate profile $p$ at $(t,x)$ and any
first plan realizing it, there is an admissible concatenation
$\widehat{\pr}$ such that
\begin{equation}\label{eq:unroll}
p=p_{\widehat{\pr}}=
    \E^{\widehat{\pr}}\!\left[h(X(T))+\int_t^T F^{\rho(s)}(s,X(s))\,ds\right].
\end{equation}
At each subsequent decision the new expected remaining profile,
given the time, state and history before sampling the next plan,
is $w(s,X(s))$. All such profiles belong to a common compact set in
$\X$, also for converging data with common bounds and moduli.
\end{lemma}

\begin{proof}
Choose a Borel kernel realizing \eqref{eq:meanlaw}. Sample the
first plan, retain its path and control until the first arrival,
then restart from the observed state with a new plan sampled
from the kernel, using fresh waiting times. This construction
uses stopped histories only. The number of arrivals on a
finite interval is dominated by a Poisson count of rate $N\alpha_+$,
as seen by thinning. The state martingale tests hold by stopping
and conditioning on each piece, first for finitely many arrivals,
then by bounded convergence. Their projection to the state-control
coordinates gives a feasible law.

The accumulated cost plus $w$ at successive reviews before the
next sampling is a bounded discrete-time martingale with initial
value $p$ and last value the total cost. This is exactly
\eqref{eq:RN}, including the terminal event. It proves
\eqref{eq:unroll} and the assertion about subsequent reviews.
Boundedness and the common moduli in $\tau$ of $F,h$ give
compactness by the Arzel\`a--Ascoli theorem, also for the derivatives under
\hypref{A3}. This includes $w(z)$ at each $z$ by \eqref{eq:coS}.
\end{proof}

By Lemmas~\ref{lem:laws} and~\ref{lem:unroll}, the upper limit
\eqref{eq:limgraph} has nonempty fibres, is compact over compact
sets and consists of attainable profiles. Diagonal selection with
$N\ge j$, $\epsilon\le1/j$ and errors in the initial pair and
profile at most $1/j$ shows that $\Graph$ is closed. To generate
it by one sequence, enumerate a countable dense subset of its
graph. At stage $j$ approximate each of its first $j$ points
with these accuracies and concatenate the finite lists of
approximations. The resulting upper limit contains the dense
subset and is contained in $\Graph$.

Compactness holds also for $\Graph^{\mathrm{st}}$. A singleton upper limit
gives continuity and locally uniform convergence by sequential
compactness. Under \hypref{A3} the common compact range in
$C^1([0,T];\R)$ has the same topology in $C([0,T];\R)$, so both spaces give
the same approximations and limits.

\step{A finite-rate criterion for uniqueness}
For a compact nonempty set $K$ of starts let $d_j(K)$ be
the supremum of $\|p_1-p_2\|_\X$ over two approximate profiles of possibly
different approximations with $N_i\ge j$, $\epsilon_i\le1/j$,
and starts $z_i$ within $1/j$ of the same point of $K$.
Then
\begin{equation}\label{eq:widthN}
         \lim_{j\to\infty} d_j(K)=\max_{z\in K}\diam_\X\Graph(z).
\end{equation}
Indeed, pairs approaching the supremum have a common limiting
initial pair along a subsequence. Conversely, any two profiles
in a fibre can be approximated separately. The same proof applies
to $\Graph^{\mathrm{st}}$ if both sets of data may vary within $1/j$ of
the limiting data in a metric for the specified convergence.

\step{Connectedness}
Approximate two points in $\Graph(z)$ by profiles at initial
pairs tending to $z$. At each index interpolate the two initial
pairs, rates and fields linearly, writing $z_\theta,N_\theta,
b_\theta=(1-\theta)w_0+\theta w_1$, $0\le\theta\le1$.
Let $a$ be the larger of the two tolerances. In the delayed
construction \eqref{eq:delay} take a common delay $\delta$ and let
$D_\theta[v](z)$ use the error $2a(1+|x|)/N_\theta$.
As before the sets depend continuously on the parameters.

For $i=0,1$ put $E_i=w_i-\proj_{D_i[w_i]}b_i$, pointwise.
The omitted integral is $O(\delta)$ uniformly, with constants allowed
to depend on the two rates. Since $w_i(z)$ is attainable
within the original tolerance, its delayed evaluation belongs
to $D_i[w_i](z)$ for small $\delta$. Hence $\|E_i\|_\infty\le C\delta$.
Interpolate these continuous errors linearly and solve
\begin{equation}\label{eq:homotopy}
v_\theta(z)=\proj_{D_\theta[v_\theta](z)} b_\theta(z)
                                         +E_\theta(z).
\end{equation}
The strip construction gives joint continuity, $v_i=w_i$
at the endpoints and a uniform bound as $\delta\downarrow0$.
Restoring the omitted integral and applying the continuous
kernel construction above gives laws $\pr_{\theta,z}$ with
\[
\|R_{N_\theta}^{\pr_{\theta,z}}[v_\theta](z)-v_\theta(z)\|\le C\delta,
\quad\text{and excess cost at most }2a(1+|x|)/N_\theta+C\delta .
\]
The fixed point $\widehat v_\theta=R_{N_\theta}^{\pr_{\theta,z}}[\widehat v_\theta]$
is jointly continuous, since the contraction factor is at most
$1-S\bigl(T\max(N_0,N_1)\bigr)$. Take $\delta$ so small that
$\sup_{0\le\theta\le1}\|\widehat v_\theta-v_\theta\|_\infty\le C'\delta<a/\bigl[10\max(N_0,N_1)\bigr]$
and $C\delta$ satisfies the same bound. These are
$(N_\theta,4a)$ approximations. Their sets of approximate
profiles at $z_\theta$ are convex and Hausdorff continuous
in $\theta$, so their union is connected. At each endpoint
the original first law is still within tolerance and gives
a profile within $C'\delta$ of the original one.

If $\Graph(z)$ admitted a separation, choose disjoint open
neighborhoods of its two compact parts and points in different
parts. The connected sets just constructed must leave those
neighborhoods. By Lemma~\ref{lem:unroll} a sequence of exit
points has a limit. The rates tend uniformly to infinity and
the starts tend uniformly to $z$, so this limit belongs to
$\Graph(z)$, a contradiction.

\step{Restriction to $\tau\le t$}
Change $F$ only for $\tau>s$. For an approximation $w$ choose
a continuous kernel with $\|R_N^{\pr_z}[w]-w\|_\infty\le\delta$
by the preceding extension and mixing argument. Let $v,\tilde v$
be its exact evaluations before and after the change. Then
$\|v-w\|_\infty\le\delta/S(NT)$ by contraction. By \eqref{eq:unroll},
$v,\tilde v$ agree on $\tau\le t$, also after any common first
plan. Take $\delta/S(NT)\le\epsilon/(4N)$. Thus all diagonal
costs, with $w$ before the change and $\tilde v$ afterwards,
differ by at most $\epsilon/(4N)$. This gives \eqref{eq:coS}
for $\tilde v$ with tolerance $2\epsilon$ and retains every
original first plan at that tolerance. Their profiles on $[0,t]$
differ by at most $\epsilon/(4N)$ in restriction norm. This
passes to moving starts by the common evaluation modulus,
including derivatives at $t=0$ since the change and its derivative
vanish there. Reverse the change for the opposite inclusion.

\subsection{Scalar comparison and the equilibrium property}\label{sec:reduction}
Assume \hypref{A3} from here on. Throughout this subsection,
constants and vanishing errors are uniform over the common
bounds and moduli of Section~\ref{sec:basicresults}.
For a concatenation as in Lemma~\ref{lem:unroll}, denote the underlying
probability space by $(\Omega,\mathcal F,\widetilde{\pr})$. Thus
$\widehat{\pr}=\widetilde{\pr}\circ(X,M^\rho)^{-1}$. Write
$T_0=t$, $T_i=T_{i-1}+\mathcal T_i/N$ for $i\ge1$ and set
\[
\FF_s^{\rm arr}=\sigma\big(\{T_i\le v\}:i\ge1,\ t\le v\le s\big).
\]
Let $\mathbb H=\{\mathcal H_s\}_{t\le s\le T}$ be the usual augmentation of
$\{\FF_s\vee\FF_s^{\rm arr}\}_{t\le s\le T}$, where $\FF_s$ is generated
by the state and control measure up to $s$. For this concatenation,
$\E=\E^{\widetilde{\pr}}$. The counting process has $\mathbb H$-predictable intensity
\[
\nu_N(s)=N\alpha_{\rm w}\big(N(s-T_{i-1})\big)\quad(T_{i-1}<s\le T_i),
                  \qquad N\alpha_-\le\nu_N(s)\le N\alpha_+ .
\]
This follows on each piece by conditioning on the sampled
plan and using $g_N/S_N$. Unobserved parts of the plan and
future waiting times are excluded from the filtration.
For a field $w=w_N$ put
\[
  V_N(s,y)=w_N(s,y)(s),\qquad q_N(s,y)=q_{w_N}(s,y).
\]

\begin{lemma}[One scalar problem for all plans]\label{lem:nearclock}
For every approximate profile $p$ and its concatenation with occupation
$\gamma_N$ there are numbers $\eta_N\downarrow0$, independent
of the starts, fields and first plans, such that
\begin{equation}\label{eq:preopt}
\begin{aligned}
p&=p_{\gamma_N},\qquad |p(t)-J_{q_N}(\gamma_N)|\le\eta_N,\\
0&\le J_{q_N}(\gamma_N)-B_{q_N}(t,x)
                \le \eta_N+C\epsilon(1+|x|).
\end{aligned}
\end{equation}
In particular $|V_N(t,x)-B_{q_N}(t,x)|\le2\eta_N+C\epsilon(1+|x|)$.
\end{lemma}

\begin{proof}
\step{The chosen law}
Along the concatenation let $Y=h(X(T))+\int_t^T F^{\rho(s)}\,ds$,
$M(s)=\E[Y\mid\mathcal H_s]$ and $D(s)=M(s)-\int_t^s F^{\rho(v)}\,dv$.
We suppress the state arguments. The martingale has a
c\`adl\`ag version in $\X$. Indeed the range of $Y$ lies in a
fixed compact set by the bounds used in Lemma~\ref{lem:unroll}.
Approximate it uniformly by simple variables and regularize their
finitely many scalar conditional probabilities. The resulting
versions converge uniformly outside one null set by the uniform
error bound at rational times. We use the usual augmentation.

For each norm-one $j\in\X^*$ the sum of expected squared jumps
of $j(M)$ is bounded by a constant independent of the rate. Given
$\mathcal H_{T_i-}$, including $T_i$ and the continuous state at that
date, the conditional mean of $D(T_i)$ on $\{T_i<T\}$ is
$w(T_i,X(T_i))$. This uses the fresh restart in
Lemma~\ref{lem:unroll}, even if the right-continuous filtration
reveals an initial randomization at the arrival. Jensen's inequality
for conditional expectations and the compensation formula therefore give
\begin{equation}\label{eq:loss}
\begin{aligned}
N\alpha_-\,\E\int_t^T |j(D(s-)-w(s,X(s)))|^2\,ds
&\le \E\sum_{i\ge1:\,T_i<T}|j(D(T_i-)-w(T_i,X(T_i)))|^2\\
&\le\E\sum_{i\ge1:\,T_i<T}|\Delta(j(M))(T_i)|^2\le C .
\end{aligned}
\end{equation}
Both profiles take values in a fixed compact set, by convexity
of the bounds and common moduli for conditional future costs.
On its difference set the norm is approximated uniformly by
a maximum of finitely many absolute linear functionals of norm
one. Apply \eqref{eq:loss} to this finite list, then improve
the approximation. Since left limits agree almost everywhere,
\begin{equation}\label{eq:occupyd}
          \E\int_t^T\|D(s)-w(s,X(s))\|_\X\,ds=o(1).
\end{equation}
This estimate uses no spatial modulus of $w$. Changing the
evaluation time separately in every payment and applying Fubini's theorem, we obtain
\[
p(t)=\E\left[H_0(X(T))+\int_t^T
             \bigl(f^{0,\rho(s)}(s,X(s))-[D(s)]'(s)\bigr)\,ds\right].
\]
Here $[D(s)]'(s)$ differentiates the remaining profile in
$\tau$ at $\tau=s$, keeping the running time fixed. Only
payments at dates $v\ge s$ enter. Together with \eqref{eq:occupyd} this proves
the first line of \eqref{eq:preopt}.

\step{Any competing law}
Fix $\pr\in\PP_{t,x}^T$, independent of a fresh clock, and retain its
entire path and control through the arrivals. At each $T_i<T$
the continuation of this competitor, conditional on its past,
is admissible. Compare it until the next arrival with the profile
at $T_i$, using $p$ at $t$ and $w(T_i,X(T_i))$ thereafter.
The expected sum of the tolerances is at most
$C\epsilon(1+|x|)$ by \eqref{eq:moment} and the intensity bound.
Let $\delta_s k=k(s)$ and let $\bar L_N(s)$ be the expectation
of the evaluation functional at the last decision on $[t,s]$. With
$\kappa=\sum_{i\ge1}g^{*i}$ the renewal density and $\kappa_N(v)=N\kappa(Nv)$,
\begin{equation}\label{eq:last}
\bar L_N(s)= S_N(s-t)\delta_t+
         \int_t^s \kappa_N(v-t)S_N(s-v)\delta_v\,dv .
\end{equation}
Summing the comparisons over $i\ge0$ with $T_i<T$ gives
\begin{equation}\label{eq:summed}
p(t)\le C\epsilon(1+|x|)+\E^{\pr}\!\left[
\bar L_N(T)h(X(T))+\int_t^T
\bigl(\bar L_N(s)F^{\rho(s)}-\bar L_N'(s)w(s,X(s))\bigr)\,ds\right].
\end{equation}
To check the sign, at an arrival the previous evaluation of $w$
enters positively and its new evaluation negatively. Their difference
has time density $-\bar L_N'$ in expectation. Since
$\|\delta_v-\delta_r\|_{\X^*}\le|v-r|$, we may substitute
$S_N(a)=1-\int_0^a g_N(r)\,dr$ in \eqref{eq:last} and apply
Fubini's theorem in $\X^*$. The renewal equation $\kappa=g+\kappa*g$ then
gives, for a.e.\ $s\in[t,T]$ and all $k\in\X$ simultaneously,
\begin{equation}\label{eq:lastprime}
\bar L_N'(s)k=g_N(s-t)[k(s)-k(t)]
+\int_t^s \kappa_N(v-t)g_N(s-v)[k(s)-k(v)]\,dv .
\end{equation}
The operator acts on the given value $w(s,X(s))$. No derivative
of this field in its state or running time occurs.

\step{The contribution of the change of evaluation time}
Let $m_1=\int_0^\infty S(v)\,dv=\int_0^\infty v g(v)\,dv$.
We record the elementary bound
\begin{equation}\label{eq:renewmix}
             |\kappa(v)-1/m_1|\le 2\alpha_+e^{-\alpha_-v}
                     \quad\text{for a.e. }v>0 .
\end{equation}
The age process of the unit clock increases with speed one
and resets to zero at rate $\alpha_{\rm w}$. Its stationary density is
$S/m_1$. Indeed from this initial density the first arrival
density is $S(v)/m_1$, by integrating $g(y+v)$ over $y\ge0$.
The renewal equation then gives constant arrival density
$1/m_1$. Splitting at the last arrival gives again the density
$S/m_1$. Couple this process with one starting at age zero,
using common Poisson proposals of rate $\alpha_+$ and uniform
acceptance variables. An independent thinning of rate $\alpha_-$
is always accepted by both, and thereafter they agree.
Their expected intensities are $1/m_1$ and $\kappa(v)$, proving
\eqref{eq:renewmix}.

If $\mathcal K$ is the common compact profile range, enlarged
to include $F,h$, then
\begin{equation}\label{eq:replacement}
\sup_{t\le s\le T,\,k\in\mathcal K}|\bar L_N(s)k-k(s)|\le C/N,\qquad
\int_t^T\sup_{k\in\mathcal K}|\bar L_N'(s)k-k'(s)|\,ds=o(1).
\end{equation}
For the first inequality the expected age is at most
$1/(N\alpha_-)$. For the second put $b=N(s-t)$ in \eqref{eq:lastprime}.
Replacing each increment by the elapsed time times $k'(s)$
leaves the coefficient
$bg(b)+\int_0^b \kappa(b-v)v g(v)\,dv$.
It is bounded and tends essentially to one by
\eqref{eq:renewmix} and exponential tails. The replacement error
is bounded by
\[
bg(b)\omega(b/N)+\alpha_+\int_0^b v g(v)\omega(v/N)\,dv ,
\]
with $\omega$ a common bounded modulus for $k'$. This proves
the integrated assertion uniformly in $t$, including the initial
layer. For the exponential clock the argument reduces to
$\bar L_N'(s)k=\int_t^s Ne^{-N(s-v)}k'(v)\,dv$.
Using \eqref{eq:replacement} in \eqref{eq:summed} and taking the
minimum over $\pr\in\PP_{t,x}^T$ proves the second line of \eqref{eq:preopt}, after
enlarging the vanishing error.
\end{proof}

\medskip\no\prf{thm:intrinsic}
Write $\gamma_N(ds,dy,U)=ds\,\mu_s^N(dy)$ for the state occupation
of the concatenation. Attach the label $w_N(s,y)$ by setting
\begin{equation}\label{eq:occN}
\widehat\gamma_N(ds,dy,du,dk)
   =\gamma_N(ds,dy,du)\delta_{w_N(s,y)}(dk).
\end{equation}
Let $\mathcal L_{\mathscr C}$ be the set of simultaneous limits
$(t,x,p,\widehat\gamma)$ of initial pairs, approximate profiles and
these measures along a defining sequence for $\mathscr C$. Use narrow
convergence after extension by zero. By \eqref{eq:moment} and
Lemmas~\ref{lem:laws} and~\ref{lem:unroll}, this set is compact
over compact sets and projects onto $\mathscr C$. The projection of
$\widehat\gamma$ is feasible, with labels in $\mathscr C(s,y)$ almost everywhere
by \eqref{eq:limgraph}. The argument also applies to $\mathscr C=\Graph^{\mathrm{st}}$
using all sequences at converging data.

Fix such a limit and index a realizing subsequence by its rates
$N\to\infty$. Thus $\epsilon_N\to0$,
\[
(t_N,x_N,p_N,\widehat\gamma_N)\to(t,x,p,\widehat\gamma),\qquad
p_N\in\Rs_{N,\epsilon_N}[w_N](t_N,x_N).
\]
For any admissible law from $(t_N,x_N)$ the process
\[
B_{q_N}(v,X(v))+\int_{t_N}^v\bigl[f^{0,\rho(s)}(s,X(s))-q_N(s,X(s))\bigr]\,ds
\]
is a submartingale. Integration by parts with $\psi\ge0$ gives
\begin{equation}\label{eq:precut}
\begin{aligned}
&\psi(t_N)p_N(t_N)\le
\E\big[\psi(r)V_N(r,X(r))\big]\\
&\qquad\qquad \qquad\;\;+\E\!\int_{t_N}^r\!\!\bigl[\psi(s)\big(f^{0,\rho(s)}(s,X(s))\!-\!q_N(s,X(s))\big)
\!-\!\psi'(s)V_N(s,X(s))\bigr] ds\!+\!o(1).
\end{aligned}
\end{equation}
The replacements of $B_{q_N}$ by $p_N(t_N)$ initially
and $V_N$ thereafter cost at most
$C_\psi\bigl[\eta_N+\epsilon_N\E\sup_{t_N\le s\le r}(1+|X(s)|)\bigr]$ by \eqref{eq:preopt}.
For the concatenated law even the total expected increase of
the submartingale is at most $\eta_N+C\epsilon_N(1+|x_N|)$.
Thus \eqref{eq:precut} is then an equality up to $o(1)$.

Approximate any given competing law at the moving starts by
Lemma~\ref{lem:laws}, with the same final cut $r$. Attach the
same $w_N$ to its occupation and its endpoint, and take weak
limits. They provide $\varpi,\xi$ in \eqref{eq:wdev} for all
$\psi$ simultaneously. For the chosen law and a prescribed
$r<T$, \eqref{eq:occupyd} gives deterministic $r_N\to r$ with
$\E\|D(r_N)-w_N(r_N,X(r_N))\|_\X\to0$ by averaging on
shrinking intervals. At $T$ use $r_N=T$. Thus
\[
p_N=\E\!\left[\int_{t_N}^{r_N}F^{\rho(s)}\,ds+
              w_N(r_N,X(r_N))\right]+o(1)
                     \quad\text{in }\X .
\]
Pass to a limit of the labelled endpoints and use
\eqref{eq:precut} with this same cut and law. The time marginals
are Lebesgue measure, and \eqref{eq:moment} fixes the limiting
endpoint marginal. This proves \eqref{eq:Bprofile} and equality
in \eqref{eq:wdev} at every $r$ with the same $\widehat\gamma$.

\step{An identity for the conditional occupation measures}
One can retain more information about the chosen law. For almost
every $s\in(t,T)$ there is a measurable probability kernel $D^*(s)$
on the section
\[
\mathcal L_{\mathscr C}(s)=
\{(\tilde y,\tilde p,\widehat\gamma'):(s,\tilde y,\tilde p,\widehat\gamma')\in\mathcal L_{\mathscr C}\}.
\]
With $\widehat\gamma=ds\,\widehat\gamma(s)$, we have
\begin{equation}\label{eq:markrestart}
(\tilde y,\tilde p)_\#D^*(s)=(y,k)_\#\widehat\gamma(s),\qquad
\int_{\mathcal L_{\mathscr C}(s)}\widehat\gamma'\,D^*(s,d\tilde y,d\tilde p,d\widehat\gamma')
=\widehat\gamma|_{[s,T]} .
\end{equation}
Indeed let $\widehat\gamma_N^{s,y}$ be the labelled occupation from
$(s,y)$ using $w_N(s,y)$ at the first decision. This is Borel
by iteration. Push $ds\,\mu_s^N(dy)$ forward by
$(s,y)\mapsto(s,y,w_N(s,y),\widehat\gamma_N^{s,y})$. Tightness and
disintegration give $ds\,D^*(s)$ along a subsequence, with
the stated support and first marginal.

For a bounded continuous test $H$ of an occupation write
$H^N(v):\Omega\to\R$ for its evaluation along the original concatenation,
averaged over $\rho(v)$ and with label $w_N(v,X(v))$. For a
continuous time test $\phi$, restart at each arrival and
compensate to obtain
\begin{equation}\label{eq:campbell}
\begin{aligned}
\E\int_{t_N}^T\phi(s)\langle H,\widehat\gamma_N^{s,X(s)}\rangle\,ds
&=\E\sum_{i\ge1:\,t_N<T_i<T}\frac{\phi(T_i)}{\nu_N(T_i)}
                   \int_{T_i}^T H^N(v)\,dv\\
&=\E\int_{t_N}^T H^N(v)
      \sum_{i\ge1:\,t_N<T_i\le v}\frac{\phi(T_i)}{\nu_N(T_i)}\,dv .
\end{aligned}
\end{equation}
In the first equality condition the future integral on the
history just before the new plan is sampled. The factor
$1/\nu_N$ is predictable. The sum in the last integral
differs from $\int_{t_N}^v\phi(s)\,ds$ in $L^2(\Omega;\R)$ by at most
$\|\phi\|_\infty\sqrt{T/(N\alpha_-)}$ by the compensated counting
martingale isometry. No independence from $H^N(v)$ is required.
Pass to the limit and use Fubini's theorem and a countable determining
class of tests. This proves the second identity. It describes
averaged remaining occupations and does not assert a Markov
property for each limiting path law.

\step{A comparison of labels when the covariance is common}
There is additional information in \eqref{eq:occN} on intervals
where all actions have the same $Q$, even if $Q$ is singular.
Suppose on a relative neighborhood of $[t,r]$ that
\[
\bigl[b(s,y,u)-b(s,y,v)\bigr]\bigl[b(s,y,u)-b(s,y,v)\bigr]^\top\le L^2 \mathbf d_U(u,v)^2 Q
                    \qquad(u,v\in U) .
\]
For a member of $\mathcal L_{\mathscr C}$ at fixed data and a Borel
feedback $c:[t,r]\times\R^n\to U$, the lift in \eqref{eq:wdev} can be
chosen so that, with $\operatorname{pr}(s,y,u,k)=(s,y,k)$,
\begin{equation}\label{eq:labelentropy}
\operatorname{Ent}\big(\operatorname{pr}_\#(\widehat\gamma|_{[t,r]})\mid
                  \operatorname{pr}_\#\varpi\big)
 \le \tfrac12 (r-t)L^2
               \int_{[t,r]\times\R^n\times U\times\X}\mathbf d_U(u,c(s,y))^2\,d\widehat\gamma .
\end{equation}
For measures $m,\widetilde m$ of equal mass on $E$, we use
$\operatorname{Ent}(m\mid\widetilde m)=\int_E\log(dm/d\widetilde m)\,dm$
if $m\ll\widetilde m$, and infinity otherwise.

First take a continuous relaxed kernel $\pi:[t,r]\times\R^n\to\Prob(U)$
and set $\pi(s,y)=\pi(t,y)$ for $0\le s<t$. For $r>t$ and all
large $N$ we work on $[t_N,r]$. Change the drift of the
concatenation to $b^\pi$ by the stochastic exponential
against the state martingale with integrand $(b^\pi-b^\rho)^\top Q^+$.
Indeed $D=b^\pi-b^\rho$ belongs to the range of $Q$ and
\[
D^\top Q^+D\le L^2\int_{U\times U} \mathbf d_U(u,v)^2\,\rho(s,du)\,\pi(s,X(s),dv)
\]
by Jensen's inequality. The change is reversible, and the new state law
is unique as in Corollary~\ref{cor:occ}(i). The entropy of
the original probability relative to the new one equals
$\frac12\E\int_{t_N}^{r} D^\top Q^+D\,ds$ under the original law.
Project to an independent uniform time on $[t_N,r]$, the state and the same
label $w_N(s,X(s))$. Entropy decreases by Jensen's inequality. Multiply by
the interval length and pass to the limit by continuity of $\pi$,
uniqueness in law and lower semicontinuity of entropy. This
gives \eqref{eq:labelentropy} averaged over $\pi(s,y)$.

Approximate $\delta_{c(s,y)}$ for Borel $c$ by continuous relaxed
kernels in mean squared distance under both state occupations,
using Lusin's theorem and a partition of unity. The same entropy
bound under the competing law gives convergence of the approximating
state laws in total variation by Pinsker's inequality. Thus
their state-action occupations converge narrowly, and taking
limits of the labelled measures gives \eqref{eq:labelentropy}.

\step{Viscosity inequalities and maximality}
At a lower contact of $L_{\psi,j}$ with $\phi$, use a
minimizing profile and add $j$ applied to \eqref{eq:Bprofile}
to equality in \eqref{eq:wdev} at $t+h$. The endpoint is
bounded below by $\phi$ and $D_\psi\ge d_\psi^-$. Divide by $h$
and use \eqref{eq:FP} to get
\[
0\ge\min_{u\in U}
 \bigl[(\pp_t+\LL^{u})\phi(t,x)+\psi(t)f^0(t,x,u)+j(F(t,x,u))+d_\psi^-(t,x)\bigr].
\]
At an upper contact of $\psi \overline V$ use a maximizing profile
and \eqref{eq:wdev} with each constant action. Since
$D_\psi\le d_\psi^+$ this gives the other sign in
\eqref{eq:twosupports}. The fourth moment in \eqref{eq:moment}
allows localization, and the required semicontinuities of
the supports and sources follow from compactness.

For any graph passing the viscosity test take $\psi=0$.
Scalar comparison with the lower semicontinuous supersolution
as in \eqref{eq:cut} gives $\langle j,p\rangle\ge\min_{\gamma\in\mathcal A_{t,x}}\langle j,p_\gamma\rangle$ for
every $j$. The feasible profiles form a compact convex set.
Separation gives the last inclusion in \eqref{eq:incl} and
a common compact range for all graphs.

For either test close the union of all graphs passing it.
For the forward test take limits of the witnessing measures
using \eqref{eq:moment}, extracting endpoints separately at
each cut. The equalities pass by absence of time atoms. Approximate
competitors by Lemma~\ref{lem:laws}. Mixing witnesses, including
the labels for each fixed competitor, gives convex fibres.

For the viscosity test, at a strict lower contact approximate
the minimizing profile by members of the union. Minimize
their lower supports minus the test on a small compact
neighborhood. Strictness forces the minimizers to approach
the contact. The lower limit of their $d_\psi^-$ is bounded
below by that of the closed union by compactness. This gives
the supersolution inequality. For upper contacts use maxima
and the reverse bound for $d_\psi^+$. Adding a fourth power
ensures strictness. Closed convexification of each fibre
preserves the supports and closedness, the latter by compactness
of probabilities on the common compact range.

At a singleton, closedness and compact range give continuity.
With $\psi=0$ the first test for all $j$ gives \eqref{eq:signed}.
Taking $j=0$ and $\psi=1$ in both tests gives
\eqref{eq:scalar}. Lemmas~\ref{lem:common} and~\ref{lem:diagonal}
yield the continuous equilibrium.
\stopprf

\no\textbf{Completion of the proof of Theorem~\ref{thm:existgraph}
and Theorem~\ref{thm:intrinsic}.}
We have proved one direction for a singleton. Conversely let
$\mathbf V$ be a continuous equilibrium. A law realizing all deterministic
cuts gives $R_N^{\pr}[\mathbf V]=\mathbf V$ by independent averaging. For any competing
law, \eqref{eq:conditional} and the error calculation of
Lemma~\ref{lem:diagonal} give
\[
   (B_{t,t+d}^{\pr}[\mathbf V(t+d,\cdot)](x))(t)-V(t,x)\ge-d\,\omega_z(d),
\]
where the nonnegative errors are bounded and tend to zero
as $d\to0$ uniformly on compact sets of starts. Integrate
against the law of $\min(\mathcal T_1/N,T-t)$ and multiply by $N$.
The bound tends to zero locally uniformly by integrability
of $\mathcal T_1$ and is bounded globally. Division by $1+|x|$ makes
the convergence uniform. Thus $\mathbf V$ itself satisfies
\eqref{eq:coS} for a sequence $\epsilon_N\to0$. Every attainable
point tends to $\mathbf V$ locally uniformly by \eqref{eq:moment} and
continuity. This proves that $\mathbf V$ gives a singleton solution,
hence passes both tests. The classical assertion follows from
Lemma~\ref{lem:diagonal}.
\stopprf

\section{Well-Posedness under Non-Exponential Discounting}\label{sec:wp}
\subsection{Continuous equilibria with an absorbing set}\label{sec:open}
\no\prf{thm:open}
We estimate the oscillation at decision times. For a time-space point $(t_0,x)$ write
\[
D_r(t_0,x)=[t_0,t_0+4r^2]\times\overline B_{2r}(x),\qquad
D'_r(t_0,x)=[t_0+5r^2/4,t_0+7r^2/4]\times B_{r/2}(x).
\]
By \eqref{eq:coS}, $w_N(z)\in\Rs_{N,\epsilon}[w_N](z)$ for every
$z$, so the following oscillation includes that of $w_N$.
For a scalar linear functional $j$ of norm at most one define
\[
\Omega_N(D,j)=\sup\{\langle j,p\rangle:z\in D,\ p\in\Rs_{N,\epsilon}[w_N](z)\}
          -\inf\{\langle j,p\rangle:z\in D,\ p\in\Rs_{N,\epsilon}[w_N](z)\}.
\]

\begin{lemma}\label{lem:openosc}
Suppose that, for some $0<\kappa\le K$, the drift and covariance on $D_r$ satisfy
$|b(s,y,u)|\le K$, $\kappa I_{n}\le Q(s,y,u)\le K I_{n}$ for all
actions, $0<r\le1$, $t_0+4r^2\le T$. Suppose the approximate profiles
and running costs are bounded by $K$ in norm. There are
$\nu\in(0,1)$ and $C<\infty$ depending only on these bounds,
$\kappa$, the clock bounds and the dimension such that, if $Nr^2\ge1$,
\begin{equation}\label{eq:openosc}
   \Omega_N(D_{r/4},j)\le(1-\nu)\Omega_N(D_r,j)
                              +Cr^2+\frac C{Nr^2}.
\end{equation}
The constants do not use a modulus of the selected actions.
\end{lemma}

\begin{proof}
Start from $(v,y)\in D_{r/4}(t_0,x)$ with any approximate profile $p$.
Use the concatenation of Lemma~\ref{lem:unroll} on
$(\Omega,\mathcal F,\widetilde{\pr})$. Stop the
state initially at $\zeta$, the first exit from $B_r(x)$
or time $v+2r^2$, whichever comes first. For every Borel
subset $G\subset D'_r(t_0,x)$ of at least half its measure,
\begin{equation}\label{eq:occupylower}
   \E\int_v^\zeta\mathbf1_G(s,X(s))\,ds\ \ge\ c r^2 .
\end{equation}
Apply Krylov's occupation bound \cite[Theorem~3.5]{KrylovTime}.
Indeed $G$ occupies a fixed fraction of
$[v+r^2,v+2r^2]\times B_r(x)$ and $y\in\overline B_{r/2}(x)$.
Integrate the inverse covariance square root against the state
martingale up to exit and continue with Brownian increments.
Girsanov's formula removes the drift, with a bounded second
moment of the density since $|Q^{-1/2}b|\le K/\sqrt\kappa$.
The Cauchy--Schwarz inequality applied to the occupation divided by $2r^2$
transfers the bound back. For $n=1$ adjoin an independent Brownian
motion from zero and take the product of $G$ with $(-r/2,r/2)$.
It lies in the enlarged ball and exit can only occur earlier.

The number $J$ of reviews in $G$ up to $\zeta$ has expectation
at least $c\alpha_-Nr^2$ by compensation. The integrand through
$\zeta$ is predictable since the state is continuous. Moreover
$\E J^2\le 2\alpha_+Nr^2+4\alpha_+^2N^2r^4$ by domination by a
Poisson count up to $v+2r^2$. Thus $\widetilde{\pr}(J>0)\ge c_0>0$.
This argument does not condition on a future state path.

Stop at the first such review, or, in the absence of one,
at the first review at or after $\zeta$, capped at $T$.
Denote this stopping time by $\theta$. At a review where
we stop, the new draw has not yet been made. Iteration of
\eqref{eq:meanlaw} at the decision times gives
\begin{equation}\label{eq:reviewstop}
      p=\E\left[\int_v^\theta F^{\rho(s)}(s,X(s))\,ds+
                                  w_N(\theta,X(\theta))\right].
\end{equation}
This follows by optional sampling in Lemma~\ref{lem:unroll}
before drawing a new plan. The mean wait after $\zeta$ is at most
$1/(N\alpha_-)$ by the conditional survival bound. Stop at the next
decision, exit from $B_{2r}(x)$ or time $t_0+4r^2$, whichever comes
first. The drift variation and the mean squared martingale
maximum after $\zeta$ up to this stop are bounded in expectation
by $C/N$. Thus the probability of a displacement of at least $r$
or of overshooting the time boundary is at most $C/(Nr^2)$,
since $t_0+4r^2-\zeta\ge7r^2/4$.

Let $M$ and $m$ be the supremum and infimum, respectively,
of $\langle j,p\rangle$ over $z\in D_r$ and $p\in\Rs_{N,\epsilon}[w_N](z)$.
At least half of $D'_r$ has $j(w_N)\le(M+m)/2$, or at least
half has the reverse inequality. In the first case use the
former set for $G$. On $\{J>0\}$ the stopped value is at most
$(M+m)/2$. Otherwise it is at most $M$ apart from the overshoot
just estimated. Thus
\[
        \langle j,p\rangle\le M-\tfrac12 c_0(M-m)+Cr^2+C/(Nr^2).
\]
This holds for every approximate profile in the smaller cylinder.
In the second case use $-j$ instead. The opposite bound by
$m$ or $M$ is automatic by inclusion. This proves the lemma.
\end{proof}

\step{Compactness up to the absorbing set}
On compact subsets of $[0,T)\times O$, Lemma~\ref{lem:openosc}
applies uniformly on small cylinders, also for converging data
at sufficiently late indices. The supremum of $\Omega_N$ over
$\|j\|\le1$ is the diameter in $\X$ by duality. Iterate first
over finitely many radii, then let $N\to\infty$. For $0<r\le R$,
\begin{equation}\label{eq:diamlocal}
\limsup_{N\to\infty}\sup_{\substack{j\in\X^*\\\|j\|\le1}}\Omega_N(D_r,j)
\le C(r/R)^\alpha
   \left(\limsup_{N\to\infty}\sup_{\substack{j\in\X^*\\\|j\|\le1}}\Omega_N(D_R,j)+R^2\right)
\end{equation}
provided the larger cylinder has the stated bounds. Choose
$0<\alpha<1$ with $4^\alpha(1-\nu)<1$ and use monotonicity
between successive radii. Center the cylinder at the earlier
of two initial pairs. At $T$ use \eqref{eq:unroll} and
\eqref{eq:moment}. This gives asymptotic equicontinuity on
$[0,T]\times O$, also in rescaled coordinates with the same
local coefficient and global profile bounds.

\step{Absorbing points}
Fix $z\in Z$. Put $r(s,z)=\min_{u\in U} f^0(s,z,u)$.
The pointwise minimum is continuous and has a Borel optimizer.
The product form gives
\begin{equation}\label{eq:zerodata}
\|F(s,z,u)-\lambda(\cdot,s)r(s,z)\|_\X
   \le K_\lambda\bigl[f^0(s,z,u)-r(s,z)\bigr],
   \quad K_\lambda=\sup_{s\in[0,T]}\|\lambda(\cdot,s)\|_\X .
\end{equation}
For starts $(t_N,x_N)\to(t,z)$ the states stay close to $z$
uniformly over all laws of the $N$th problem, in the sense that
\[
         \sup_{\pr\in\PP_{t_N,x_N}^T}\E^{\pr}\sup_{t_N\le v\le T}|X(v)-z|^2\to0.
\]
Indeed use the common Lipschitz constant, the convergence of
$b_N,\sigma_N$ to zero at $z$, the martingale maximal inequality
and Gronwall's inequality. Define the upper semicontinuous function
\[
d(t)=\limsup_{N\to\infty,\ (v,y)\to(t,z)}
      \ \sup_{p\in\Rs_{N,\epsilon_N}[w_N](v,y)}
                           \|p-\mathbf V_Z(v,z)\|_\X .
\]
Use \eqref{eq:preopt} for any concatenated law with occupation
$\gamma_N$, comparing it with the deterministic action that
minimizes $f^0(s,z,\cdot)$ at each $s$. Denote the two state
occupations by $M_N,M^0_N$. For $q_Z(s)=(\Theta_Z)_\tau(s,s,z)$ this gives
\[
\int_{[t_N,T]\times\R^n\times U}\bigl[f^0(s,z,u)-r(s,z)\bigr]\,d\gamma_N
\le\int_{[t_N,T]\times\R^n}|q_N(s,y)-q_Z(s)|\,d(M_N+M_N^0)+o(1).
\]
Here the path estimate permits freezing all costs at $z$, and
$q_Z$ cancels by equality of the time marginals. Since
$w_N(s,y)\in\Rs_{N,\epsilon_N}[w_N](s,y)$ and both state laws concentrate at
$z$ for each $s>t$, the reverse form of Fatou's lemma bounds the upper limit by
$2\int_t^T d(s)\,ds$. Thus \eqref{eq:preopt} and
\eqref{eq:zerodata} give $d(t)\le 2K_\lambda\int_t^T d(s)\,ds$,
whence $d=0$.

Compactness of profiles and \eqref{eq:diamlocal} now give
local uniform convergence on $O$ along a subsequence, by
extraction on a countable dense set and finite covers. The
argument at $Z$ identifies the limit along every sequence
approaching it. Thus convergence is locally uniform everywhere.
This singleton limit satisfies the forward test by the proof
of Theorem~\ref{thm:intrinsic}, also for varying data, and is
therefore a continuous equilibrium. The converse follows from
Theorem~\ref{thm:existgraph}. This proves \eqref{eq:openrepresentation}.
\stopprf

\medskip\no\prf{thm:slice}
Theorem~\ref{thm:open} applies
with $Z=\{\ell=0\}$. We need only compare two continuous equilibria
on $O=\R^{n}\setminus Z$. We use $y$ for the
state coordinate. For a center $\bar y\in O$ put
\begin{equation}\label{eq:ellchart}
     y=\bar y+\ell(\bar y)z,\qquad |z|<8a_0 ,
  \qquad \tfrac12\le \frac{\ell(y)}{\ell(\bar y)}\le2 ,
\end{equation}
where $a_0\in(0,1/8)$ is small in terms of the Lipschitz
constant. In these coordinates the drift and covariance are
$\bar b(s,y,u)$ and $\bar Q(s,y,u)$ multiplied respectively by the
ratio and its square. Their bounds, ellipticity and Lipschitz
constants in the chart are uniform in $\bar y$. The normalized data
have uniform Lipschitz bounds here since $\ell$ is bounded.

Let $\mathbf V$ be a continuous equilibrium. The
singleton case of \eqref{eq:twosupports} gives, for $j\in\X^*$
and $\theta\in\R$,
\begin{equation}\label{eq:localtilt}
\begin{cases}\ds
-V_s-\min_{u\in U}\bigl[\LL^{u} V+f^0(s,y,u)-q_{\mathbf V}\bigr] =0,\\
\ns\ds-(V+\theta j(\mathbf V))_s-
 \min_{u\in U}\bigl[\LL^{u}(V+\theta j(\mathbf V))+f^0(s,y,u)-q_{\mathbf V}+\theta j(F)(s,y,u)\bigr] \ge0
\end{cases}
\end{equation}
in the viscosity sense. On all the charts $|z|\le4a_0$ the
field $\mathbf V$ has a common parabolic H\"older bound into $\X$ up
to the terminal date. To see this, apply \eqref{eq:diamlocal}
on each fixed chart, using the singleton approximations. The
coefficient bounds there are uniform and so are the global
profile bounds. Also
\begin{equation}\label{eq:terminalrate}
   \|\mathbf V(t,y)-h(y)\|_\X\le C\sqrt{T-t},\qquad
   |\Theta_\tau(\tau,t,y)-\Theta_\tau(\tau',t,y)|\le C|\tau-\tau'|.
\end{equation}
These follow from \eqref{eq:unroll}, \eqref{eq:moment} and the
smooth payment bounds. In the diameter estimate the
terminal profile has spatial oscillation $CR$ on $D_R$.
Use $R$ equal to a small fixed chart radius capped by
$\sqrt{T-t}/2$. When the cap is active the larger diameter is
at most $C(R+R^2)$ by \eqref{eq:terminalrate}. If the parabolic
distance $\mathbf d=|s-s'|^{1/2}+|z-z'|$ in the chart is smaller than
a fixed multiple of $R$, the
estimate gives $C(\mathbf d/R)^\alpha(R+R^2)\le C'\mathbf d^\alpha$.
For larger separations use the terminal bound directly or the
sup bound if $R$ is fixed.

Use the usual parabolic spaces $Y_\beta(D;E)=C^{\beta/2,\beta}(D;E)$
and $X_\beta(D;E)=C^{1+\beta/2,2+\beta}(D;E)$. For a strip $J\subset[0,T]$
write $\|v\|_{Y_\beta,J}^{\ell}$ and $\|v\|_{X_\beta,J}^{\ell}$ for
the suprema of the corresponding norms of
$v(s,\bar y+\ell(\bar y)z)\in E$ on $D=J\times B_{a_0}$ over all
$\bar y\in O$. The values of the functions are not rescaled.
A bound with this radius gives the same bound up to a fixed
factor with any radius up to $4a_0$. Indeed, recenter at one
of the two points for nearby pairs and use the sup norms for
more distant pairs. The ratios of the two lengths and their
reciprocals are uniformly bounded on overlapping charts.
Spatial derivatives of orders one and two in the new coordinates
have the corresponding factors of the lengths.

\begin{lemma}\label{lem:chartrecover}
Choose a Borel minimizer $u_{\mathbf V}$ in \eqref{eq:scaledfeedback}
whenever the derivatives of $V$ exist. For some $\alpha>0$,
\begin{equation}\label{eq:recoverchart}
\|V\|_{X_\alpha,[0,T]}^{\ell}+\|D_{\mathbf V}\|_{Y_\alpha,[0,T]}^{\ell}
   +\sup_{\substack{j\in\X^*\\\|j\|\le1}}\|j(\mathbf V)\|_{X_\alpha,[0,T]}^{\ell}<\infty ,
\qquad D_{\mathbf V}=D_*(s,y,(\ell D_yV,\ell^2D_y^2V)).
\end{equation}
For every $j\in\X^*$ one has the classical equation
\begin{equation}\label{eq:chartlinear}
   (j(\mathbf V))_s+\LL^{u_{\mathbf V}}(j(\mathbf V))+j(F)(s,y,u_{\mathbf V})=0,\qquad j(\mathbf V)(T)=j(h)
                                \quad\text{on }O.
\end{equation}
There is no boundary datum on $\{\ell=0\}$ in this assertion.
\end{lemma}

\begin{proof}
The first estimate in \eqref{eq:terminalrate} and the uniform
H\"older bound on $\mathbf V$ in the charts, together with the second
estimate, give a common H\"older bound for $q_{\mathbf V}$.
The first equation of \eqref{eq:localtilt} is uniformly parabolic
in each chart. The coefficients and the terms $f^0(s,y,u)-q_{\mathbf V}$
are uniformly H\"older, and the positive square root of the
covariance is Lipschitz. By the local Bellman estimates in
\cite[Appendix~A.1, (E3), and Appendix~A.7]{LMW}, $V$ is
uniformly bounded in $X_\alpha$ on smaller charts. Indeed a
$W^{1,2}_p(D;\R)$ estimate for large $p$ gives a H\"older gradient.
Absorb the drift term into the source for each control and
apply the estimate for the infimum of second-order operators.

Here and for the linear equations below the local estimates
apply also at the time endpoints. We detail the localization.
Reverse time, writing $t=T-s$ and $v_{t}=\mathcal B(t,z,Dv,D^2v)$
with all sources included. At $t=0$ the terminal function
$\phi$ in these coordinates has common smooth bounds. On
a slightly smaller ball let
$r(z)=\mathcal B(0,z,D\phi,D^2\phi)$, which has a uniform
H\"older bound. Extend $r$ with a cutoff. For negative $t$
extend $v$ by $\phi+A$, where $A_{t}+\Delta A=r$ and $A(0)=0$.
This is a terminal heat problem with the required parabolic
estimate. Use the operator frozen at $t=0$ on this added
strip, with the prescribed forcing
$(\phi+A)_{t}-\mathcal B(0,z,D(\phi+A),D^2(\phi+A))$ added
to it. This forcing is H\"older and vanishes at the join.
The one-sided derivative and Hessian inequalities of a test
on the added side verify the viscosity inequalities at the
join. At the other time endpoint one can continue forward
in reversed time with frozen coefficients on a slightly
larger ball, extending coefficients, sources and the continuous
initial value to the whole space. Cutoffs and a convex mixture
with the identity outside the ball preserve ellipticity.
The ordinary Bellman value gives a bounded continuation.
At the join the inequalities follow from the original side
by the usual interior test with the penalty
$\varepsilon/(T-t)$ at an upper touch and its negative at a
lower touch. These extensions are only used on smaller balls.
Thus one uses interior estimates with fixed margins throughout.

The rescaled derivatives of $V$ are the chart derivatives
multiplied by the ratio in \eqref{eq:ellchart} and its square.
Hence $D_{\mathbf V}$ is H\"older by \eqref{eq:mincoeff}. The Borel
selection theorem for compact sections gives a Borel minimizer $u_{\mathbf V}$.

Fix $j$. At a lower touch of $j(\mathbf V)$ by a smooth $\varphi$,
test the second inequality of \eqref{eq:localtilt} with
$V+\theta\varphi$ for $\theta>0$. Subtract the first equation
and divide by $\theta$. With $G_{u}=\LL^{u} V+f^0(s,y,u)-q_{\mathbf V}$,
$H_{u}=\LL^{u}\varphi+j(F)(s,y,u)$, the only nonlinear limit needed is
\[
\lim_{\theta\to0}
\frac{\min_{u\in U}(G_{u}+\theta H_{u})-\min_{u\in U} G_{u}}{\theta}=H_{u_{\mathbf V}}.
\]
Indeed every limiting minimizer at zero is in
\eqref{eq:scaledfeedback}, and $H_{u}$ is constant there by
\eqref{eq:mincoeff} and the product form of $F(s,y,u)$. Testing
the minima in the two directions gives the equality from both
sides. It gives the supersolution inequality of
\eqref{eq:chartlinear}. At an upper touch take $\theta<0$,
so the same lower test gives the subsolution inequality.
Now the scalar linear equation has H\"older coefficients and
source on the charts. Use the same interior estimates for a
single operator and the preceding endpoint argument. All data
bounds are uniform for $\|j\|\le1$. Decreasing the exponent
if necessary proves \eqref{eq:recoverchart} and
\eqref{eq:chartlinear}. They also give classical derivatives
in $\X$. Difference quotients and centered second differences
are uniformly Cauchy when tested by the dual unit ball, by the
uniform H\"older estimates on the corresponding scalar derivatives.
Polarization gives the mixed derivatives.
\end{proof}

\step{Uniform estimates for the linear equations}
A process with continuous drift bounded by $C\ell$ and continuous
covariance bounded by $C\ell^2 I_{n}$ cannot reach $O^c$ in
finite time from $O$. Indeed recenter a ball of radius
$a_0 \ell(\bar y)$ at each successive exit. In the chart, the
maximal inequality bounds the conditional probability of exit
within a fixed $h_0>0$ by $1/2$. Hence the conditional mean
of the exponential of minus the waiting time is at most
$\rho_{\rm ex}=(1+e^{-h_0})/2<1$. The probability of $k$ exits by $T$
is at most $e^T\rho_{\rm ex}^k$. For fixed $k$ the balls stay in a
compact subset of $O$ by \eqref{eq:ellchart} and boundedness
of $\ell$. This also justifies weak existence by continuous
extension along a compact exhaustion and passage to the limit.
It\^o's formula up to these exits gives the usual representation
for bounded classical solutions, including for convex averages
of the coefficients.

For the linear estimates let $v_s+\mathcal L v=g$, $v(S)=0$, on
$J\times O$, where $J=[S-\delta,S]\subset[0,T]$, $0<\delta\le1$, and
\[
\mathcal L v=b\cdot D_yv+\tfrac12 Q:D_y^2v,\qquad
|b|\le K\ell,\qquad \kappa\ell^2 I_n\le Q\le K\ell^2 I_n .
\]
Assume that $0<\kappa\le K$ and the continuous coefficients have
uniform $Y_\alpha$ bounds after transformation to the charts.
If $v$ has finite $X_\alpha$ norm in the charts, then for
$0<\beta<\alpha$,
\begin{equation}\label{eq:localschauder}
   \|v\|_{X_\beta,J}^{\ell}
      \le C\big(\|g\|_{Y_\beta,J}^{\ell}+\|v\|_\infty\big)
\end{equation}
with $C$ independent of $\delta$. Multiply by a fixed smooth chart
cutoff equal to one on $B_{a_0}$ and supported in $B_{2a_0}$.
Extend the transformed coefficients as above and apply the
linear estimate on arbitrary subintervals
\cite[Lemma~3.3(ii)]{LMW}. The extra terms are bounded by the
$Y_\beta$ norms of the function and its first chart derivatives
on $B_{2a_0}$. These are bounded by
$\varepsilon\|v\|_{X_\beta,J}^{\ell}+C_\varepsilon\|v\|_\infty$ for any
$\varepsilon>0$, with constants independent of the strip length.
Indeed spatial differences of step $\sqrt{|s-s'|}$ bound time
increments of the gradient by
$C\sqrt{|s-s'|}\|v\|_{X_\beta,J}^{\ell}$ for small $|s-s'|$.
Use the Hessian for spatial increments and spatial interpolation
for the sup norm of the gradient. Splitting at a small parabolic
distance, recentering and absorbing give \eqref{eq:localschauder}.

There is also a bound depending only on the sup norm of
the source. For some $\eta>0$,
\begin{equation}\label{eq:smallsource}
   \|v\|_\infty\le \delta\|g\|_\infty,\qquad
   \|v\|_{Y_\eta,J}^{\ell}\le C\|g\|_\infty .
\end{equation}
The first bound follows by taking expectations. For the second
repeat Lemma~\ref{lem:openosc}, stopping at the first visit to
the closed part of the middle cylinder where $v$ is on the
chosen side of its midpoint, or at $\zeta$ if earlier.
By \eqref{eq:occupylower} the hitting probability is bounded
below. It\^o's formula gives an oscillation error
$Cr^2\|g\|_\infty$ with no overshoot. At the largest admissible
radius use $|v(t,y)|\le(S-t)\|g\|_\infty$ if the terminal
time intervenes, as in \eqref{eq:diamlocal}.

\begin{lemma}\label{lem:scalecompare}
There is at most one bounded field satisfying
\eqref{eq:localtilt}, \eqref{eq:recoverchart} and
\eqref{eq:chartlinear} with terminal $h$ on $O$.
\end{lemma}

\begin{proof}
Take two such fields $\mathbf V_i$, with diagonal values $V_i$, sources $q_i=q_{\mathbf V_i}$
and minimizing triples $D_i$ realized by actions $u_i$. Choose a common exponent $\alpha$
in \eqref{eq:recoverchart}. Let $S\in(0,T]$ be a date at which the
profiles agree and put $J=[S-\delta,S]$, $0<\delta\le\min(1,S)$. All suprema below
are over this strip and $O$, unless indicated otherwise.
Put $A_*=\sup_{(s,y)\in J\times O}|D_1(s,y)-D_2(s,y)|$ and $D=V_1-V_2$.

For a fixed evaluation time $\tau$ let
$Z_i^\tau(s,y)=(\Theta_i)_\tau(\tau,s,y)$.
It solves \eqref{eq:chartlinear} with differentiated costs
because $p\mapsto p'(\tau)$ is a bounded linear functional.
On the full interval,
\begin{equation}\label{eq:typedifference}
   \|Z_i^\tau-Z_i^{\tau'}\|_{X_\alpha,[0,T]}^{\ell}
                                         \le C|\tau-\tau'|
\end{equation}
after decreasing $\alpha$ if needed. Indeed the linear
coefficients are unchanged by $\tau$. The sup norm estimate
follows by the expectation formula and the bounded second
evaluation derivatives of the data. Divide by $|\tau-\tau'|$
and apply the same linear interior and endpoint estimates
as for \eqref{eq:chartlinear}, using the common smooth bounds
on the differentiated data.

The difference $R^\tau=Z_1^\tau-Z_2^\tau$ has zero terminal
value at $S$. Its equation with operator $\LL^{u_1}$ has
right side
\[
   -(\LL^{u_1}-\LL^{u_2})Z_2^\tau
                 -\partial_\tau\bigl[F(s,y,u_1)-F(s,y,u_2)\bigr](\tau).
\]
The sup norm is at most $CA_*$, since the derivative factors
in the charts cancel $\ell,\ell^2$ in the coefficients. The
difference of these right sides at $\tau,\tau'$ is bounded
by $CA_*|\tau-\tau'|$ by \eqref{eq:typedifference} and the
factorization $F(s,y,u_1)-F(s,y,u_2)=\lambda(\cdot,s)\bigl[f^0(s,y,u_1)-f^0(s,y,u_2)\bigr]$. Thus \eqref{eq:smallsource}
gives
\[
\sup_{\tau\in[0,T]}\|R^\tau\|_\infty\le C\delta A_*,\qquad
\sup_{\tau\in[0,T]}\|R^\tau\|_{Y_\eta,J}^{\ell}\le CA_*,
\qquad
   \|R^\tau-R^{\tau'}\|_\infty\le C\delta A_*|\tau-\tau'|.
\]
The same first two bounds hold for $q_1-q_2$ by evaluating
at $\tau=s$ and using the last estimate for the change of
date. For $0<\beta<\min(\alpha,\eta)$, interpolation gives
\begin{equation}\label{eq:shortsource}
  \|q_1-q_2\|_{Y_\beta,J}^{\ell}
                   \le C \delta^{1-\beta/\eta} A_* .
\end{equation}

The normalized Hamiltonian is differentiable in the jet $\zeta$,
with derivative $(\bar b,\tfrac12\bar Q)(s,y,u)$ for any
$u\in\mathcal M(s,y,\zeta)$.
To verify this, test the minimum at each of two jets with
the minimizer at the other. The two bounding linear forms
on their difference differ by $O(|\zeta-\zeta'|^2)$ on a bounded
jet set, by \eqref{eq:mincoeff}. Put $\zeta_i=(\ell D_yV_i,\ell^2D_y^2V_i)$
and let $\bar b_\theta,\bar Q_\theta$ be the first two components of
$D_*(s,y,(1-\theta)\zeta_1+\theta\zeta_2)$. Integrating along this
segment gives
\[
D_s+\overline{\mathcal L}D=q_1-q_2,\qquad D(S)=0,\qquad
\overline{\mathcal L}\varphi
=\int_0^1\!\left(\ell\bar b_\theta\cdot D_y\varphi+
    \tfrac12\ell^2\bar Q_\theta:D_y^2\varphi\right)d\theta .
\]
By \eqref{eq:recoverchart} and \eqref{eq:mincoeff}, the averaged
operator has the same ellipticity and $Y_\alpha$ bounds in the charts.
The constants for this comparison can depend on the two
fields, and are uniform over the strips. Applying
\eqref{eq:localschauder}, \eqref{eq:smallsource} and then
\eqref{eq:shortsource} gives
\[
   A_*\le C\|D\|_{X_\beta,J}^{\ell}
       \le C'\|q_1-q_2\|_{Y_\beta,J}^{\ell}
       \le C''\delta^{1-\beta/\eta} A_* .
\]
The first inequality uses \eqref{eq:mincoeff} at the
centers of the charts. Choose $\delta$ so that the last factor
is strictly less than one. The minimizing triples agree. For each $j$,
\eqref{eq:chartlinear} and the expectation formula give
$j(\mathbf V_1)=j(\mathbf V_2)$ on this strip. A finite backward iteration from
$S=T$ proves uniqueness without specifying any values on the
spatial boundary. This argument uses the scalar equation
and evaluation with a fixed action as in \cite{LMW}, now
with estimates on charts of arbitrarily small spatial size.
\end{proof}

\no\textit{Conclusion of the proof of Theorem~\ref{thm:slice}.}
By \eqref{eq:zeroU} and Lemma~\ref{lem:scalecompare}, two
continuous equilibria coincide everywhere. Theorem~\ref{thm:open}
therefore gives the stability of all approximate profiles. At a positive point,
apply It\^o's formula to $V$ under any realizing law up to the
successive exits above. The chart estimates keep the generator
bounded. The equality in \eqref{eq:conditional} gives zero
integral of the nonnegative Hamiltonian gap. Thus the law uses
\eqref{eq:scaledfeedback} almost everywhere. At a zero use
the constant state and comparison with $\min_{u\in U} f^0(s,y,u)$.
\qed

\begin{example}[A discontinuous selector]\leavevmode\label{ex:discontinuous}%
In \eqref{eq:sine} take $u\in[-2,-1]\cup[1,2]$ and replace $u$
in the formulas by $|u|-1$. Add $e(1-x)$ to the cost on the
positive branch and $e(x-1)$ on the negative one, where
$e(v)=e^{-1/v^2}$ for $v>0$ and zero otherwise. The minimizing
branch switches at $x=1$, even at $\zeta=0$. The minimizing triple
is unchanged and satisfies \eqref{eq:mincoeff}.
\end{example}

\step{Fixed coordinates}
Append $d\xi=0$ and assume on each slice either \hypref{H1}
in the moving variables or action-independent characteristics
of arbitrary rank. Under \hypref{A1}--\hypref{A3} for the full
data, uniqueness and stability hold for perturbations preserving
the fixed coordinates. Indeed restricting an approximation to
$\xi_N\to\xi$ changes its tolerance by a bounded factor since
$1+|(y,\xi_N)|\le C(1+|y|)$. Apply Theorem~\ref{thm:slice} on a
limiting slice of the first kind. In the second case let $\mathbf V$
evaluate the pointwise minimum of $f^0$ over $u\in U$ under the fixed state law.
Then
\[
\|p_\gamma-\mathbf V(t,y)\|_\X\le
\sup_{s\in[0,T]}\|\lambda(\cdot,s)\|_\X\bigl[J_{q_{\mathbf V}}(\gamma)-B_{q_{\mathbf V}}(t,y)\bigr].
\]
Apply Theorem~\ref{thm:faceall}. Lemma~\ref{lem:common} supplies
the full feedback.

For a uniformly spatially bi-Lipschitz change
$z=\Psi(s,x)$ with $\Psi,\Psi^{-1}\in C^{1,2}([0,T]\times\R^n;\R^n)$, suppose both sets of
data satisfy \hypref{A1}--\hypref{A3}. At $x=\Psi^{-1}(s,z)$ set
\begin{equation}\label{eq:statecoords}
\begin{gathered}
\widehat b(s,z,u)=(\partial_s+\LL^u)\Psi(s,x),\quad
\widehat Q(s,z,u)=D\Psi(s,x)Q(s,x,u)D\Psi(s,x)^\top,\\
\widehat F(s,z,u)=F(s,x,u),\qquad
\widehat h=h\circ\Psi^{-1}(T,\cdot).
\end{gathered}
\end{equation}
For example, with $y=x_1$ and $\xi=x_2-\sin x_1-s$, take
\[
\left\{\begin{aligned}
dX^1(s)&=\sin(X^1(s))\sqrt{1+Lu(s)}\,dW(s),\\
dX^2(s)&=\left[1-\tfrac12\sin^3(X^1(s))(1+Lu(s))\right]\,ds
                      +\cos(X^1(s))\,dX^1(s).
\end{aligned}\right.
\]
Then $d\xi=0$. Use the running cost in \eqref{eq:sine} and
terminal cost $\epsilon\cos(y+\xi/2)$. The diffusion direction
varies with the state, and the drift persists at zero variance.

It\^o's formula for $\Psi$ and its inverse identifies the laws
and evaluations. Since $1+|x|$ and $1+|\Psi(s,x)|$ are comparable,
enlarging the tolerances by a constant gives both inclusions
for the greatest graphs, also along converging families for a
fixed transformation.

\subsection{Optimal controls and the distribution of payments}\label{sec:osg}
\no\prf{thm:faceall}
By \hypref{H2} at $\varepsilon=0$, $q_{j+1}$ is well defined. If
$q_j\in\BUC([0,T]\times\R^n;\R)$, the coupling in Lemma~\ref{lem:laws} for two
initial pairs gives a mean square state difference bounded by
$C(|x-y|^2+|t-s|)$ on the common interval. Thus the scalar
costs and the $C^1([0,T];\R)$ profiles differ by a common modulus.
Transferring an optimizer in each direction, and applying
\eqref{eq:osgood} and the common modulus of the evaluation
derivatives, gives $q_{j+1}\in\BUC([0,T]\times\R^n;\R)$. Induct from $q_0=0$.

Write $D_{ij}(s)=\sup_{y\in\R^n} |q_i(s,y)-q_j(s,y)|$.
Testing the optimizer of $q_j$ at $q_i$ costs at most
$2\int_t^T D_{ij}(s)\,ds$ in excess of optimality.
Consequently
\[
D_{i+1,j+1}(t)\le\omega\left(2\int_t^T D_{ij}(s)\,ds\right).
\]
With $L$ a uniform bound on the differences, let $d_0=L$,
$d_{j+1}(t)=\min\bigl(L,\omega(2\int_t^T d_j(s)\,ds)\bigr)$.
Then $d_j$ decreases, bounds all $D_{i\ell}$ with $i,\ell\ge j$,
and its limit satisfies $d(t)\le\omega(2\int_t^T d(s)\,ds)$.
Separation of variables and \eqref{eq:osgood} give $d=0$.
Dini's theorem gives uniform convergence. Thus $q_j\to q$ in
$\BUC([0,T]\times\R^n;\R)$. A pair of excess $\varepsilon$ at $q$ has excess at most
$\varepsilon+2T\|q-q_j\|_\infty$ at $q_j$, giving \eqref{eq:oneq}.

\step{The upper inclusion}
For any graph $\mathscr C$ satisfying the viscosity inequalities put
\[
D(s,y)=\max_{p\in \mathscr C(s,y)}|p'(s)-q(s,y)|,\qquad
d(s)=\sup_{y\in\R^n} D(s,y),\qquad b(t)=\int_t^T d(s)\,ds .
\]
Compactness of the range gives upper semicontinuity of $D$.
Taking suprema over increasing compact balls shows that $d$
is Borel. Choose bounded continuous $D_i\downarrow D$. In
\eqref{eq:twosupports} take $\psi=1$ and replace the upper
and lower test costs by $f^0-q+D_i$ and
$f^0-q+j(F)-D_i$, respectively. The inequalities persist.
Apply scalar comparison. In the upper bound test an optimizer of
$J_q$. In the lower bound the minima increase to the minimum
with $D$ by compactness, first testing a convergent subsequence
of minimizers at a fixed smaller index and then using monotone
convergence. Since $\int_{[t,T]\times\R^n}D(s,y)\,dM_\gamma\le b(t)$, for any
$p\in \mathscr C(t,x)$ and $j\in\X^*$ we obtain
\begin{equation}\label{eq:separateface}
p(t)\le B_q(t,x)+b(t),\qquad
p(t)+\langle j,p\rangle\ge\min_{\gamma\in\mathcal A_{t,x}}\bigl[J_q(\gamma)+\langle j,p_\gamma\rangle\bigr]-b(t).
\end{equation}
The closed convex set
$\{(p_\gamma,J_q(\gamma)+r):\gamma\text{ feasible},\ r\ge0\}$
contains $(p,p(t)+b(t))$. Indeed a separating functional bounded
below on the set has nonnegative scalar coefficient. A positive
coefficient contradicts \eqref{eq:separateface} after normalization
and a zero coefficient contradicts \eqref{eq:incl}. Hence
\begin{equation}\label{eq:limitgap}
   p=p_\gamma,\qquad
   0\le J_q(\gamma)-B_q(t,x)\le 2b(t)
         \quad\text{for some feasible }\gamma .
\end{equation}
By \eqref{eq:oneq}, $d(t)\le\omega(2\int_t^T d(s)\,ds)$.
Thus $d=0$ as above, and \eqref{eq:separateface} with $j=0$
gives $p(t)=B_q(t,x)$. This proves $\mathscr C^{\mathrm{vis}}\subseteq\cK_q(\cdot;0)$.

\step{The reverse inclusion}
Fix an optimal law $\pr^0$ from $z_0=(t_0,x_0)$, $t_0<T$, with
marginals $\mu_s^0$. Disintegrate its future state and control
given $(s,X(s))$ under $ds\,\pr^0$. By dynamic programming
the conditional laws given the full past are optimal, and
averaging preserves admissibility and optimality. Complete the
resulting kernel on the $ds\,\mu_s^0$-null exceptional set
by Borel optimal laws, with $\pr^0_{z_0}=\pr^0$.

Restarting with these kernels at each decision preserves the
expected occupation and terminal law from $z_0$. Indeed, condition
on the number $k$ of arrivals before $T$. For $k\ge1$ integrate over
$t_0<s_1<\cdots<s_k<T$ against the conditional density of the arrival times.
At the first arrival $s_1$ the state has law $\mu_{s_1}^0$, so averaging
the new conditional laws gives the original distribution of
the remaining path and control. Induct over the arrivals,
noting that exceptional dates have zero measure on the simplex.

For $\delta,\eta>0$ choose continuous admissible kernels
$\pr_z^c$ such that
\begin{equation}\label{eq:keepkernel}
J_q(\pr_z^c)\le B_q(z)+\delta,\qquad \pr_{z_0}^c=\pr^0,\qquad
\int_{t_0}^T \mu_s^0(\{y:\pr^c_{s,y}\ne \pr^0_{s,y}\})\,ds<\eta .
\end{equation}
To do so, use Lusin's theorem to obtain a compact set of
$ds\,\mu_s^0$-measure greater than $T-t_0-\eta$ on which
$\pr_z^0$ is continuous. Exclude a short initial interval first
and adjoin $z_0$ as an isolated point. In the embedding of
Section~\ref{sec:construct}, extend each coordinate with its
original bound by Tietze's extension theorem. The bounds are square
summable. Project back onto the admissible sets. This continuous
kernel agrees on the compact set and has excess less than
$\delta$ on a neighborhood. Complete it by a partition of unity
as in Section~\ref{sec:construct}, removing the compact set
from all other open sets.

Couple the two constructions up to the first arrival outside
the agreement set. Its probability is at most $N\alpha_+\eta$ by
the preserved marginals and the intensity bound. Hence the
change in the initial profile is at most $CN\eta$ in $\X$.
The continuous kernel gives a continuous field $w$ by
\eqref{eq:meanlaw}. Its concatenated laws $\widehat{\pr}_z$ satisfy
\begin{equation}\label{eq:fullloss}
J_q(\widehat{\pr}_z)-B_q(z)\le b,\qquad b=(1+N\alpha_+T)\delta .
\end{equation}
Indeed, replacing the cost after any decision time by $B_q$
can only decrease it. Sum the errors in \eqref{eq:keepkernel} over $i\ge0$ with $T_i<T$.
At any deterministic $s$ the expected conditional excess for
the remaining interval is also at most $b$, by dynamic programming.
On the event that this excess is at most $\sqrt b$, the error in
the derivative at $s$ is at most $\omega(\sqrt b)$. The
complement has probability at most $\sqrt b$. Hence
\begin{equation}\label{eq:targeterror}
\begin{aligned}
\sup_{z\in[0,T]\times\R^n}|q_w(z)-q(z)|&\le\omega(b),\\
\sup_{z=(t,x)\in[0,T]\times\R^n}|w(z)(t)-B_q(z)|&\le b+T\bigl[\omega(\sqrt b)+C\sqrt b\bigr].
\end{aligned}
\end{equation}
The first line follows from \eqref{eq:oneq}. For the second,
integrate each payment's derivative up to its payment date,
as in Lemma~\ref{lem:nearclock}, and apply \eqref{eq:fullloss}.

Choose $\eta=N^{-3}$ and then take $\delta$ so small that the
second bound in \eqref{eq:targeterror} is $o(1/N)$ and the
first is $o(1)$. We may also take $\delta\le N^{-3}$.
Let $r=t+\min(\mathcal T_1/N,T-t)$ be independent of a competing
plan $\pr$. Writing $\E_r$ for expectation over $r$ alone, we have
\begin{equation}\label{eq:recoveredreview}
(R_N^{\pr}[w](t,x))(t)=
\E_r\E^{\pr}\!\left[B_q(r,X(r))+
          \int_t^r\big(f^{0,\rho(s)}(s,X(s))-q(s,X(s))\big)\,ds\right]+o(1/N).
\end{equation}
Indeed the running payment may be evaluated at its own date at
cost $O(\E(r-t)^2)$. Expand $w(r,X(r))(t)$ at $r$, including
$w(T)=h$ if the waiting time is capped. By \eqref{eq:targeterror}
and the common derivative modulus the expansion equals
$B_q(r,X(r))-(r-t)q(r,X(r))$ up to an error $o(1/N)$ in mean.
Replacing the second term by $-\int_t^r q(s,X(s))\,ds$ has
the same precision by uniform continuity of $q$,
\eqref{eq:moment} and the integrable tail of $\mathcal T_1$.
All estimates are uniform in $\pr,t,x$, also as $t\uparrow T$.

The minimum of the leading term over $\pr\in\PP_{t,x}^T$ is $B_q(t,x)$, by averaging
the dynamic programming inequality, with equality for a single
full-horizon optimizer at every cut. Thus \eqref{eq:targeterror}
makes $\pr_z^c$ a near minimizer in \eqref{eq:setsN} with
$\epsilon_N\to0$ uniformly. It realizes $w(z)$ exactly.
At $z_0$ these profiles converge to the full profile of $\pr^0$
by the coupling estimate. Every optimal pair has a law by
Lemma~\ref{lem:laws}. This proves the reverse inclusion for
fixed data and hence all equalities in \eqref{eq:fullequality}.

\step{Equivalence with the scalar perturbation test}
The right derivative in \eqref{eq:costtilt} is the smallest
$p_\gamma(\tau)$ among minimizers at zero. The left derivative
is the largest. Indeed for $z>0$ the secant is bounded above
by every minimizing value of the perturbation term at zero,
and below by its value at any new minimizer. The excess at
zero of a new minimizer is at most $2|z|\sup_{\gamma\in\mathcal A_{t,x}}\|p_\gamma\|$.
Compactness identifies all accumulation points as minimizers.
Negative $z$ reverses the inequalities. Equality of the two
derivatives on a dense set determines the whole continuous
profile, including its derivative.

Stability follows from \eqref{eq:fullequality}. The argument
also applies on $[0,t]$, using only the current value at $t=0$.
\qed

\medskip\no\prf{thm:discounts}
Division by $L$ in \eqref{eq:units} is a bounded linear
isomorphism of $C^1([0,T];\R)$. With $w$ replaced by $w/L$,
each profile in \eqref{eq:RN} is divided by $L$, and the error
in the comparison at $(t,x)$ is divided by $L(t)$. Thus a tolerance $\epsilon$
becomes at most $\epsilon\|1/L\|_\infty$. Conversely,
multiplication by $L$ costs at most the factor $\|L\|_\infty$
in the tolerance. Passing to the limits in both directions
gives equality of the greatest graphs in the corresponding units.
For the triangle $\tau\le t$ use Theorem~\ref{thm:existgraph}(i).
The same argument applies to converging data with uniformly
converging $L,L'$ and a positive lower bound on $L$.

Take $L(\tau)=D(T-\tau)$. Direct differentiation gives
\eqref{eq:paymentweights}, so that \eqref{eq:paymenttest} is
precisely \hypref{H2} for the transformed problem. By
Theorem~\ref{thm:faceall}, all minimizing pairs satisfy
\begin{equation}\label{eq:twodata}
           \widehat p_\gamma(t)=\widehat B_{\widehat q}(t,x),\qquad \widehat p_\gamma'(t)=\widehat q(t,x).
\end{equation}
For $D_{\rm m}$, $K(\tau,s)$ is affine in $\theta_1(\tau)$, with
coefficients determined by $e^{r_i(T-s)}$, $i=1,2$.
Since $\theta_1'(t)\ne0$, \eqref{eq:twodata} gives
\eqref{eq:twocomp} and proves (i).

\step{Identification of the running and terminal costs}
Let $D=D_\xi$ and $\Delta\Pi=\Pi_\gamma-\Pi_{\tilde\gamma}$.
The difference in the original units is
\begin{equation}\label{eq:stieltjes}
   \Delta p(\tau)=\beta^{-\xi}\int_{[t,T]}
              (s+\beta^{-1}-\tau)^{-\xi}\Delta\Pi(ds)
\end{equation}
for $\tau\le t$ and on a right neighborhood of $t$ if $t<T$.
If it vanishes on any nontrivial subinterval, the integral
vanishes for all $\tau<t+\beta^{-1}$ by analyticity.
Expanding at $-\infty$ after multiplication by $(-\tau)^\xi$
gives all polynomial moments equal to zero, since each binomial
coefficient is nonzero. Thus $\Delta\Pi=0$. Its atom at $T$
separates the terminal and running costs. Conversely, equality
of running measures gives equality of terminal means by
\eqref{eq:twodata}. This proves the equivalence in (ii), including
$t=0$ for our extension. At $T$ the assertion is immediate.

\step{One change of sign}
Set $d(s)=D_{\rm h}(s-t)$ and $A=A_\gamma-A_{\tilde\gamma}$.
Integration by parts, including the terminal payment, yields
\begin{equation}\label{eq:singlecross}
\begin{gathered}
\Delta p(t)=\int_{[t,T]} A\,d\nu,\qquad
(\Delta p)'(t)=\beta\int_{[t,T]} R A\,d\nu,\\
\nu(ds)=\xi\beta d(s)^{\xi+1}\,ds+d(T)^\xi\delta_T(ds),
R(s)=(\xi+1)d(s)\quad(s<T),\qquad R(T)=\xi d(T).
\end{gathered}
\end{equation}
Since $R$ is strictly decreasing, there exists $a\in[0,\sup_{t\le s\le T}R(s)]$
such that $(R-a)A$ has one sign. In particular,
\begin{equation}\label{eq:twomoments}
   \int_{[t,T]}|R-a||A|\,d\nu=|(\Delta p)'(t)/\beta-a\Delta p(t)|.
\end{equation}
For minimizers, \eqref{eq:twodata} makes both terms zero.
Thus $A\,d\nu$ is supported on at most one point and has zero
mass. By right continuity before $T$ and the atom at $T$, $A=0$.

For arbitrary pairs satisfying the sign condition, put
$z=\beta(t-\tau)$ for $0\le\tau\le t$. The same integration by parts gives
$(\Delta p)'(\tau)=\beta\int_{[t,T]} F_z(R)A\,d\nu$, where
\[
F_z(y)=y[1+zy/(\xi+1)]^{-\xi-2}\quad(y\ge(\xi+1)d(T)),
\qquad F_z(\xi d(T))=\xi d(T)[1+zd(T)]^{-\xi-1}.
\]
On the range of $R$, $F_z$ is bounded by $\xi+1$ and is
$1$-Lipschitz. Indeed its derivative on the interval is
$(1-zy)[1+zy/(\xi+1)]^{-\xi-3}$, and the slope across the
gap is $[1-\xi z d(T)][1+zd(T)]^{-\xi-2}$. Both have absolute
value at most one. Interpolate linearly across the gap and set
$F_z(y)=y[1+zd(T)]^{-\xi-1}$ for $0\le y\le\xi d(T)$.
Then $F_z$ is $1$-Lipschitz on $[0,\sup_{t\le s\le T}R(s)]$ and $0\le F_z(y)\le y$.
Subtracting $F_z(a)$ under the integral and applying
\eqref{eq:twomoments} proves \eqref{eq:twojet}.

This also proves the assertions for separate discounts in
Section~\ref{sec:discount}. Indeed, in \eqref{eq:shiftcost} the
terminal factor is $(\beta/\beta_T)^\xi D_\xi(T_*-\tau)$,
using the analytic formula even if $T_*<t$. Repeat
\eqref{eq:singlecross} on the enlarged interval with
$d(s)=[1+\beta(s-t)]^{-1}$ and $T$ replaced by its right endpoint.
Since $1+\beta(T_*-t)=\beta/\beta_T+\beta(T-t)$, we have
$d\le\max(1,\beta_T/\beta)$, which gives the stated constant.
If $\Lambda=1$ use \eqref{eq:singlecross} for the running
measure alone and append a point of unit mass with
$A=h_\gamma-h_{\tilde\gamma}$ and $R=0$. Since $F_z(0)=0$,
the same estimate applies. In both cases vanishing of the two moments
under the sign condition gives equality of the running measures
and terminal means, hence of the profiles on $[0,T]$.

\step{Uniqueness at an intermediate state}
Let $\pr$ be optimal for $\widehat J_{\widehat q}$ from $(t,x)$ and fix $t<r<T$.
For each $v\in(t,r)$ the conditional law after $v$ is optimal
almost surely. Thus the expectation of the remaining cost,
in the original units of date $v$, is
$\E^{\pr}[L(v)\widehat B_{\widehat q}(v,X(v))]$. Replace the law after $r$ by any
Borel family of optimal laws from $(r,X(r))$. The new law is
still optimal for $\widehat J_{\widehat q}$ and has the same past up to $r$. In
particular the last expectation is unchanged.

At $r$ choose two such families maximizing and minimizing the
evaluation at $v$ among all optimal laws. They exist by
Lemma~\ref{lem:laws} and the Borel selection theorem for compact sections.
Indeed the optimal graph is closed, and the extremal values
are Borel by compactness over compact sets. Subtracting the
two equalities at $v$ shows that the nonnegative difference
of the two evaluations at $r$ integrates to zero against $\mu_r$.
Using a countable dense set of $v$'s in $(t,r)$, we obtain
agreement over that interval for $\mu_r$-almost every state.
Formula \eqref{eq:stieltjes}, with $r$ in place of $t$, gives
agreement of the entire payment measures there. By
\eqref{eq:fullequality}, the fibre is a singleton.

Suppose now that two different profiles are optimal at $(t,x)$.
Choose $j\in\X^*$ separating them, and choose two optimal laws
attaining respectively the maximum $M$ and minimum $m$ of $j$
on that fibre. Work in the original units. At $r>t$ denote by
$J(r,y)$ the maximum of $j$ on the fibre at $(r,y)$. Under
either law this is the conditional evaluation by $j$ of the
remaining cost, almost surely, by the preceding assertion.
Consequently its expected value converges to $M$ under the
first law and to $m$ under the second. Compactness over compact
sets, closedness of the graph and $X(r)\to x$ imply that
$J(r,X(r))$ lies in $[m-o(1),M+o(1)]$ in probability under
either law. Boundedness now gives convergence in probability
to the respective endpoints. The sets
$\{y:J(r,y)>(M+m)/2\}$ therefore have probabilities tending
to one and zero, respectively. This proves (iii).

\step{Sharpness of the sign condition}
To prove sharpness in Theorem~\ref{thm:discounts}(ii), let
$\beta>0$, $T=3$. First take $\xi=1$.
Choose nonnegative smooth functions $f_1,f_2,f_3$ of integral one
with disjoint, successively ordered compact supports in $(1,T)$.
Write $L(s)=D_{\rm h}(T-s)$ and use $K,K_\tau$ in
\eqref{eq:paymentmeasure}--\eqref{eq:paymentweights}. For $0<v<1$
put
\[
a_i(v)=\int_1^T K_\tau(v,s)f_i(s)\,ds,\qquad
b_i(v)=\int_1^T [L(s)^{-1}-K(v,s)] f_i(s)\,ds,\qquad
z_i=b_i/a_i .
\]
All $a_i$ are positive. Since
\[
\frac{L(s)^{-1}-K(v,s)}{K_\tau(v,s)}
         =(s-v)[1+\beta(s-v)]\equiv z(s),\qquad 1<s<T,
\]
we have $z_1<z_2<z_3$. Define $\ell_i$ by
\[
   (a_1\ell_1,a_2\ell_2,a_3\ell_3)=(z_3-z_2,z_1-z_3,z_2-z_1)
\]
and set
\begin{equation}\label{eq:threebumps}
f_v=\sum_{i=1}^3 \ell_i f_i,\qquad
h_v=-\int_1^T f_v(s)/L(s)\,ds,\qquad
P_v(\tau)=h_v+\int_1^T K(\tau,s) f_v(s)\,ds .
\end{equation}
Thus $P_v(v)=P_v'(v)=0$. On the other hand, $P_v$ cannot
vanish on $(0,v)$ by \eqref{eq:stieltjes}. The cumulative
payments of $f_v(s)\,ds+h_v\delta_T$ change sign exactly
twice. Indeed the first three increments have signs $+,-,+$.
The cumulative amount at $T$ is strictly positive, since
\[
h_v+\int_1^T f_v(s)\,ds
=-\frac1\beta\int_1^T [1+\beta(s-v)]^2 K_\tau(v,s)f_v(s)\,ds>0 .
\]
To see the sign, the squared factor as a function of $z=z(s)$
is $\beta z+(1+\sqrt{1+4\beta z})/2$, strictly concave.
Subtract its secant through one point in each gap between
the three transformed supports. The affine part integrates
to zero against $K_\tau(v,\cdot)f_v$ and the remaining integral is strictly
negative. Hence there are at most two changes of sign, and
\eqref{eq:singlecross} excludes fewer.

\step{The state equation}
Let $a\ge0$ be smooth, positive on $[0,1)$, zero afterwards,
with smooth square root and $\int_0^1 a(s)\,ds=1$. Put
$R(s)=\int_s^1a(\ell)\,d\ell$ for $s\le1$. For $x\in\R^2$ write
$Jx=(-x_2,x_1)$ and take a smooth radial cutoff $\vartheta$ supported
away from zero and infinity, equal to one for $|\log|x||\le5$.
With $u\in[-1,1]$ use
\begin{equation}\label{eq:faceexample}
b(s,x,u)=-a(s)\vartheta(x)^2 x,\qquad
\sigma(s,x,u)=\sqrt{2a(s)(1+u)}\,\vartheta(x)Jx .
\end{equation}
For $Y=\log|X|$, It\^o's formula gives
$dY(s)=a(s)\vartheta(X(s))^2\int_{[-1,1]}u\,\rho(s,du)\,ds$.
The state is constant after time one. The reparametrization
$u=2v^2-1$, $0\le v\le1$, makes the diffusion smooth in the control.

Let $\psi$ be smooth, even and constant on $[2,\infty)$,
with $\psi'>0$ on $(0,2)$. Take a nonnegative nonzero smooth
function $\zeta$ supported in $[a_0,b_0]\subset(0,1)$, and put
$e(y)=\operatorname{sgn}(y)\zeta(|y|)$. For $y=\log|x|$ define
\begin{equation}\label{eq:sharpdata}
f^0(s,x,u)=\epsilon e(y)f_{R^{-1}(|y|)}(s),\qquad
H_0(x)=-\psi(y)+\epsilon e(y)h_{R^{-1}(|y|)} .
\end{equation}
Products with $e=0$ are taken to be zero. All functions extend
smoothly at the origin. Thus, for a fixed $Y(1)=y$, the evaluation
in terminal units at any $\tau\le1$ is
\[
         P(\tau,y)=-\psi(y)+\epsilon B(\tau,y),\qquad
B(\tau,y)=e(y)P_{R^{-1}(|y|)}(\tau).
\]
In particular, both $B$ and $B_\tau$ vanish at $(s,\pm R(s))$
for $s<1$.

\step{Verification of the scalar condition}
For $t<1$, $|y|\le4$, let $M=|y|+R(t)$. The greatest attainable
absolute log radius at time one is $M$, attained by moving
outwards at full speed. Denote that endpoint by $y_*$, taking
the positive one in case of a tie. For $|y|>4$ all payments
are constant along every path, since the log radius changes
by at most one. For $s\ge1$ the profile is independent of
the law. Define $\widehat q$ to be the derivative of the normalized
evaluation of the outward control at the initial date. Thus
$\widehat q(t,x)=\epsilon B_\tau(t,y_*)$ in the active region.
It is bounded and uniformly continuous, also at $y=0$, by
the two vanishing identities above. On $[1,T]$ use the
derivative of the remaining payments at the fixed state.

In the first iteration, $\widehat J_0$ conditional on $Y(1)$ equals
$-\psi(Y(1))$ by \eqref{eq:threebumps}. For $\widehat J_{\widehat q}$ the part
from time one onwards is $P(1,Y(1))$, by integration of the
evaluation derivative. The cost of moving outwards is
$P(t,y_*)$, since the outward endpoint remains the same.
We verify the following bounds pathwise before taking expectations.
Write $z=Y(1)$, $D=M-|z|$. For either scalar problem the excess
over the outward cost is at least
\[
       \psi(M)-\psi(|z|)-C\epsilon D ,
\qquad
|\epsilon B_\tau(t,z)-\widehat q(t,x)|\le C\epsilon D .
\]
Indeed, for a sign $\iota$ with $\iota z=|z|$,
$0\le |y|+R(t)-R(s)-\iota Y(s)\le D$ on $[t,1]$ by the
speed bound. The outward path starting from $\iota |y|$
therefore stays within $D$ of $Y(s)$. The function $\widehat q$ in
logarithmic coordinates is Lipschitz with constant $C\epsilon$,
since the two branches agree at zero. If the outward signs
differ, $2|y|\le D$ and the two outward evaluations and their
derivatives differ by at most $C\epsilon |y|$, by vanishing
at $\pm R(t)$. These facts give both estimates.

The error terms are needed only for $M\ge a_0$ and $|z|\le b_0$.
Indeed if the perturbation enters $\widehat q$ on the path, then
$a_0\le |Y(s)|+R(s)\le b_0$, and $|z|\le |Y(s)|+R(s)\le M$.
The endpoint terms obey the same restriction. On this compact
range, $M\le5$ and $\psi(M)-\psi(|z|)\ge cD$ for some $c>0$,
by strict increase up to $2$ and the derivative bound on
$[a_0,b_0]$. Take $\epsilon>0$ sufficiently small. For $\widehat J_0$
and $\widehat J_{\widehat q}$, the outward control is then optimal and the absolute
slope error is bounded by a constant times the expected excess.
Thus $\widehat q_1=\widehat q_2=\cdots=\widehat q$ and \eqref{eq:paymenttest} holds with
a linear modulus. At $y=0$ and $\zeta(R(t))>0$ the two outward
endpoints give distinct evaluations on $[0,t]$. All minimizing
payments there are mixtures of the two, since equality forces
$|Y(1)|=R(t)$. Their cumulative differences are multiples of
the one calculated in \eqref{eq:threebumps}. At all other
starts the optimal payments agree.

For general $D_\xi$ use just $f_1,f_2$ and test at $\widehat q$ alone.
With the corresponding $K,K_\tau$ put $a_i(v)=\int_1^T K_\tau(v,s)f_i(s)\,ds$,
$i=1,2$. Take $\ell_1=a_2$, $\ell_2=-a_1$, $f_v=\ell_1f_1+\ell_2f_2$ and
$h_v=-\int_1^T K(v,s)f_v(s)\,ds$. Then $P_v(v)=P_v'(v)=0$.
The argument for $\widehat J_{\widehat q}$ is unchanged and gives \eqref{eq:oneq}
directly. The two running payments and one terminal payment
allow at most two sign changes, and \eqref{eq:singlecross}--\eqref{eq:twomoments}
exclude fewer.
\stopprf

\no\prf{thm:order}
The graph of $\mathscr D$ is closed by a diagonal argument,
and it is compact over compact sets by Lemma~\ref{lem:laws}.
By \eqref{eq:preopt} it contains $\Graph$, or $\Graph^{\mathrm{st}}$
in the assertion on stability. On this graph, $p'(t)+Lp(t)$
is a single-valued nondecreasing function of $p(t)$ at each
$z$. To use this fact in a scalar equation, set
\begin{equation}\label{eq:monext}
G_{j}(z,r)=\inf_{\substack{w=(s,y)\in[0,T]\times\R^n\\ k\in\mathscr D(w)}}
\Bigl\{k'(s)+Lk(s)+j\bigl[|z-w|+(r-k(s))_+\bigr]\Bigr\}.
\end{equation}
Truncate above at a common bound for $|k'(s)+Lk(s)|$.
These bounded Lipschitz functions are nondecreasing in $r$ and
$G_{j}(z,p(t))\uparrow p'(t)+Lp(t)$ on the graph. Indeed any
limit of nearly minimizing arguments has $w=z$ and $k(t)\ge p(t)$,
so \eqref{eq:order} applies. The convergence is uniform over
compact sets of initial pairs by Dini's theorem.

Consider a sequence of approximations, possibly with varying
data indexed by $i$. Write $q_i=q_{w_i}$ and
$v_i=B^i_{q_i}$. The scalar equation for $v_i$ is
$\mathfrak F^i_{f_i^0}[v_i]+q_i=0$. On $K_R=[0,T]\times\overline B_R$
we have
\[
d_{j,i,R}=\|q_i+Lv_i-G_{j}(\cdot,v_i)\|_{C(K_R;\R)},\qquad
             \lim_{j\to\infty}\limsup_{i\to\infty}d_{j,i,R}=0 .
\]
In fact, at converging points the joint limits of $(v_i,q_i)$
are $(p(t),p'(t))$ with $p\in\mathscr D(z)$ by \eqref{eq:preopt}.

Let $\varphi_{j,i}$ solve the same terminal problem with $q_i$ replaced
by $G_{j}(z,\varphi)-L\varphi$. For fixed $j$, iteration of
$\varphi\mapsto B^i_{G_{j}(\cdot,\varphi)-L\varphi}$ converges uniformly, since each
sup norm difference at $t$ is bounded by $(j+L)$ times the
integral of the preceding one over $[t,T]$. Lemma~\ref{lem:laws} at each iterate
and the uniform factorial bound give local uniform convergence
to the limiting-data solution $\varphi_{j}$ as $i\to\infty$.
All these solutions are uniformly bounded by Gronwall's inequality.
For $R\ge1$, scalar comparison on $K_R$ gives
\[
|v_i-\varphi_{j,i}|\le C e^{C(T-t)}
   \bigl[d_{j,i,R}+(1+|x|^2)/R^2\bigr].
\]
Indeed adding and subtracting the right hand side from $v_i$
gives a supersolution and a subsolution with ordered boundary
values. Monotonicity of $G_{j}$ makes $C$ independent of $j$.
For comparison one first multiplies the unknown by $e^{(L+1)t}$
to obtain a proper equation \cite{CIL}. Letting $i$, then $j$,
then $R$ tend to infinity shows that all limiting diagonal
values coincide. Apply \eqref{eq:order} in both directions. For $D_{\rm m}$
two exponentials have nonzero Wronskian. For $D_\xi$ use
\eqref{eq:singlecross}--\eqref{eq:twomoments}.
\stopprf

\begin{example}[A smooth example outside the scope of \eqref{eq:oneq}]\leavevmode\label{ex:order}%
Let $T=3$, $v=v(y)=y^2/(1+y^2)$, $g(z)=1-\cos z$,
$\sigma_0(\ell)=e^{-1/\sqrt \ell}$ for $\ell>0$ and zero otherwise.
For $D_\xi$ let $B(\tau)=\int_1^2 K(\tau,s)f(s)\,ds$, where
$f\ge0$ is smooth, nonzero and supported in $(1,2)$. Consider
\begin{equation}\label{eq:orderexample}
\begin{gathered}
Y(s)=y,\quad dZ(s)=\sqrt2\,u(s)\sigma_0(v-s)\,dW(s),\quad Z(t)=z,\quad 0\le u(s)\le1,\\
f^0(s,y,z,u)=f(s)g(z),\qquad H_0(y,z)=(v-B(0))g(z).
\end{gathered}
\end{equation}
For $t<v$ the profile at $\tau\le t$ in terminal units is
$[v+B(\tau)-B(0)]\E g(Z(v))$. Since $B'>0$ on $[0,1]$, a larger
current cost corresponds to a larger mean of $g(Z(v))$.
The cumulative difference is nonnegative up to the terminal
payment. At a tie the means agree. For $t\ge v$ the state is
fixed. Thus Theorem~\ref{thm:order} gives uniqueness and stability.

Suppose \eqref{eq:oneq} held in terminal units. Start at
$(0,y,0)$, $v>0$, and set $R(v)=\int_0^v\sigma_0^2(\ell)\,d\ell$.
Then $\sup_{0\le s\le v}\E Z(s)^2\le2R(v)$. From $v$ onwards $\widehat q$ must
be the derivative of the fixed-state profile at its own date,
so this part of $\widehat J_{\widehat q}$ equals $[v+B(v)-B(0)]\E g(Z(v))$.
Before $v$, \eqref{eq:oneq} at zero loss gives
$|\widehat q(s,y,z)|\le C[z^2+R(v)]$. Thus $|\widehat J_{\widehat q}|\le CvR(v)$ for all laws.
Yet actions zero and one give slopes differing by
$B'(0)(1-e^{-R(v)})\ge cR(v)$. Hence $\omega(CvR(v))\ge c'R(v)$.
Since $R(v)\ge c v^{3/2}R'(v)$ by integration over
$[v-v^{3/2}/2,v]$, substitution of $\varepsilon=CvR(v)$ gives
$\int_{0+}^{C R(1/2)/2}\,d\varepsilon/\omega(\varepsilon)\le C'\int_0^{1/2}(1+v^{-1/2})\,dv<\infty$,
contradicting \eqref{eq:osgood}. Adding $2B(0)$ to $H_0$ makes
both costs nonnegative and leaves all comparisons unchanged.
\end{example}

\subsection{Discounted running and terminal costs}\label{sec:costproof}
\no\prf{thm:activation}
First, the minimizer $\alpha$ is continuous by compactness.
Adding the two inequalities in \eqref{eq:eigendata} at $z,z'$
shows that $\alpha(s,\cdot)$ is uniformly Lipschitz. The same
holds for $r_\varphi(s,\alpha(s,\cdot))$ and $g(s,\alpha(s,\cdot))$,
the latter by writing $g$ as the minimum of $G$ plus $zr_\varphi$.
The right hand side of \eqref{eq:voltage} maps the continuous
functions with values in $[0,R]$ into themselves. For two
inputs, its difference at $t$ is bounded by
$C\int_t^T|v_1-v_2|(s)\,ds$. Iteration gives a unique fixed
point on $[0,T]$.

Put $k_*(s)=k(s,v(s))$, $g_{\min}(s)=\min_{u\in U} g(s,u)$ and
$H(s)=h_0+\int_s^T g_{\min}(\theta)\,d\theta$. We have
\begin{equation}\label{eq:compactiv}
   c H(s)\le v(s)\le C H(s),\qquad
   c[k_0(s)+H(s)]\le k_*(s)\le C[k_0(s)+H(s)].
\end{equation}
In fact positivity of the discounts and boundedness of $r_\varphi$
give the lower bound, and $g(s,u_*(s))\le g_{\min}(s)+C v(s)$
gives the upper bound by Gronwall's inequality and monotonicity
of $H$. In particular $\|\vartheta(\cdot,s)\|_\X\le C H(s)$.
Differentiating \eqref{eq:voltage} with $\tau$ fixed and
using \eqref{eq:eigenfunc} gives the classical equation.
For later use, let
\[
R^{u}=\mathbf V_s+\LL^{u}\mathbf V+F(s,y,u),\qquad
\ell(s,u)=G(s,u,v(s))-G(s,u_*(s),v(s)).
\]
For every $\tau$ we have
\begin{equation}\label{eq:resactiv}
\begin{aligned}
\frac{R^{u}(s,y)(\tau)}{\varphi(y)}
&=\lambda(\tau,s)\ell(s,u)
+[\lambda(\tau,s)v(s)-\vartheta(\tau,s)]
                   [r_\varphi(s,u)-r_\varphi(s,u_*(s))],\\
\frac{\|R^{u}(s,y)\|_\X}{\varphi(y)}
&\le C\bigl[\ell(s,u)+H(s)|u-u_*(s)|\bigr].
\end{aligned}
\end{equation}
The second term in the equality vanishes on the diagonal.
It is this term which must be estimated in order to prove
uniqueness among all graph solutions.

\step{An occupation estimate with a time-dependent variance}
Put $\bar b=b_0+Q_0D\log\varphi$. Let $X,Y$ start from $(t,x)$,
with characteristics $(B(s),A(s))$ and $k_*(s)\,(\bar b,Q_0)(Y(s))$,
respectively, where $B(s),A(s)$ are bounded, progressively measurable
and $A(s)\ge0$. Denote their laws at $s$ by $\mu_s,\widetilde \mu_s$. Set
\[
   e(t,b)^2=\E\int_t^b |(B(s),A(s))-k_*(s)\,(\bar b,Q_0)(X(s))|^2\,ds,
               \qquad t<b\le T .
\]
We claim that
\begin{equation}\label{eq:timewtv}
  \int_t^b k_*(s)\|\mu_s-\widetilde \mu_s\|_{\TV}\,ds
                     \le C\sqrt{b-t}\,e(t,b) .
\end{equation}
We use Lemma~\ref{lem:wtv} below for $\omega=1$ and
$(b_*,Q_*)=(\bar b,Q_0)$. Both coefficients are bounded Lipschitz
by \eqref{eq:eigenfunc}. The lemma is proved independently and
its constant is independent of the competing characteristics.

Here are the details needed when $k_*(s)$ approaches zero.
Partition the positive part of $k_0+H$ in $[t,b]$ into the
successive intervals $I_j$, $j\in\mathbb Z$, on which
$2^{-j-1}<k_0+H\le2^{-j}$, ignoring endpoints. Let
$\mathcal I=\{j\in\mathbb Z:|I_j|>0\}$. For $j\in\mathcal I$
write $h_j=|I_j|$, $d_j=2^{-j}$ and
$K_j=\int_{I_j}k_*(s)\,ds\asymp d_jh_j$. Use time
$r=r(s)=\int_t^s k_*(\theta)\,d\theta$, in which the reference diffusion has
coefficients $(\bar b,Q_0)$. Denote the transformed intervals by
$J_j=(r_j,v_j)$, and put $r(b)=\int_t^b k_*(s)\,ds$.
For $v\in J_j$ write $s(v)=(r|_{I_j})^{-1}(v)$.
The transformed drift and covariance are $B(s)/k_*(s),A(s)/k_*(s)$.
If $e_j^2$ is the part of $e(t,b)^2$ over $I_j$, their squared
discrepancy integrated in $r$ on $J_j$ is at most $C e_j^2/d_j$.

On $J_j$, start the reference diffusion with the law of the
transformed $X$ at $r_j$. Conditioning there and using
Lemma~\ref{lem:wtv} gives an integrated total variation at most
$C\sqrt{K_j/d_j}\,e_j\le C\sqrt{h_j}\,e_j$.
We must also compare the two initial distributions on this
interval. Let $P_v$ be the semigroup of $(\bar b,Q_0)$ and $\widehat\mu_v$ the
law of $X$ in the new time. For $r\in J_j$ the remaining
difference is the telescoping sum over $i\in\mathcal I$ with $i<j$ of
$\widehat\mu_{v_i}P_{r-v_i}-\widehat\mu_{r_i}P_{r-r_i}$.
For a smooth compactly supported test $f$ bounded by one,
$\|D^{\iota}P_v f\|_\infty\le C v^{-\iota/2}$ for $\iota=1,2$, $0<v\le r(b)$.
Apply the linear interior estimate used in the proof of
Lemma~\ref{lem:chartrecover} on cylinders
of radius proportional to $\sqrt v$, using $\|P_v f\|_\infty\le1$.
It\^o's formula applied to $P_{r-v}f$ thus bounds each summand
in total variation by
\[
C\int_{J_i}\left[(r-v)^{-1/2}+(r-v)^{-1}\right]
          \E\left[\frac{|(B(s),A(s))-k_*(s)\,(\bar b,Q_0)(X(s))|}{k_*(s)}\right]\,dv,
               \qquad s=s(v).
\]
Integrating over all $r>v_i$ up to $r(b)$ and applying
the Cauchy--Schwarz inequality gives the bound
\[
\frac{C e_i}{\sqrt{d_i}}
\left[\int_0^{K_i}\log^2\left(1+\frac{r(b)-v_i}{\ell}\right)\,d\ell
\right]^{1/2}
\le C e_i\sqrt{(r(b)-v_i)/d_i}.
\]
Here $r(b)$ is bounded, and $\log(1+1/\ell)$ is square integrable
on $(0,\infty)$. Finally,
\[
 \sum_{i\in\mathcal I}\frac{r(b)-v_i}{d_i}
   =\sum_{j\in\mathcal I} K_j\sum_{\substack{i\in\mathcal I\\i<j}}2^i
   \le C\sum_{j\in\mathcal I}h_j .
\]
Applying the Cauchy--Schwarz inequality to both sums proves \eqref{eq:timewtv}.
One may first stop at finitely many intervals and then pass
to the limit. Any final interval with $k_*(s)=0$ carries no weight.

\step{Comparison of arbitrary approximations}
Consider any convergent sequence of data as in the theorem.
A subscript $N$ denotes the current problem, with rates tending
to infinity and tolerances $\epsilon_N$ tending to zero. All $o(1)$
terms below are uniform for initial pairs in compact sets and
over the indicated laws. For the approximation $w_N$, let
$\mathscr R_N(t,x)$ consist of all pairs $(p,\gamma)$ with
$p\in\Rs_{N,\epsilon_N}[w_N](t,x)$ and $\gamma$ the occupation
measure of a concatenation in Lemma~\ref{lem:nearclock} with
first plan realizing $p$ and continuation field $w_N$.
For $(p,\gamma)\in\mathscr R_N(t,x)$, denote by $\gamma^0$ the occupation
of the deterministic control $u_*$ in the same problem and by $M,M^0$
the respective state occupations. Set
\[
S^2=S^2(t,x;\gamma)=\frac{1}{\varphi(x)}
    \int_{[t,T]\times\R^n\times U}\varphi(y)\ell(s,u)\,d\gamma,\qquad
q_N=q_{w_N},\qquad q_{\mathbf V}(s,y)=\Theta_\tau(s,s,y).
\]
To use \eqref{eq:timewtv} introduce, under either law,
\begin{equation}\label{eq:densityphi}
r_{\varphi,N}(s,x,u)=-\LL_N^{u}\varphi/\varphi,\qquad
Z(s)=\frac{\varphi(X(s))}{\varphi(x)}
         \exp\left(\int_t^s r_{\varphi,N}^{\rho(\theta)}(\theta,X(\theta))\,d\theta\right).
\end{equation}
The functions $r_{\varphi,N}(s,x,u)$ are uniformly bounded and converge to
$r_\varphi(s,u)$ locally uniformly. By It\^o's formula, $Z$ is the
stochastic exponential with integrand $D\log\varphi$ against
the state martingale. It is a true martingale by
\eqref{eq:eigenfunc}. In particular $S$ is bounded uniformly
over all starts. Under the probability with density $Z(T)$ the
drift is $b_N^\rho+Q_N^\rho D\log\varphi$, the covariance is
unchanged, and
\[
\widehat\E\int_t^T\int_U |u-u_*(s)|^2\,\rho(s,du)\,ds
                                             \le C S^2 .
\]
For the other law this integral is zero. Thus the
discrepancies $e(t,T)$ from $k_*(s)(\bar b,Q_0)$
are at most $C S+o(1)$ and $o(1)$, respectively, by
\eqref{eq:eigendata} and the Lipschitz assumptions. Indeed
the coefficient errors tend to zero on compact sets and the
tilted processes have uniformly bounded characteristics.

For any bounded Borel $f$, under either law,
\[
\E[\varphi(X(s))f(X(s))]/\varphi(x)=
   \widehat\E\big[e^{-\int_t^s r_{\varphi,N}^{\rho(\theta)}\,d\theta}f(X(s))\big].
\]
Replacing the exponential by $E_*(t,s)$ costs at
most $C\sqrt{s-t}\,S+o(1)$ in total variation, by the preceding
estimate and the Lipschitz bound for $r_\varphi$. Hence
\eqref{eq:compactiv} and \eqref{eq:timewtv} applied to both
laws give
\begin{equation}\label{eq:activeTV}
\frac1{\varphi(x)}\int_{[t,b]\times\R^n} \varphi(y)H(s)\,d|M-M^0|
                    \le C\sqrt{b-t}\,S+o(1).
\end{equation}

Apply It\^o's formula to $\mathbf V$ along the chosen law, and to
$V(s,y)=\Theta(s,s,y)$ along both laws.
In the latter comparison use \eqref{eq:preopt} with the same
$q_N$. From \eqref{eq:resactiv} we obtain
\begin{equation}\label{eq:activeS}
\begin{aligned}
\|p-\mathbf V(t,x)\|_\X/\varphi(x)&\le C[S^2+H(t) S]+o(1),\\
S^2 &\le \frac1{\varphi(x)}
  \int_{[t,T]\times\R^n}|q_N(s,y)-q_{\mathbf V}(s,y)|\,d|M-M^0|+o(1).
\end{aligned}
\end{equation}
Indeed the residual of the diagonal equation with source $q_{\mathbf V}$
is $\varphi(y)\ell(s,u)$ and vanishes at $u_*$. The errors in replacing
the data are $o(1)$ by \eqref{eq:moment}, the bounded derivatives
of the trial field and the local lower bound for $\varphi$.

For $\eta\ge2$ put
\[
B=\sup_{(t,x)\in[0,T]\times\R^n}
\limsup_{\substack{N\to\infty\\(v,z)\to(t,x)}}
\sup_{(p,\gamma)\in\mathscr R_N(v,z)}e^{-\eta(T-v)}S^2(v,z;\gamma),\qquad
b_\eta(s)=e^{\eta(T-s)/2}\sqrt B .
\]
In particular the first estimate of \eqref{eq:activeS} applies
to $p=w_N(s,y)$ at $(s,y)$. By compactness of the set of initial points
under consideration,
$|q_N-q_{\mathbf V}|\le C\varphi(y)\bigl[b_\eta(s)^2+H(s) b_\eta(s)\bigr]+o(1)$ locally uniformly.
Insert this bound in the second estimate, first on compact sets,
then on the whole space by the uniform tail bound and boundedness
of the unscaled derivatives. For $b_\eta(s)^2$ use
$\int_{\R^n}\varphi(y)\,\mu_s(dy)\le C\varphi(x)$ under either law by
\eqref{eq:densityphi}. For $H(s) b_\eta(s)$ integrate the prefix
estimate \eqref{eq:activeTV} against the exponential weight
as in \eqref{eq:wexp}. Multiplying by $e^{-\eta(T-t)}$ and
taking the indicated upper limits gives
\[
                 B\le C(\eta^{-1}+\eta^{-1/2})B .
\]
Hence $B=0$. The first estimate of \eqref{eq:activeS} proves
\eqref{eq:productunique}. For any realizing law, the diagonal
equality in \eqref{eq:conditional} gives $\int_{[t,T]\times\R^n\times U}\varphi(y)\ell(s,u)\,d\gamma=0$.
Strict positivity and \eqref{eq:eigendata} identify its control.
\stopprf

\no\leavevmode\proofanchor{cor:matrixcost}\textbf{Proof of Corollary~\ref{cor:matrixcost}.}\enspace
Since $D\log\varphi=-p$ and
$D^2\varphi/\varphi=pp^\top-\diag(1-p_i^2)$, the mixed entries
cancel in $\LL^{u}\varphi/\varphi$ and leave $-\operatorname{tr}u/2$.
Projection of $z I_{n}/(2\mu_f(s))$ onto $U$ gives
\eqref{eq:sechcontrol} with $z$ in place of $v(s)$. This
verifies \eqref{eq:eigendata} with $(b_0,Q_0)=(p,I_{n})$,
$k_0=0$ and quadratic constant $\tfrac12\min_{s\in[0,T]}\mu_f(s)$. Now apply \eqref{eq:compactiv}.

Take the parameters in the last assertion and $D_\xi$. Since $0<h_0<2\mu_f$, the control is interior near $T$.
For $t<s<T$ one has
$D_\xi(s-t)D_\xi(T-s)<D_\xi(T-t)$, and similarly
at every payment date after $s$. It follows from
\eqref{eq:voltage} that $\lambda(t,s)v(s)-\vartheta(t,s)<0$.
By \eqref{eq:resactiv}, increasing $u_*$ by a small positive
multiple of $I_{n}$ on an interior subinterval near $T$ lowers
the cost of the initial player at $t$. Indeed the first term
is quadratic in this change, whereas the second is linear.

Put $L(\tau)=D_\xi(T-\tau)$. Either scalar condition would give
$\widehat q(t,x)=\varphi(x)\partial_\tau[\vartheta(\tau,t)/L(\tau)]_{\tau=t}$
by \eqref{eq:twodata} and uniqueness. For this source the
scalar excess of a law over the minimum equals
$\int_{[t,T]\times\R^n\times U}\varphi(y)\ell(s,u)/L(s)\,d\gamma$ by the diagonal equation.
Fix $t<T$ and take $u_\epsilon(s)=u_*(s)+\epsilon\chi(s)I_{n}$
with a smooth nonzero $\chi\ge0$ supported in the interior
region near $T$. Let $\gamma_\epsilon$ be the occupation measure of
$u_\epsilon$. Its excess is $O(\epsilon^2)$. On the other hand,
differentiating the normalized residual in
\eqref{eq:resactiv} and using \eqref{eq:eigenfunc} gives
\begin{equation}\label{eq:osgoodfailure}
\begin{aligned}
S_t(\gamma_\epsilon)-\widehat q(t,x)
&=\tfrac {n}2\epsilon\varphi(x)
\int_t^T\chi(s)E_*(t,s)D_t(s)\,ds+O(\epsilon^2),\\
D_t(s)&=K_\tau(t,s)v(s)
   -\int_s^T K_\tau(t,\theta)g(\theta,u_*(\theta))E_*(s,\theta)\,d\theta .
\end{aligned}
\end{equation}
Near $T$, the first term of $D_t(s)$ is comparable to $T-s$
and the second is $O((T-s)^2)$. Choose the support of $\chi$ there.
Thus $\omega(C\epsilon^2)\ge c\epsilon$ for all sufficiently
small $\epsilon>0$, contradicting the integral condition in
\eqref{eq:osgood}. Condition \eqref{eq:occ} also fails.
Indeed the controls $0$ and $I_{n}$ give mutually singular
state occupations, since one state is fixed and the other
has a density at every positive elapsed time by Girsanov's
theorem. Thus $\mathcal E=0$ although the occupations differ.
\stopprf

\section{Occupation Measures and Controlled Degeneracy}\label{sec:estimates}
\subsection{Comparison by convexity}\label{sec:occ}
\no\prf{thm:occ}
Use the terminal units of \hypref{H4}. Then $h_L'=0$ and
\[
F_L(s,y,u)(\tau)-f_L^0(s,y,u)
 =[\lambda_L(\tau,s)-1]f_L^0(s,y,u).
\]
The multiplier on the right is independent of $u$ and uniformly
bounded in $C^1([0,T];\R)$ as a function of $\tau$.
For $\bar M=(M_1+M_2)/2$ let $\bar\gamma$
use $\bar M$ and the mean action in \eqref{eq:energy}. Affineness
gives \eqref{eq:FP} for $\bar\gamma$, and Jensen's inequality for conditional expectations gives
\begin{equation}\label{eq:mix}
\sum_{i=1}^2 J_q(\gamma_i)-2J_q(\bar\gamma)\ge\tfrac {\mu_f}2 \mathcal E .
\end{equation}
For two minimizers $\mathcal E=0$. Thus $M_1=M_2$ by \eqref{eq:occ},
both actions equal $\bar u$ almost everywhere and narrow continuity
determines the terminal law. Pairing a minimizer with itself
also proves strictness. By Lemma~\ref{lem:laws} the optimal pair
exists and depends continuously on the initial pair.

\step{Estimates for two near minimizers}
Keep the dynamics fixed. Allow two costs of distance $\delta\le1$
as in the theorem, two bounded sources $q_i$ and losses
$\ell_i=J^i_{q_i}(\gamma_i)-B^i_{q_i}(t,x)$. Write
$\ell=\ell_1+\ell_2+\delta$, $A_\beta=N_\beta(q_1-q_2)$.
Testing both laws against $\bar\gamma$ in \eqref{eq:mix} gives
\begin{equation}\label{eq:eaction}
\begin{aligned}
\tfrac{\mu_f}2 \mathcal E
&\le C\ell+\frac12\int_{[t,T]\times\R^n}(q_1-q_2)\,d(M_1-M_2) \le C\ell+C e^{\beta(T-t)}\beta^{-\nu} A_\beta\sqrt{\mathcal E} .
\end{aligned}
\end{equation}
For the last bound integrate \eqref{eq:occ} up to $t+v$
against $\beta e^{-\beta v}\,dv$ over $[0,\infty)$, extending the prefix
constantly beyond $T$.

Put $b=\sqrt {\mathcal E}+\ell$. We claim
\begin{equation}\label{eq:etoprofile}
      \|p^1_{\gamma_1}-p^2_{\gamma_2}\|_\X\le C b .
\end{equation}
Indeed $|J^1_0(\gamma_1)-J^2_0(\gamma_2)|\le Cb$ by mutual
comparison at $q_1,q_2$ and \eqref{eq:occ}. For the remaining
integrals of $F_L(s,y,u)-f_L^0(s,y,u)$ use the first cost for both
laws at an error of at most $2T\delta$. If one cost is Lipschitz in the action,
use that cost first, insert $\bar u$ and apply the Cauchy--Schwarz inequality
and \eqref{eq:occ}.

Under \eqref{eq:roughcost} write $f_L^0$ for the first
running cost. For any Borel action $c=c(s,y)$ we have
\begin{equation}\label{eq:oneslope}
\begin{gathered}
\int_{[t,T]\times\R^n\times U}\bigl[f_L^0(s,y,u)-f_L^0(s,y,c(s,y))\bigr]\,d\gamma_i
\le C[S_i(c)+\ell],\\
S_i(c)^2=\int_{[t,T]\times\R^n\times U}|u-c(s,y)|^2\,d\gamma_i .
\end{gathered}
\end{equation}
For continuous $c$ a feasible pair exists by Euler approximation.
Its energy with $\gamma_i$ is at most $S_i(c)^2$, by conditional
least squares. Test at $q_i$, use \eqref{eq:roughcost} for
the terminal term and \eqref{eq:occ} to move $f_L^0(s,y,c(s,y))-q_i$
to $M_i$. Replacing the second cost by the first costs at most
$C\delta$. Approximation under $M_i$ by Lusin's theorem,
continuous extension and projection onto $U$ proves the Borel case.

For $b>0$ choose a Borel minimizer $c=c(s,y)\in U$ of
$f_L^0(s,y,c)+|c-\bar u(s,y)|^2/b$. Pointwise comparison with $u$
and \eqref{eq:oneslope} give, for
$D=\sum_{i=1}^2\int_{[t,T]\times\R^n}|c-\bar u|^2\,dM_i$,
\[
\begin{gathered}
D\le \mathcal E+Cb(\sqrt{\mathcal E}+\sqrt D+\ell),\\
\int_{[t,T]\times\R^n\times U}
\bigl[f_L^0(s,y,c(s,y))-f_L^0(s,y,u)\bigr]_+\,d\gamma_i\le \mathcal E/b .
\end{gathered}
\]
Thus $D\le Cb^2$ and \eqref{eq:oneslope} gives
$\int_{[t,T]\times\R^n\times U}|f_L^0(s,y,u)-f_L^0(s,y,c(s,y))|\,d\gamma_i\le Cb$.
Insert $c$ in the remaining integrals and use \eqref{eq:occ}.
For $b=0$ the pairs coincide. This proves \eqref{eq:etoprofile}.

\step{The fixed point}
For exact optimizers with the same cost, \eqref{eq:eaction}
and \eqref{eq:etoprofile} give \eqref{eq:timeiteration} on the
invariant closed ball. At the fixed point $q$ set
$\mathbf V(t,x)=p_{\gamma_q^{t,x}}$. Fix $(t,x)$ and write $\gamma_q=\gamma_q^{t,x}$.
By dynamic programming every conditional tail at a deterministic
cut projects to the unique optimal pair there. Hence
\eqref{eq:common} holds. Integrating the derivative of each
conditional cost at its own date gives, by Fubini's theorem,
\begin{equation}\label{eq:consistency}
\begin{aligned}
\int_{[t,T]\times\R^n}q\,dM_{\gamma_q}
&=\int_{[t,T]\times\R^n\times U}
   \left[\int_t^s \partial_\tau\lambda_L(\tau,s)\,d\tau\right]
          f_L^0(s,y,u)\,d\gamma_q\\
&=\int_{[t,T]\times\R^n\times U}
   \bigl[f_L^0(s,y,u)-F_L(s,y,u)(t)\bigr]\,d\gamma_q .
\end{aligned}
\end{equation}
Thus $V(t,x)=B_q(t,x)$ and Lemma~\ref{lem:diagonal} gives
\eqref{eq:direct}. Conversely every equilibrium realizes an
optimum at its own source, which must be this fixed point.

For different costs, at the two fixed points the same estimates
give $A_\beta\le C\sqrt\delta+C\beta^{-\nu}A_\beta$. Fixing
$\beta$ large gives \eqref{eq:coststab} by \eqref{eq:occ}.
For converging dynamics and costs with uniform hypotheses,
iterate from zero. At each iterate the optimal pairs converge
at moving starts by Lemma~\ref{lem:laws} and uniqueness. The
uniform geometric remainder gives local uniform convergence
of the fixed points, hence convergence of the optimal pairs
and profiles by the same lemma.

\step{Identification of all limits}
For each problem in the sequence use its own $L(\tau)=\lambda(\tau,T)$.
If a concatenation with occupation $\gamma_N$ realizes an approximate
profile $p$ for $w_N$ with tolerance $\epsilon_N$, it also realizes
$p/L$ for $w_N/L$ with tolerance $\epsilon_N\|1/L\|_\infty$.
The factor $\|1/L\|_\infty$ stays bounded since the discounts
converge uniformly to a positive limit on the triangle.
Apply \eqref{eq:preopt} in these units, with $q_N$ computed from
the normalized field. Let $q_*,\gamma_*$ be the fixed point and
optimal occupation in the same units. With $\Delta_N=q_N-q_*$ and
$\ell_N=J_{q_N}(\gamma_N)-B_{q_N}(t,x)$, \eqref{eq:mix} gives
\begin{equation}\label{eq:nearenergy}
\tfrac {\mu_f}2 \mathcal E\le \ell_N+\frac12\int_{[t,T]\times\R^n}\Delta_N(s,y)\,d(M_N-M_*) .
\end{equation}
Here $\ell_N\to0$ locally uniformly. Put
\[
A=\sup_{(s,y)\in[0,T]\times\R^n}\limsup_{N\to\infty,\,(v,z)\to(s,y)}
             e^{-\beta(T-v)}|\Delta_N(v,z)|.
\]
The weighted differences are bounded by $A+o(1)$ on each
compact set. For starts tending to $(t,x)$ pass to a subsequence
with $\mathcal E\to \mathcal E_0$. In \eqref{eq:nearenergy} apply this bound
on large balls, \eqref{eq:moment} outside, and integrate
\eqref{eq:occ} as in \eqref{eq:eaction}. Taking limits and
then increasing the radius gives
\[
\frac{\mu_f}2 \mathcal E_0\le C e^{\beta(T-t)}\beta^{-\nu} A\sqrt{\mathcal E_0}.
\]
For $p=w_N(v,z)$ at $(v,z)$, \eqref{eq:etoprofile} therefore
gives $A\le C\beta^{-\nu}A$. Thus $A=0$ for large $\beta$,
and $\mathcal E\to0$ for every approximate profile. The occupations
have the same limits by \eqref{eq:occ} and insertion of $\bar u$
in bounded continuous tests, using tightness and \eqref{eq:energy}.
Equation \eqref{eq:etoprofile} proves the asserted convergence.
\stopprf

\no\leavevmode\proofanchor{cor:occ}\textbf{Proof of Corollary~\ref{cor:occ}.}\enspace
In (i), the martingale problem with any Borel action $c$ has
a unique state law by change of drift from one fixed action.
Indeed the factor $\sigma(s,x,u_0)$ is Lipschitz and the drift
difference has the form $\sigma(s,x,u_0)v$ with
$|v|\le L|c-u_0|$. The density can be written as a stochastic
exponential against the state martingale with integrand
$Q^+(b(s,x,c(s,x))-b(s,x,u_0))$. The quadratic variation of this integral
is bounded, even if the integrand itself is not. Exponential
change in either direction therefore gives existence and uniqueness
in law. For a forward pair use the conditional mean action
$c_i$ by affineness and Lemma~\ref{lem:laws}. Comparing on
$[t,r]$ to the law under $\bar u$ gives relative entropy
at most
\[
\tfrac12 L^2\int_{[t,r]\times\R^n} |c_i-\bar u|^2\,dM_i
        \le \tfrac12 L^2\int_{[t,r]\times\R^n\times U} |u-\bar u|^2\,d\gamma_i .
\]
This follows by taking the logarithm of the exponential under
the first law. Pinsker's inequality and projection give a
total variation bound $C\sqrt{\mathcal E_{t,r}}$ at each date up to
$r$. Integrating gives \eqref{eq:occ} with $\nu=1$ and the
terminal bounds.

For (ii) use the linear estimates of Section~\ref{sec:est}
and Lemma~\ref{lem:kry} below with $a_p=(D+2)/(2p)$. Solve the backward linear equation with policy $\bar u$,
terminal zero at $r$ and arbitrary smooth scalar source $\phi$
of sup norm at most one. Its solution $v$ satisfies
$\|\D v\|_\infty+|\D^2v|_{p,\uc}\le C$, uniformly in the
source and the cut. We apply It\^o's formula to $v$ under the two
laws. Subtracting the resulting identities cancels the common
initial value $v(t,x)$ and gives
\[
\begin{aligned}
\left|\int_{[t,r]\times\R^n}\phi\,d(M_1-M_2)\right|
&\le C\sqrt{\mathcal E_{t,r}}\left[\sum_{i=1}^2\int_{[t,r]\times\R^n}
        (|\D v|^2+|\D^2v|^2)\,dM_i\right]^{1/2}\\
&\le C\sqrt{\mathcal E_{t,r}}(r-t)^{1/2-a_p}.
\end{aligned}
\]
We used Lipschitz dependence in the action and \eqref{eq:kry}
with $p/2$. The supremum over such smooth tests gives the
full total variation by regularity of finite Borel measures.
Using a bounded $C_b^2(\R^n;\R)$ terminal test and zero running cost
in the same argument proves the remaining estimate. The positive
change of units affects neither the energy nor the state law.
\stopprf

\subsection{Estimates in a time-dependent subspace}\label{sec:est}
Assume \hypref{H5}. The following estimates are uniform on
subintervals $[t_0,t_1]\subset[0,T]$. For an integrability exponent $q$ put
\[
 a_q=\frac{D+2}{2q},\qquad \sigma_q=\tfrac12-a_q,\qquad
               L_\eta=\partial_s+\tfrac\eta2\Delta .
\]

\step{The Gaussian kernel}
Let $c(s)$ be measurable, $\mu^{-1}I_{n_1}\le c\le\mu I_{n_1}$.
Use the Gaussian density $\Gamma_G$ of covariance $G$ and put
\begin{equation}\label{eq:R}
\begin{aligned}
G_{s,v}&=\int_s^v \bigl[B(\ell)c(\ell)B(\ell)^\top+\eta I_{n}\bigr]\,d\ell,\\
R_{\kappa_{\rm d},c}^\eta f(s,x)&=\int_s^{t_1}e^{-\kappa_{\rm d}(v-s)}
                    (\Gamma_{G_{s,v}}*f(v,\cdot))(x)\,dv .
\end{aligned}
\end{equation}
Here $\kappa_{\rm d}\ge1$ is a damping parameter, unrelated to a discount.
For $f:[t_0,t_1]\times\R^n\to E$ with $E$ a finite-dimensional real
normed space, write $\|f\|_q=\|f\|_{L^q([t_0,t_1]\times\R^n;E)}$ unless otherwise specified.

\begin{lemma}
For $1<q<\infty$\label{lem:heat} and scalar data, $w=R_{\kappa_{\rm d},c}^\eta f$
satisfies
\begin{equation}\label{eq:green}
\begin{aligned}
\kappa_{\rm d}\|w\|_q+\sqrt{\kappa_{\rm d}}\|\Y w\|_q+
\|\D^2w\|_q+\|L_\eta w\|_q&\le C_q\|f\|_q,\\
\kappa_{\rm d}^{1-a_q}\|w\|_\infty+
\kappa_{\rm d}^{\sigma_q}\|\Y w\|_\infty&\le C_q\|f\|_q
                                   \quad(q>D+2).
\end{aligned}
\end{equation}
The constants depend only on $n_1,k,\mu,q$. In the second line
both functions have continuous versions vanishing at $t_1$.
\end{lemma}
\begin{proof}
For $h=v-s$, expansion of $B(s+h\ell)$ in powers of $\ell$ gives
\[
\det G_{s,v}\ge c_*h^D,\qquad
B(s)B(s)^\top+\eta I_{n}\le C h^{-1}G_{s,v}.
\]
Indeed $B(s+h\ell)=e^{sJ}\diag(I_{n_1},h I_{n_1},\ldots,h^k I_{n_1})B(\ell)$
with $J$ the block shift having $I_{n_1}$ on the first subdiagonal.
The integral of $B(\ell)B(\ell)^\top$ on $[0,1]$ is positive definite
and $\det e^{sJ}=1$. Evaluation at zero of a polynomial is
bounded by its $L^2((0,1);\R)$ norm times a degree-dependent constant.
This proves the second assertion. Thus the Gaussian and its
$\Y$ derivatives have $L^1$ norms at most $1,Ch^{-1/2}$, and
$L^{q'}$ norms at most $Ch^{-D/(2q)},Ch^{-1/2-D/(2q)}$, where
$1/q+1/q'=1$. Young's inequality and H\"older's inequality in
time give the asserted orders except for the second derivatives.
Continuity follows by approximation.

For $\eta=0$, without damping, the transformation
$z=e^{-sJ}x$ turns the reference operator into one with drift
$-Jz$ and covariance $c(s)$ in the first $n_1$ coordinates.
It preserves volume and takes $\D^2$ to the Hessian in these
coordinates. The $L^q$ bound is exactly the active second
derivative estimate of \cite[Theorem~4.1 of the preprint]{Brunick}, with input
extended by zero and with subdiagonal blocks $-I_{n_1}$. For
$k=0$ it is the ordinary parabolic instance of that estimate.
To insert $\eta I_{n}$, translate the input at $v$ by an
independent Brownian motion of variance rate $\eta I_{n}$ and
translate the output at $s$ back by its value at $s$. Averaging
inserts the additional Gaussian. Independently cut the interval
at Poisson times of rate $\kappa_{\rm d}$ and integrate within each piece.
The probability that $s,v$ are in the same piece inserts
$e^{-\kappa_{\rm d}(v-s)}$. For each realization translations preserve
the norm and the $q$th powers add over the pieces. The identities
are valid in distributions by testing against smooth compact
functions before averaging. Finally
\[
 (\kappa_{\rm d}-L_\eta-\tfrac12 c:\D^2)w=f
\]
by the Gaussian formula, first for smooth inputs and then
in distributions. This proves the remaining estimate.
\end{proof}

\step{The space of solutions with zero terminal value}
Use the completion of smooth functions of bounded spatial support
vanishing at $t_1$ for the norm
\begin{equation}\label{eq:Nq}
\cN_{q,\kappa_{\rm d}}(w)=\kappa_{\rm d}\|w\|_q+\sqrt{\kappa_{\rm d}}\|\Y w\|_q+
         \|\D^2w\|_q+\|L_\eta w\|_q .
\end{equation}
The domain does not depend on $\kappa_{\rm d}\ge1$. It is the range
of $R_{\kappa_{\rm d},I_{n_1}}^\eta$ on $L^q([t_0,t_1]\times\R^n;\R)$. Indeed the Gaussian formula
is the inverse on the smooth core, by differentiation of the
convolution. For a smooth compact input the integral, with
$c=I_{n_1}$, is smooth up to the initial and final times, and
spatial cutoffs approximate it in \eqref{eq:Nq}. Density and
\eqref{eq:green} give both inclusions. For time-measurable
$c$ the estimate on the core follows by applying
\eqref{eq:green} to $(\kappa_{\rm d}-L_\eta-c:\D^2/2)w$,
using absolute continuity in time of the integrated covariance.
The estimate thus extends to the completion. Smooth approximation
in this domain simultaneously approximates the field and its
first active derivatives uniformly when $q>D+2$. 

\begin{lemma}\label{lem:res}
For $q=p,p/2$ there exist $K_q$ depending only on $n_1,k,\mu,q$,
and $\kappa_{\rm d,0}$ allowed also to depend on $T,\omega_0$ and
the drift bound, with the following properties. If
\[
\kappa_{\rm d}\ge\kappa_{\rm d,0},\qquad
\delta_Q\le\delta_Q^*=\min\bigl((4\mu)^{-1},(4K_p)^{-1},(4K_{p/2})^{-1}\bigr),
\]
then the zero-terminal equation
\begin{equation}\label{eq:res}
(\kappa_{\rm d}-L_\eta-\tfrac12 C:\D^2-\zeta\cdot\D)w=f,
\qquad |C-C_0|\le\delta_Q,\quad|\zeta|\le K
\end{equation}
has an inverse for bounded Borel coefficients. In global $L^q([t_0,t_1]\times\R^n;\R)$
it maps into the domain above. For $|f|_{q,\uc}<\infty$ it
maps into the corresponding weighted domain described in the
proof and satisfies
\begin{equation}\label{eq:local}
\begin{aligned}
&\cN^{\uc}_{q,\kappa_{\rm d}}(w)\le 2K_q |f|_{q,\uc},\\
&\kappa_{\rm d}^{1-a_q}\|w\|_\infty+
   \kappa_{\rm d}^{\sigma_q}\|\Y w\|_\infty\le C_q' |f|_{q,\uc}.
\end{aligned}
\end{equation}
Here $\cN^\uc$ uses $|\cdot|_{q,\uc}$ in each term.
For the first line $K_q$ may be enlarged by a dimensional
factor before fixing $\delta_Q^*$. Let $w_i$, $i=1,2$, solve
the zero-terminal equations
\[
(\kappa_{\rm d}-L_\eta)w_i=\min_{u\in U}
\Bigl[\frac12 C:\D^2 w_i+\zeta\cdot\D w_i+f_i\Bigr].
\]
Assume that $C,\zeta$ are common to both equations and satisfy
the above bounds, and that $C,\zeta,f_i$ are continuous in $u$.
Then \eqref{eq:local} holds with
\[
w=w_1-w_2,\qquad f=g,\qquad
g(s,x)=\sup_{u\in U}|f_1(s,x,u)-f_2(s,x,u)|.
\]
\end{lemma}

\begin{proof}
First take the center $C_0$ and zero drift. Fix a radius $r_0$
and a smooth partition $(\chi_i)_{i\in\mathcal I}$ with a countable
index set $\mathcal I$ and bounded overlap, such that
$\supp\chi_i\subset B_{r_0}(x_i)$ and $\sum_{i\in\mathcal I}|\chi_i|^q=1$.
One may normalize translates of a smooth
nonnegative bump flat at its boundary. Freeze at $C_0(s,x_i)$
and apply Lemma~\ref{lem:heat} to $\chi_i w$. Taking the
$\ell^q$ sum over $i\in\mathcal I$ gives
\begin{equation}\label{eq:freezing}
\cN_{q,\kappa_{\rm d}}(w)\le
C_q\bigl[\|f\|_q+\omega_0(r_0)\|\D^2w\|_q\bigr]
      +C_{r_0,T}(\|\Y w\|_q+\|w\|_q).
\end{equation}
Here $f=(\kappa_{\rm d}-L_\eta-C_0:\D^2/2)w$. Each product rule
term in which the cutoff is differentiated has at most one
derivative of $w$, in $\Y$. In particular the coefficient
of the leading error has no dependence on the radius or $T$.
Choose the radius small, then $\kappa_{\rm d}$ large. This proves
the global estimate with a leading constant depending only
on $n_1,k,\mu,q$. The same argument holds along the segment
from $I_{n_1}$ to $C_0$. Surjectivity follows from that at $I_{n_1}$
by dividing this segment into finitely many pieces and using
a Neumann series on each. The length of the pieces is bounded
below in terms of the common inverse norm and the uniform
matrix bound.

For the local norms use $\chi_\xi(x)=(1+|x-\xi|^2)^{-n}$.
Then $\sup_{\xi\in\R^n}\|\chi_\xi f\|_q$ is equivalent to $|f|_{q,\uc}$
by a unit-cube cover. The weighted domain requires $\chi_\xi w$
to belong to the global domain with uniformly bounded norms.
Conjugation by $\chi_\xi$ adds only bounded first and zeroth
order coefficients because the first two derivatives of
$\log\chi_\xi$ are uniformly bounded. Their cost in the
inverse estimate is $C_T/\sqrt{\kappa_{\rm d}}$ and is absorbed by
increasing $\kappa_{\rm d,0}$. Solve first with one weight. The ratio
of any two fixed weights and its first two derivatives are
bounded, so the solution belongs to every such domain and
is the same by uniqueness. Taking suprema over $\xi\in\R^n$ proves the first
line of \eqref{eq:local} at the center, with constant $K_q$
chosen to cover all equivalence factors. The second follows
from Lemma~\ref{lem:heat} with $c=I_{n_1}$ applied to $\chi_\xi w$
and then evaluated at $x=\xi$. In particular local approximation
in a fixed weight gives uniform approximation on compact sets
of $w,\Y w$.

For general coefficients write the perturbation on the right.
In the norm $\cN_{q,\kappa_{\rm d}}^\uc$ the Lipschitz constant of the
resulting iteration is at most
$K_q(\delta_Q/2+K/\sqrt{\kappa_{\rm d}})$. This is at most $1/2$ after
the stated choices. The same proof applies to the global
spaces. For the scalar minimum move the common center to the
left and put on the right
\[
\min_{u\in U}\Bigl[\frac12(C(s,x,u)-C_0):\D^2w+
                     \zeta(s,x,u)\cdot\D w+f(s,x,u)\Bigr].
\]
The same Lipschitz bound holds in $w$. For fixed $w$, replacing
$f_1$ by $f_2$ changes the minimum by at most $g(s,x)$ in absolute
value. The contraction principle gives existence, uniqueness
and the difference estimates. Solutions obtained in the $p$ and
$p/2$ weighted domains for a common source agree. Indeed
the local $p$ bounds give the local $p/2$ bounds and the
domain inclusion follows by cutoffs and local approximation,
or by using a square of the weight for the smaller exponent.
\end{proof}

We will use \eqref{eq:local} in an undamped terminal equation
by multiplying differences by $e^{-\beta(t_1-s)}$. In particular
the equation $L_\eta w+\frac12 C:\D^2w+\zeta\cdot\D w+f=0$
with zero terminal data has
\begin{equation}\label{eq:damp}
\cN^\uc_{q,\beta}(e^{-\beta(t_1-s)}w)
+\beta^{\sigma_q}N_{\beta,t_1}(w,\Y w)
             \le C |e^{-\beta(t_1-s)} f|_{q,\uc}.
\end{equation}
Here $N_{\beta,t_1}(w,\Y w)$ is the supremum of
$e^{-\beta(t_1-s)}(|w|+|\Y w|)$ over $(s,x)\in[t_0,t_1]\times\R^n$.
For nonzero $C_b^2(\R^n;\R)$ terminal data subtract the time-constant
extension first. We always use the weighted domain for this
difference. For a fixed large $\beta$ this also gives the
unweighted estimates, with a constant depending on $T$.
The bounds apply to the scalar minimum since multiplication
is by a positive function.

Applying the preceding estimates to the backward equation
gives the following bound on the occupation measure.

\begin{lemma}\label{lem:kry}
Under the coefficient bounds in \hypref{H5} with
$\delta_Q\le\delta_Q^*$, for every admissible law and every
Borel function $f$, $q=p,p/2$, $h_1=r-t>0$,
\begin{equation}\label{eq:kry}
\E^{\pr}\int_t^r |f(s,X(s))|\,ds
   \le C h_1^{1-a_q}|f|_{q,\uc;[t,r]} .
\end{equation}
The same holds conditionally after every deterministic cut.
The bound holds for all continuous semimartingales with the
given frame and adapted bounded drift and covariance coefficients
in the indicated range at their own state. For any Borel
feedback the martingale problem for its averaged coefficients
has exactly one state law at every start.
\end{lemma}

\begin{proof}
Use a nonnegative spatial mollifier supported on a ball of
radius $\epsilon$. Convolve the state marginals, the active
drift flux and the active covariance flux in the forward
equation. Divide the latter two by the mollified density
where positive. At zero density use $0,C_0$. The frame is
independent of $x$, so the resulting equation is exact. The
mollified density $m^\epsilon$ belongs to $L^{q'}([t,r]\times\R^n;\R)$ on the
strip for fixed $\epsilon$ and the new matrix differs from
$C_0$ by at most $\delta_Q+\omega_0(\epsilon)$. For small $\epsilon$
the proof of Lemma~\ref{lem:res} still gives its estimates,
since there is slack in the choice of $\delta_Q^*$.

For smooth compactly supported $f\ge0$ solve \eqref{eq:res}
for these coefficients with terminal zero at $r$,
$\kappa_{\rm d}=\kappa_{\rm d,0}+h_1^{-1}$. In the forward equation test
with $e^{-\kappa_{\rm d}(s-t)}w$. Approximation in the global
domain is justified by $m^\epsilon\in L^{q'}([t,r]\times\R^n;\R)$, and by uniform
convergence at the starting date. Thus
\[
\int_t^r\!\int_{\R^n} e^{-\kappa_{\rm d}(s-t)}f(s,y)m^\epsilon(s,y)\,dy\,ds
   =\int_{\R^n} w(t,y)m^\epsilon(t,y)\,dy
   \le C h_1^{1-a_q}|f|_{q,\uc;[t,r]} .
\]
The exponential is bounded below by $e^{-1-\kappa_{\rm d,0}T}$.
Pass to the limit. On each bounded spatial set $K$ the resulting
measure has a density in $L^{q'}([t,r]\times K;\R)$ by duality. Approximation on
compact sets followed by monotone spatial truncation gives
\eqref{eq:kry} for measurable inputs. Conditioning preserves
the characteristic bounds, proving the conditional assertion.
In particular the occupation ignores any space-time Lebesgue
null set. Also
\begin{equation}\label{eq:drift2}
\left[\E^{\pr}\left(\int_t^r |f(s,X(s))|\,ds\right)^2\right]^{1/2}
   \le C h_1^{1-a_p}|f|_{p,\uc;[t,r]}
\end{equation}
by the Cauchy--Schwarz inequality in time and \eqref{eq:kry} with $q=p/2$.

For any field in the weighted domain plus a $C_b^2(\R^n;\R)$ terminal
extension, It\^o's formula is valid with drift
\[
   L_\eta w+\zeta(s)\cdot\D w+\tfrac12 C(s):\D^2 w .
\]
Indeed, stop on a ball and approximate a fixed weighted field
in the global domain. Formula \eqref{eq:kry} gives convergence
of the integrated drifts, and local uniform convergence of
$\Y w$ gives convergence of the stochastic integrals. Increase
the ball using boundedness of the fields, the gradient bound
and integrability of the drift. This proof applies to the $p/2$ domain as well.

For a Borel feedback, approximate its averaged coefficients
by spatial convolution. These coefficients are measurable
in time and globally Lipschitz in space for each approximation,
and their active square roots have the same property by
positive definiteness in that space. The resulting laws are
tight by \eqref{eq:moment}. The estimate just proved, uniform
for small $\epsilon$, passes to limit laws by continuous tests.
The smooth spatial approximations of the feedback coefficients
converge in $L^q(K;E)$ on compact strips $K$. To pass the martingale
identities, first replace the limiting Borel coefficients on
the support of a state test by continuous functions close in
that norm. Formula \eqref{eq:kry} for the approximating and
limiting laws bounds both errors. This proves existence.
For uniqueness, solve the backward linear equation for this
feedback up to any deterministic date with a compact smooth
terminal function and zero source. The version of It\^o's formula just
proved gives the conditional expectation of that function
at each earlier date. These functions determine probabilities,
hence all finite-dimensional distributions are fixed.
\end{proof}

In particular, if a scalar equation with a minimum has a
solution in the weighted domain after subtraction of its terminal
data, the solution has the usual value representation. Under
every law its drift plus running cost is nonnegative almost
everywhere in occupation, and a measurable minimizing action
has a state law by Lemma~\ref{lem:kry}. A Borel minimizer exists
by compactness and continuity in $u$. All weak derivatives
are assigned Borel versions. In this argument no optimization over representatives on null
sets is involved.

\no\prf{thm:frame}
We use the normalized data $F_L,h_L$ specified before \hypref{H4}.
We first establish an occupation bound on rescaled cylinders,
uniform over adapted controls.

\begin{lemma}\label{lem:frameosc}
For $0<r\le1$, $t_0+4r^2\le T$, put
\[
L_r^2=\int_{t_0}^{t_0+r^2}(B(s)B(s)^\top+\eta I_{n})\,ds,
   \quad L_r\text{ positive definite},\qquad
D_r=[t_0,t_0+4r^2]\times(x+L_r\overline B_{2R}).
\]
There are $R>2$, $0<\theta<1/4$, $\nu>0$ and $r_0>0$
such that for $0<r\le r_0$ and $Nr^2\ge1$,
\begin{equation}\label{eq:fosc}
   \Omega_N(D_{\theta r},j)\le(1-\nu)\Omega_N(D_r,j)
                                 +Cr^2+C/(Nr^2)
\end{equation}
for all dual tests of norm at most one, uniformly in $\eta$.
The small variation threshold can be chosen depending only
on $n_1,k,\mu,p$.
\end{lemma}

\begin{proof}
Use time $v=(s-t_0)/r^2$ and position $z=L_r^{-1}(y-x)$.
The drift and covariance in these coordinates are
\[
rF(v)\zeta(s),\qquad F(v)C(s)F(v)^\top+D_0,\qquad
F(v)=rL_r^{-1}B(t_0+r^2 v)=P B(v),\quad
D_0=\eta r^2L_r^{-2}.
\]
Here $P=L_r^{-1}e^{t_0J}\diag(rI_{n_1},r^3 I_{n_1},\ldots,r^{2k+1}I_{n_1})$
is invertible, $\int_0^1 FF^\top\,dv+D_0=I_{n}$, and
$|P|+|D_0|\le C$ by positivity of the unit Gram matrix.
In this proof $F$ denotes the transformed frame only.
Consequently the transformed coefficients are bounded on
$[0,4]$ when $r\|\zeta\|_\infty\le1$. Also
$L_{\theta r}^2\le C\theta^2L_r^2$, so $\theta$ can be
fixed such that starts in $D_{\theta r}$ have $|z|\le1$,
$v\le1/4$.

Freeze at $c(v)=C_0(t_0+r^2v,x)$. Write $G_{v,v+h}$ for the
integral of $FcF^\top+D_0$ over $[v,v+h]\subset[0,4]$.
Uniformly for $0<h\le1$,
\begin{equation}\label{eq:gramframe}
G_{v,v+h}\ge c_1 h^{2k+1} I_{n},\qquad
    F(v)F(v)^\top\le C h^{-1}G_{v,v+h}.
\end{equation}
Indeed for a polynomial of degree at most $k$ the squared norm
on $[v,v+h]$ controls $h^{2k+1}$ times its squared norm on
$[0,1]$, by expanding at $v$ and using equivalence of norms on
polynomials. Its value squared at $v$ is bounded by $C/h$ times
the first squared norm. Apply these assertions to each row
combination of $F$ and use the normalization.

For a test $f$ on a subinterval of $[0,4]$ let $\mathcal R f$ be the
zero-terminal Gaussian potential of this frozen operator,
without damping. For $p_0>n(2k+1)+2$ fixed in terms of $n,k$
we have
\begin{equation}\label{eq:framepotential}
\|\mathcal R f\|_\infty+\|F^\top D \mathcal R f\|_{p_0}
      +\|F^\top D^2 \mathcal R f\, F\|_{p_0}\le C\|f\|_{p_0}.
\end{equation}
The first two terms follow from \eqref{eq:gramframe} by the
Gaussian bounds of Lemma~\ref{lem:heat}. For the Hessian change
space by the constant matrix $P$. The two Jacobian factors in
the operator norm cancel, and the active frame becomes $B(v)$.
The extra constant nonnegative covariance
$P^{-1}D_0P^{-\top}$ is handled by the independent translation
argument of that lemma, with constant independent of its size.

Start at any of the indicated $(v_0,z_0)$ and run until
$v_0+2$, using the frozen driftless coefficients after first
exit from $B_R$. Before exit and hence throughout, the active
covariance differs from $c(v)$ by at most
$\delta_0=\delta_Q+\omega_0(R\|L_r\|)$, and the active drift has
size at most $r\|\zeta\|_\infty$. Let $M$ be the space-time
occupation measure and $M^0$ its frozen Gaussian counterpart
from the same point. Denote by $m^\epsilon,m^{0,\epsilon}$ the
densities of their spatial mollifications with the same kernel.
Test the difference of the mollified forward equations with
$\mathcal R f$. Bounding the error fluxes by the corresponding
coefficient bounds times $m^\epsilon$, we obtain from \eqref{eq:framepotential}
\[
\|m^\epsilon-m^{0,\epsilon}\|_{p_0'}
\le C(\delta_0+r\|\zeta\|_\infty)\|m^\epsilon\|_{p_0'},
            \qquad p_0'=p_0/(p_0-1).
\]
For smooth compact $f$ the Gaussian potential has bounded
spatial derivatives and is absolutely continuous in time.
The testing follows by time approximation and spatial cutoffs,
then by duality. Both mollified densities are in $L^{p_0'}([v_0,v_0+2]\times\R^n;\R)$.
The density $m^0$ of $M^0$ satisfies $\|m^0\|_{p_0'}\le C$ by
the first bound in \eqref{eq:framepotential}. Absorption and
weak compactness as $\epsilon\downarrow0$ show that $M$ has
a density $m$ with
\[
     \|m-m^0\|_{p_0'}\le C(\delta_0+r\|\zeta\|_\infty).
\]

The frozen density has a uniform positive lower bound throughout
$[5/4,7/4]\times B_1$ by \eqref{eq:gramframe} and the upper
matrix bound. Thus each Borel subset of half that cylinder's
volume has frozen expected occupation at least $c_2>0$.
Choose $R$ so large that twice the exit probability before
$v_0+2$ is less than $c_2/4$ by the maximal inequality. This
uses just the normalized coefficient bounds. Choose $\delta_Q^*$
smaller, and then $r_0$ small using $\|L_r\|\le C_T r$,
so the occupation error on this cylinder is at most $c_2/4$.
This leaves a positive lower bound before exit. In original
time the bound is $c_2r^2/2$. The counting, stopping and
overshoot argument of Lemma~\ref{lem:openosc} now applies.
In the transformed coordinates the mean additional waiting
time is at most $1/(N\alpha_-r^2)$ and the coefficient bounds hold
up to time four. This gives \eqref{eq:fosc}.
\end{proof}

\step{Identification of the minimizing coefficients}
The radii in all state directions of $L_r B_1$ are at least
$c_T r^{2k+1}$, by the expansion of $B(t_0+r^2v)$ and positivity
of the unit Gram matrix. Iterating \eqref{eq:fosc} a fixed
number of times, then taking the upper limit as in
\eqref{eq:diamlocal}, gives asymptotic equicontinuity and vanishing
diameter in the ordinary topology, uniformly in $\eta$.
At $T$ use \eqref{eq:unroll}. The proof of
Theorem~\ref{thm:open} now gives the stated subsequences and
continuous existence.

For uniqueness, let $\mathbf V_i$, $i=1,2$, be two continuous equilibria
in these units. Put $V_i(s,x)=\Theta_i(s,s,x)$ and
$q_i(s,x)=(\Theta_i)_\tau(s,s,x)$. By Lemma~\ref{lem:diagonal},
$V_i=B_{q_i}$. Apply Lemmas~\ref{lem:res} and~\ref{lem:kry}
to the scalar Bellman equation with running cost
$f_L^0(s,x,u)-q_i(s,x)$. Subtracting the terminal extension
$H_0$ gives a uniform $\mathbb W_p^\eta$ bound for $V_i$.
By It\^o's formula and \eqref{eq:conditional}, the expected
integral of the nonnegative Hamiltonian gap under each realizing
law is zero. Thus, almost everywhere in occupation, the triple
$(\zeta,C,f_L^0)(s,x,u)$ equals the minimizing triple
$D_i=(\zeta_i,C_i,f_i)$ at $(\D V_i,\D^2 V_i)$.
By \eqref{eq:kry}, the choice of Borel versions of $\D^2 V_i$
on a null set does not affect this assertion. Put
\[
\LL_i=\tfrac\eta2\Delta+\zeta_i\cdot\D+\tfrac12 C_i:\D^2.
\]
Then $(V_i)_s+\LL_i V_i+f_i=q_i$ a.e. Here and below,
$\partial_s+\tfrac\eta2\Delta$ acts as a single distributional
operator as in \eqref{eq:norm}.

For fixed $\tau\in[0,T]$, Lemmas~\ref{lem:res} and~\ref{lem:kry}
and \eqref{eq:actual} identify $\Theta_i(\tau,\cdot,\cdot)$
with the solution of
\[
\left\{\begin{aligned}
&(\partial_s+\LL_i)\Theta_i(\tau,s,x)+\lambda_L(\tau,s)f_i(s,x)=0,\\
&\Theta_i(\tau,T,x)=H_0(x).
\end{aligned}\right.
\]
The operator $\LL_i$ and $f_i$ are independent of $\tau$.
The difference quotients of $\lambda_L$ in $\tau$ converge
uniformly in $s$, with one-sided quotients at the endpoints.
By \eqref{eq:damp}, those of $\Theta_i$ converge in $\mathbb W_p^\eta$
to $Z_i^\tau(s,x)=(\Theta_i)_\tau(\tau,s,x)$, uniformly bounded
in that space for $\tau\in[0,T]$. Thus
\[
\left\{\begin{aligned}
&(\partial_s+\LL_i)Z_i^\tau(s,x)
            +\partial_\tau\lambda_L(\tau,s)f_i(s,x)=0,\\
&Z_i^\tau(T,x)=0 .
\end{aligned}\right.
\]
In particular $q_i(s,x)=Z_i^s(s,x)$. The zero terminal condition
follows from $\lambda_L(\tau,T)=1$.

Suppose the fields agree at a cut $S\in(0,T]$, so $Z_1^\tau(S,\cdot)=Z_2^\tau(S,\cdot)$ for all $\tau$.
On $J=[S-\delta,S]$, $0<\delta\le\min(1,S)$,
the difference estimate in \eqref{eq:damp}, with large fixed
damping, and the triple hypothesis give
\[
|D_1-D_2|_{p,\uc;J}
   \le C\|V_1-V_2\|_{\mathbb W_p^\eta(J)}
   \le C|q_1-q_2|_{p,\uc;J}
   \le C\delta^{1/p}\|q_1-q_2\|_{\infty;J}.
\]
The equation for $Z_1^\tau-Z_2^\tau$ with the first operator
has zero terminal data and source bounded by
$C|D_1-D_2|(1+|\D Z_2^\tau|+|\D^2 Z_2^\tau|)$.
By H\"older's inequality and \eqref{eq:damp} with $p/2$,
\[
\|q_1-q_2\|_{\infty;J}
\le \sup_{\tau\in[0,T]}\|Z_1^\tau-Z_2^\tau\|_{\infty;J}
\le C\delta^{1/p}\|q_1-q_2\|_{\infty;J}.
\]
All constants are independent of $S,\delta$. Take $\delta$ small, identify
the sources and triples, then the profiles by the linear equations.
Iteration from $T$ and the compactness already proved give
uniqueness among all graphs. The triple is fixed in occupation
by the gap argument.

To return to \eqref{eq:product}, write
\[
\Theta_{\rm orig}(\tau,s,x)=L(\tau)\widehat\Theta(\tau,s,x),\qquad
V_{\rm orig}=L\widehat V,\qquad q_{\rm orig}=Lq_{\widehat{\mathbf V}}+L'\widehat V .
\]
The last identity follows by differentiating in $\tau$ before
setting $\tau=s$. The original Hamiltonian at $V_{\rm orig}$ is $L(s)$
times the normalized one at $\widehat V$, so their minimizers coincide.
The term $L'\widehat V$ in $(V_{\rm orig})_s$ is precisely the extra
term in $q_{\rm orig}$. Since $L$ is positive and $L\in C^1([0,T];\R)$, the
regularity assertions are preserved, and \eqref{eq:units}
transfers the graph conclusion.
\stopprf

\subsection{Weighted occupation estimates and changes of rank}\label{sec:weight}
We need a one-sided comparison. In this subsection the
competing semimartingale may have singular space-time occupation.
Only the reference covariance has local H\"older bounds in its
positive region. Neither law is stopped at the boundary.

\step{A truncated heat potential}
For $0<\kappa\le K$ and $\kappa I_n\le C\le K I_n$ write
\[
p_C(a,z)=\frac{\exp(-z^\top C^{-1}z/(2a))}
              {(2\pi a)^{n/2}\sqrt{\det C}}\quad(a>0),
         \qquad p_C(a,z)=0\quad(a\le0).
\]
Let $C(w,z)$ be a measurable matrix in this range on the unit strip $[0,1]\times\R^n$.
For a finite signed measure $m$ on the strip, extended by zero, define componentwise
\begin{equation}\label{eq:T}
T_\epsilon m(w,z)=
  \int_{(-\infty,w-\epsilon)\times\R^n}
      D^2_y p_{C(w,z)}(w-v,z-y)\,dm(v,y).
\end{equation}
The derivatives act on the input variable with the matrix fixed.
Use $\varpi_j(z)=(1+|z|^2)^{j/2}$, $j\ge0$.

\begin{lemma}\label{lem:CZ}
For $1<p\le2$, $0<\epsilon<1$, on the unit strip,
\begin{equation}\label{eq:CZ}
\sup_{a>0}a\,|\{|T_\epsilon m|>a\}|\le C\|m\|_{\TV},
\qquad
\|\varpi_jT_\epsilon f\|_p\le C_{p,j}\|\varpi_j f\|_p .
\end{equation}
The constants are uniform over the output matrices and the truncation.
\end{lemma}

\begin{proof}
For the unweighted estimates we use \eqref{eq:T} with inputs on
$\R\times\R^n$ and outputs on the strip.
For constant matrix $C$ the spatial Fourier multiplier of the
integrand at lag $a$ is
$-\xi_i\xi_k\exp(-a\,\xi^\top C\xi/2)$. Its absolute value is
integrable in $a>\epsilon$ uniformly in $\xi,C$. The same is
true for each fixed number $j$ of parameter derivatives in $C$,
by the additional bound $C_j(a|\xi|^2)^j$ times a Gaussian in
$a|\xi|^2$. Plancherel's theorem in space and convolution in time give
uniform $L^2$ estimates for the constant-parameter operators and
all these derivatives. Apply the Sobolev embedding theorem in the
$n(n+1)/2$ parameters on a slightly larger relatively compact
open set of positive definite matrices, and integrate in the
output variables. This controls the $L^2$ norm of the pointwise
supremum over $\kappa I_n\le C\le K I_n$. Thus $T_\epsilon$ is uniformly bounded
from $L^2(\R\times\R^n;\R)$ to $L^2([0,1]\times\R^n;\R)$.

For the kernel $K_\epsilon(Z,X)$ in \eqref{eq:T} write
$X=(v,y)$, $Z=(w,z)$ and $|X|_p=\max(\sqrt{|v|},|y|)$
in this paragraph only. For $X,X_0\in\R\times\R^n$ with $|X-X_0|_p\le a$ we have
\begin{equation}\label{eq:cancel}
\int_{\substack{Z\in[0,1]\times\R^n\\|Z-X_0|_p>8a}}|K_\epsilon(Z,X)-K_\epsilon(Z,X_0)|
                                            \,dZ\le C .
\end{equation}
In a shell of radius $R\ge8a$, where both cutoffs agree, the
difference is bounded by
$C(a/R)R^{-n-2}$. This follows by scaling to the unit shell and
using Gaussian derivative bounds at the \emph{same} matrix
$C(w,z)$ in both terms. Where the cutoffs disagree the time
width is at most $a^2$, the spatial volume at most $CR^{n}$, and
the kernel at most $CR^{-n-2}$. Summation over the shells $R=2^j a$, $j\ge3$,
proves \eqref{eq:cancel}.

Apply the dyadic Calder\'on--Zygmund decomposition on $\R\times\R^n$
at height $\lambda$ with spatial side $2^{-k}$ and time length $4^{-k}$, $k\in\mathbb Z$.
The maximal bad rectangles have total volume at most
$\|f\|_1/\lambda$ and mean of $|f|$ at most $2^{n+2}\lambda$.
Replacing $f$ by its mean there gives a good part of squared
$L^2$ norm at most $C\lambda\|f\|_1$. Outside fixed enlargements
the image of the remaining mean-zero terms has integral of
its absolute value at most $C\|f\|_1$ by \eqref{eq:cancel}.
Chebyshev's inequality gives the weak bound.
Let $f_\delta=\rho_\delta*m$ with a standard mollifier $\rho_\delta$ on
$\R\times\R^n$. Then $\|f_\delta\|_1\le\|m\|_{\TV}$. For fixed $\epsilon$,
the kernel in \eqref{eq:T} is bounded by $C\epsilon^{-1-n/2}$ and continuous
in $(v,y)$ off the plane $v=w-\epsilon$, which is $|m|$-null for
almost every $w$. Thus $T_\epsilon f_\delta\to T_\epsilon m$ a.e.\ by
dominated convergence. Fatou's lemma gives the weak bound for $m$.
Interpolation gives the unweighted $L^p$ estimate.

For inputs supported on the strip it suffices to consider $\epsilon<w-v\le1$.
Conjugation by $\varpi_j$ changes the kernel by
the factor $\varpi_j(z)/\varpi_j(y)-1$, bounded in absolute value by
$C_j|z-y|(1+|z-y|)^j$. The second derivative has the bound
$C(w-v)^{-1}p_{b I_{n}}(w-v,z-y)$ for a fixed large $b$.
The additional factor supplies a power $(w-v)^{1/2}$ after
Gaussian integration, so both row and column absolute integrals
of the difference are bounded. This proves \eqref{eq:CZ}.
\end{proof}

We use the following truncation estimate on a measurable set $E$
with Lebesgue measure $dZ$, here $E=[0,1]\times\R^n$.
If $n_0\ge0$ satisfies
$\int_E(n_0^{1+\eta}+n_0^{1-\eta})\,dZ\le C$ for some $0<\eta<1$,
and $A_g=\sup_{\ell>0}\ell|\{Z\in E:|g(Z)|>\ell\}|$, then
\begin{equation}\label{eq:neg}
         \int_E\min(n_0,|g|)\,dZ\le C' A_g^{2/3}.
\end{equation}
On $E_j=\{Z\in E:2^j<n_0(Z)\le2^{j+1}\}$, $j\in\mathbb Z$, use
$2^{(j+1)/3}|g|^{2/3}$ as an upper bound. Integrating the
distribution function gives
$\int_{E_j}|g|^{2/3}\,dZ\le C A_g^{2/3}|E_j|^{1/3}$.
Now $2^j|E_j|\le C2^{-\eta|j|}$ by the two power bounds,
so the sum over $j\in\mathbb Z$ is finite.

\begin{lemma}\label{lem:wtv}
Let $0\le \omega\le1$ in $C_b^2(\R^{n};\R)$, $\ell_\omega=\sqrt {\omega}$, $O=\{\omega>0\}$.
Suppose the bounded Borel coefficients $b_*,Q_*$ satisfy
\begin{equation}\label{eq:weightcoeff}
\begin{gathered}
|b_*|\le K \ell_\omega,\qquad
   \kappa \omega I_{n}\le Q_*\le K \omega I_{n},\\
\sup_{x\in O}
[\,Q_*(\,\cdot\,,x+\ell_\omega(x)\,\cdot\,)/\omega(x)\,]_{\alpha;B_c}\le K .
\end{gathered}
\end{equation}
Here $\kappa,c>0$, $0<\alpha<1$ and the seminorm uses
$|s-v|^{\alpha/2}+|y-z|^\alpha$ on $[0,T]\times B_c(0)$.
Write $\LL_*\varphi=b_*\cdot D_x\varphi+\tfrac12 Q_*:D_x^2\varphi$.
Let $Y$ be
any continuous process with drift and covariance $b_*,Q_*$
in the sense of the martingale problem, and let $X$ be a continuous
semimartingale with bounded progressively measurable drift
$\beta(s)$ and covariance $A(s)\ge0$ from the same $(t,x)$. For $r=t+h\le T$ put
\[
S_h^2=\E\int_t^r
   \bigl[|\beta(s)-b_*(s,X(s))|^2+|A(s)-Q_*(s,X(s))|^2\bigr]\,ds .
\]
With $M(ds,dy)=ds\,\law(X(s))(dy)$ and
$N(ds,dy)=ds\,\law(Y(s))(dy)$,
\begin{equation}\label{eq:wtv}
\int_{[t,r]\times\R^{n}} \omega(y)\,d|M-N|(s,y)\le C\sqrt h\, S_h,\qquad
\sup_{t\le s\le r}\E \omega(X(s))^2\le C[\omega(x)^2+S_h^2].
\end{equation}
The constant is uniform in the initial pair, including $\omega(x)=0$,
and independent of the bound on the competing characteristics.
\end{lemma}

\begin{proof}
Nonnegativity and Taylor's formula give $|D\omega|\le C\sqrt {\omega}$,
so $\ell_\omega=\sqrt {\omega}$ is Lipschitz, as is also seen by first adding
a positive constant to $\omega$. Hence
\[
|\LL_*\omega|\le C\omega,\quad |\LL_*\omega^2|\le C\omega^2,\quad
   |D(\omega^2)|+|D^2(\omega^2)|\le C\omega .
\]
It\^o's formula, Young's inequality and Gronwall's inequality
give the second bound of \eqref{eq:wtv}.

Assume $h>0$. Use the time $v=(s-t)/h$ and denote by $\mu,\nu$
the resulting unit-mass occupations of $X,Y$ in the original
spatial coordinates. Write $\Delta=\mu-\nu$. In this proof $\widehat B,\widehat A$ stand
for the conditional means given $(s,X(s))$ of
$\beta(s)-b_*(s,X(s))$ and $(A(s)-Q_*(s,X(s)))/2$ respectively,
in original units. Thus
\[
\begin{aligned}
E_0&=\int_{[0,1]\times\R^n}(|\widehat B|^2+|\widehat A|^2)\,d\mu\le S_h^2/h,\\
D_{\kappa_{\rm d}}&=\int_{[0,1]\times\R^n} e^{-\kappa_{\rm d} v}\omega\,d|\Delta|,
   \qquad \kappa_{\rm d}\ge1 .
\end{aligned}
\]
The two weighted measures need not have the same mass. Testing
$\omega$ under both laws up to each $v$ and integrating the difference
in $v$, we get
\begin{equation}\label{eq:signed-w}
\left|\int_{[0,1]\times\R^n} e^{-\kappa_{\rm d} v}\omega\,d\Delta\right|
 \le C\kappa_{\rm d}^{-1}D_{\kappa_{\rm d}}+C\sqrt{E_0}.
\end{equation}
Indeed the reference term is bounded by $Ch\int_{[0,v]\times\R^n} \omega
\,d|\Delta|$ and the error by $Ch\sqrt{E_0}$ before integration.
Here and below constants may depend on $T$.

\smallskip\no\emph{Step 1. A cover with a uniform number of overlaps.}
For a sufficiently small fixed $a>0$, cover $O$ by a countable family
of balls $B_i=B(x_i,a\ell_i\sqrt h)$, $i\in\mathcal I\subseteq\{1,2,\ldots\}$, where
$\ell_i=\ell_\omega(x_i)>0$, such that the balls $2B_i$ have bounded
overlap. In fact, choose a maximal
disjoint family with one fifth these radii. Whenever two doubled
balls intersect, the ratio of the two values of $\ell_\omega$ is between
$1/2$ and 2 by the Lipschitz bound. Maximality gives the cover,
and volume comparison gives the overlap bound. On each $2B_i$
one has $\ell_i/2\le \ell_\omega\le2\ell_i$. Take $2a\sqrt T<c$.

Use $y=(x'-x_i)/(\ell_i\sqrt h)$ on ball $i$, and let $\chi$ be
smooth, between zero and one, supported in $B_{2a}$ and equal
to one on $B_a$. Write $\mu_i,\nu_i,\Delta_i$ for the images
of the original time-normalized measures in these coordinates.
Put
\begin{equation}\label{eq:patch-masses}
\begin{aligned}
L_i&=\mathbf1_{\{x\in 2B_i\}}+\nu([0,1]\times 2B_i),\qquad
E_i =\int_{[0,1]\times 2B_i}(|\widehat B|^2+|\widehat A|^2)\,d\mu,\qquad
e_i=(\mu-\mu\wedge\nu)([0,1]\times 2B_i).
\end{aligned}
\end{equation}
The notation $2B_i$ here is in the original space. In particular
\begin{equation}\label{eq:sum-patch}
  \sum_{i\in\mathcal I} L_i\le C,\qquad \sum_{i\in\mathcal I} E_i\le C E_0,\qquad
                    \sum_{i\in\mathcal I} \ell_i^2 e_i\le C D_0 .
\end{equation}
Here $D_0=\int_{[0,1]\times\R^n} \omega\,d|\Delta|$.

\smallskip\no\emph{Step 2. The mass factor in the local density estimate.}
On $B_{2a}$ the transformed reference has coefficients
\[
b_i(v,y)=\sqrt h\, b_*(t+hv,x_i+\ell_i\sqrt h\,y)/\ell_i,\qquad
C_i(v,y)= Q_*(t+hv,x_i+\ell_i\sqrt h\,y)/\ell_i^2 .
\]
Here $b_i$ is uniformly bounded and $C_i$ uniformly
elliptic, bounded and parabolically H\"older with common constants.
Extend them by composition with spatial projection onto the
closed ball. At output $(v',z)$ put
$P=p_{C_i(v',z)}(v'-v,z-y)$ and
\[
K_i(v,y;v',z)=(\partial_v+b_i\cdot D_y+
                             C_i:D_y^2/2)(\chi(y)P).
\]
Subtract the operator frozen at $(v',z)$ on the kernel.
The H\"older bound on $C_i$ and Gaussian estimates for the
cutoff and drift terms give
\[
|K_i|\le C\mathbf1_{B_{2a}}(y)
          (v'-v)^{-1+\alpha/2}p_{b I_{n}}(v'-v,z-y).
\]
Let $n_{i,\epsilon}$ denote the density obtained from the
marginal of $Y$ in these coordinates at $v'-\epsilon$ by
multiplication by $\chi$ and the output kernel at lag $\epsilon$,
with output zero for $v'\le\epsilon$. Define $m_{i,\epsilon}$
similarly for $X$. They converge narrowly to $\chi\nu_i$ and
$\chi\mu_i$. Indeed, replacing $C_i(v',z)$ by $C_i(v',y)$ in
the lag-$\epsilon$ kernel costs at most $C\epsilon^{\alpha/2}$
in output spatial $L^1(\R^n;\R)$, by differentiating the Gaussian with
respect to its matrix. The latter kernel has unit integral
and concentrates at $y$. The omitted time strip has vanishing
length.
It\^o's formula gives, with $y_i=(x-x_i)/(\ell_i\sqrt h)$,
\begin{equation}\label{eq:patch-N}
n_{i,\epsilon}(v',z)=\mathbf1_{\{v'>\epsilon\}}\chi(y_i)
p_{C_i(v',z)}(v',z-y_i)+
         \int_{\substack{(v,y)\in[0,1]\times\R^n\\v<v'-\epsilon}}K_i(v,y;v',z)\,d\nu_i(v,y).
\end{equation}
The use of a cutoff inside It\^o's formula counts all entries
into a ball.

For $1<p<(n+2)/(n+2-\alpha)$ the kernel on the right is
uniformly in $L^p(dv'\,dz;\R)$ for fixed input. This follows
by integrating
$\ell^{-p(1-\alpha/2)-n(p-1)/2}$ for $0<\ell<1$. The initial kernel
has the same property. Hence
\[
\|n_{i,\epsilon}\|_p\le C_p L_i,\qquad
n_{i,\epsilon}(v',z)\le C L_i\exp(-c_1|z|^2)
                                  \quad (|z|>2a+1).
\]
The second inequality follows directly from the spatial support
of the inputs to \eqref{eq:patch-N}. For $L_i>0$ the integrals
of powers $1\pm\eta$ of $n_{i,\epsilon}/L_i$ over $[0,1]\times\R^n$ are uniformly
bounded for sufficiently small $\eta>0$. The same estimates hold
for the density of $\chi\nu_i$ by passage to the limit.
The mass factor $L_i$ will make the sum over $i\in\mathcal I$ finite.

\smallskip\no\emph{Step 3. Summing the negative parts.}
Multiply the difference of the two local identities by $\ell_i^2$.
The reference term is
$\ell_i^2\int_{\substack{(v,y)\in[0,1]\times\R^n\\v<v'-\epsilon}}K_i\,d\Delta_i$.
The other term is the integral against $\mu_i$ over the same
times of
\[
   \ell_i\sqrt h\, \widehat B\cdot D_y(\chi P)+\widehat A:D_y^2(\chi P).
\]
Here $\widehat B,\widehat A$ are evaluated at the original time and state. This
formula explains the weight $\ell_i^2$. It cancels the singular
factor of the second derivative. All terms except
$\chi \widehat A:D_y^2P$ have $L^1$ norm bounded by
$C\sqrt{E_i\,\mu([0,1]\times 2B_i)}$, by integration of the
first derivative kernel. The sum of these norms over $i\in\mathcal I$ is at most
$C\sqrt{E_0}$.

Split $\chi\mu_i$ into $\chi(\mu_i\wedge\nu_i)$ and the excess.
The first part has a density dominated by that of $\chi\nu_i$.
If $m_0$ is this common density, then by factoring
$\widehat A m_0=(\widehat A\sqrt{m_0})\sqrt{m_0}$ we get
$\|\varpi_j \widehat A m_0\|_p\le C_{p,j}\sqrt{E_i L_i}$
for $1<p<2$ close enough to one that $p/(2-p)<1+\eta$.
Indeed $m_0$ is supported in $B_{2a}$ and inherits the local
density bound. Choose $j$ with $\varpi_j^{-1}\in L^{p/(p-1)}(\R^n;\R)$.
Lemma~\ref{lem:CZ} and H\"older's inequality now bound the
output $L^1$ norm of this term by $C\sqrt{E_i L_i}$.
The excess input has norm at most $\sqrt{E_i e_i}$.
Since the full negative part is bounded by $\ell_i^2 n_{i,\epsilon}$,
the absolute value of this last output may be truncated at
that level using $(f+g)^-\le|f|+|g|$. Divide by $\ell_i^2 L_i$
and apply \eqref{eq:neg} and Lemma~\ref{lem:CZ}. The bound is
$C(\ell_i^2 L_i E_i e_i)^{1/3}$.
If $L_i=0$ the negative part is zero. Summing these bounds over $i\in\mathcal I$
by H\"older's inequality and \eqref{eq:sum-patch} gives
$C\sqrt{E_0}+C(E_0 D_0)^{1/3}$.

Finally, with the time factor $e^{-\kappa_{\rm d} v'}$, the sum of the
reference terms over $i\in\mathcal I$ is bounded by $C\kappa_{\rm d}^{-\alpha/2}D_{\kappa_{\rm d}}$
by the estimate for $K_i$ and bounded overlap. Lower
semicontinuity of the negative mass, first on finite subfamilies,
and $\sum_{i\in\mathcal I} \ell_i^2\chi((x'-x_i)/(\ell_i\sqrt h))\ge c_2 \omega(x')$
now give
\[
\int_{[0,1]\times\R^n} e^{-\kappa_{\rm d} v}\omega\,d\Delta^-
\le C\kappa_{\rm d}^{-\alpha/2}D_{\kappa_{\rm d}}+C\sqrt{E_0}+C(E_0D_0)^{1/3}.
\]
Twice the left side plus the signed mass in \eqref{eq:signed-w}
equals $D_{\kappa_{\rm d}}$. Using $D_0\le e^{\kappa_{\rm d}} D_{\kappa_{\rm d}}$, first
fix $\kappa_{\rm d}$ large and then use Young's inequality. We get
$D_0\le C\sqrt{E_0}$. Multiplying by $h$ proves \eqref{eq:wtv}.
\end{proof}

Integrating the prefix estimates against $\kappa_{\rm d}e^{-\kappa_{\rm d}h}\,dh$
over $[0,\infty)$, with the prefix held fixed for $h>T-t$, gives
\begin{equation}\label{eq:wexp}
\int_{[t,T]\times\R^n} e^{-\kappa_{\rm d}(s-t)}\omega(y)\,d|M-N|(s,y)
             \le C\kappa_{\rm d}^{-1/2} S_{T-t}\qquad (\kappa_{\rm d}\ge1).
\end{equation}

We now apply \eqref{eq:wexp} to compare an arbitrary approximation
with a trial field $\mathbf V$. Write $R^{u}[\mathbf V]=\mathbf V_s+\LL^{u}\mathbf V+F(s,x,u)$.

\begin{lemma}\label{lem:apriori}
Take $\mathbf V\in C_b^{1,2}([0,T]\times\R^{n};\X)$ with $\mathbf V(T)=h$, a Borel
minimizer $u_*$ of $R^{u}[\mathbf V](s,x)(s)$ over $u\in U$, and set
\[
\begin{gathered}
b_*=b(s,x,u_*),\qquad Q_*=Q(s,x,u_*),\\
\Delta R^{u}[\mathbf V]=R^{u}[\mathbf V]-R^{u_*}[\mathbf V],\qquad
g_{u}(s,x)=\Delta R^{u}[\mathbf V](s,x)(s).
\end{gathered}
\]
Assume \eqref{eq:weightcoeff} for $b_*,Q_*$ and a weight as in
Lemma~\ref{lem:wtv}. Assume continuous actions $u_i(s,x)$ exist
with $\sup_{(s,x)\in[0,T]\times\R^n}g_{u_i(s,x)}(s,x)\to0$. Suppose a continuous action
pseudometric $\mathbf d_x$ satisfies, for every $u$,
\begin{equation}\label{eq:wgrowth}
\begin{gathered}
\mathbf d_x(u,u_*)^2+|b(s,x,u)-b_*|^2+|Q(s,x,u)-Q_*|^2\le K g_{u},\quad
      \|\Delta R^{u}[\mathbf V]\|_\X\le K(g_{u}+\omega\sqrt{g_{u}}).
\end{gathered}
\end{equation}
For the perturbation \eqref{eq:wdist} let
$\delta_{\rm eff}=\delta+\|R^{u_*}[\mathbf V]\|_{\infty,\X}$. Then
\eqref{eq:weighted-result} holds with $\delta_{\rm eff}$ in place of
$\delta$, and $\int_{[t,T]\times\R^n\times U}g_{u}(s,y)\,d\widetilde\gamma\le C\delta_{\rm eff}$.
The constants depend only on the indicated bounds for the
reference coefficients and trial field and on the fixed horizon.
\end{lemma}

\begin{proof}
For $\delta_{\rm eff}\ge1$ boundedness suffices. Let $\widetilde w_N$ be any
$(N,\epsilon_N)$ approximation for the perturbed problem in \eqref{eq:wdist}, with $\epsilon_N\to0$, and put
\[
D_N(s,y)=\|\widetilde w_N(s,y)-\mathbf V(s,y)\|_\X,\qquad
q_N=q_{\widetilde w_N},\qquad q_{\mathbf V}(s,y)=\Theta_\tau(s,s,y).
\]
Let $\widetilde{\Rs}_{N,\epsilon_N}$ be given by \eqref{eq:setsN} with the perturbed data.
Denote by $\mathscr R_N(t,x)$ the set of all pairs $(p,\gamma_N)$ such that
$p\in\widetilde{\Rs}_{N,\epsilon_N}[\widetilde w_N](t,x)$ and $\gamma_N$ is the occupation
measure of a concatenation in the perturbed problem with first plan
realizing $p$ and continuation field $\widetilde w_N$. By \eqref{eq:coS} and
Lemma~\ref{lem:unroll}, one may take $p=\widetilde w_N(t,x)$.
For each such pair let $M$ denote the corresponding state occupation.
With $g_u$ as in the reference problem, put
\[
S^2=S^2(t,x;\gamma_N)=\int_{[t,T]\times\R^n\times U}g_u(s,y)\,d\gamma_N .
\]
Let $M^0$ be the state occupation in the perturbed problem under
$u_{i(N)}$, chosen so that
\[
\sup_{(s,x)\in[0,T]\times\R^n} g_{u_{i(N)}(s,x)}(s,x)=o(1).
\]
The latter coefficients
are continuous. A reference law for $b_*,Q_*$ exists too, since
by \eqref{eq:wgrowth} these are uniform limits of continuous
coefficients. In Lemma~\ref{lem:wtv} the two discrepancies from
this law are at most $C(S+\delta)$ and $C\delta+o(1)$ by Jensen's inequality.
Integrating the second bound in \eqref{eq:wtv} in time and applying
\eqref{eq:wexp} to both comparisons, we obtain
\begin{equation}\label{eq:occweighted}
\begin{aligned}
\int_{[t,T]\times\R^n}\omega(y)^2\,dM(s,y)&\le C[\omega(x)^2+S^2+\delta^2],\\
\int_{[t,T]\times\R^n}e^{-\beta(s-t)}\omega(y)\,d|M-M^0|(s,y)
           &\le C\beta^{-1/2}[S+\delta+o(1)],\qquad\beta\ge1 .
\end{aligned}
\end{equation}
By \eqref{eq:unroll} and It\^o's formula applied to $\mathbf V$,
\[
  \|p-\mathbf V(t,x)\|_\X\le C\delta_{\rm eff}+
                   C\int_{[t,T]\times\R^n\times U}\bigl[g_u(s,y)+\omega(y)\sqrt{g_u(s,y)}\bigr]\,d\gamma_N .
\]
Here the errors in the data cost $C\delta$ by boundedness of
the spatial derivatives. Thus \eqref{eq:occweighted} gives
\begin{equation}\label{eq:wpre1}
 \|p-\mathbf V(t,x)\|_\X\le C\bigl[\delta_{\rm eff}+S^2+\omega(x)S\bigr].
\end{equation}

For the diagonal value $V(s,x)=\Theta(s,s,x)$ one has the identity
\[
V_s+\LL^{u} V+f^0(s,x,u)-q_{\mathbf V}=R^{u_*}[\mathbf V](s,x)(s)+g_{u} .
\]
It\^o's formula along both laws and \eqref{eq:preopt} at
$q_N$ give, locally uniformly in the initial pair,
\begin{equation}\label{eq:wpre2}
S^2\le C\delta_{\rm eff}+\int_{[t,T]\times\R^n}D_N(s,y)\,d|M-M^0|(s,y)+o(1).
\end{equation}

Fix $\beta\ge2$ and define
\[
A_\beta=\sup_{(t,x)\in[0,T]\times\R^n}
\limsup_{\substack{N\to\infty\\(v,z)\to(t,x)}}
\sup_{(p,\gamma_N)\in\mathscr R_N(v,z)}e^{-\beta(T-v)}S^2(v,z;\gamma_N),\qquad
B(t)=e^{\beta(T-t)/2}\sqrt{A_\beta}.
\]
By \eqref{eq:wpre1} applied to $\widetilde w_N$, locally uniformly,
\[
   D_N(s,y)\le C\bigl[\delta_{\rm eff}+B(s)^2+\omega(y)B(s)\bigr]+o(1).
\]
As in \eqref{eq:activeS}, insert this bound in \eqref{eq:wpre2},
use \eqref{eq:moment} for the tails, the time marginals for
the first two terms and \eqref{eq:occweighted} at $\beta/2$
for the last. Multiply by $e^{-\beta(T-t)}$ and pass to the
upper limits, then the supremum over $(t,x)\in[0,T]\times\R^n$. We obtain
\[
A_\beta\le C\delta_{\rm eff}+C\beta^{-1} A_\beta+
        C\beta^{-1/2}\sqrt{A_\beta}(\sqrt{A_\beta}+\delta).
\]
Choosing $\beta$ large and fixed gives $A_\beta\le C\delta_{\rm eff}$.
Use \eqref{eq:wpre1} once more for every approximate profile. The gap integral
passes to the limit since $g_{u}$ is a continuous function minus
its minimum over $u\in U$. The occupation bound for $\mathbf d_x$
follows by \eqref{eq:wgrowth}. In fact $\mathbf d_x(u,u_i)$ converges
uniformly to $\mathbf d_x(u,u_*)$ by the triangle inequality. This
also proves the estimates for realizing laws of a continuous
equilibrium using the exact equality in \eqref{eq:conditional}
in place of \eqref{eq:preopt}.
\end{proof}

\step{Construction in both matrix models}
Let $c$ range over a fixed compact convex Euclidean set, let $\xi(c)$
and $C(c)$ be bounded affine maps with
$\kappa I_n\le C(c)\le K I_n$ for some $0<\kappa\le K$, and let $f_*(s,x,c)$
be smooth and uniformly strongly convex in $c$. Use
\begin{equation}\label{eq:activeconstruction}
\begin{aligned}
& \omega_{\delta_0}=\omega+\delta_0,\qquad
b(s,x,c)=\omega_{\delta_0}\xi(c),\qquad Q(s,x,c)=\omega_{\delta_0}C(c),\\
& f^0(s,x,c)=\omega_{\delta_0}(x)^2 f_*(s,x,c),\qquad
H_0(x)=\omega_{\delta_0}(x)^2 H_*(x).
\end{aligned}
\end{equation}
Here $0<\delta_0\le1/8$ is an auxiliary parameter. The data
satisfy \hypref{H1} for each fixed $\delta_0$, with
$\ell=\sqrt{\omega_{\delta_0}}$ and $\bar b(s,x,c)=\sqrt{\omega_{\delta_0}}\,\xi(c)$.
Indeed the minimizer is Lipschitz on bounded jets by
the two variational inequalities and strong convexity, with
constant allowed to depend on $\delta_0$. Theorem~\ref{thm:slice}
therefore gives a classical field $\mathbf V_{\delta_0}$ with diagonal
$V_{\delta_0}$, source $q_{\delta_0}=q_{\mathbf V_{\delta_0}}$ and
minimizer $c_{\delta_0}$. The next estimates are independent of
$\delta_0$.

\step{Uniform size and spatial regularity}
For every law in \eqref{eq:activeconstruction},
$\sup_{t\le s\le T}\E_{t,x}\omega_{\delta_0}(X(s))^2\le C \omega_{\delta_0}(x)^2$ by It\^o's formula,
since $|D_x\omega_{\delta_0}|\le C\sqrt{\omega_{\delta_0}}$ and $|\LL^c \omega_{\delta_0}^2|\le C \omega_{\delta_0}^2$.
Consequently
\begin{equation}\label{eq:Wvalue}
\|\mathbf V_{\delta_0}(t,x)\|_\X+
\sup_{\substack{\tau,\tau'\in[0,T]\\\tau\ne\tau'}}\frac{|(\Theta_{\delta_0})_\tau(\tau,t,x)
                      -(\Theta_{\delta_0})_\tau(\tau',t,x)|}
                          {|\tau-\tau'|}\le C \omega_{\delta_0}(x)^2 .
\end{equation}
At any center $x$ set $\ell_{\delta_0}=\sqrt{\omega_{\delta_0}(x)}$, $y=x+\ell_{\delta_0}z$ and
$\widehat \omega(z)=\omega_{\delta_0}(y)/\omega_{\delta_0}(x)$. On a ball of fixed sufficiently
small radius, $1/2\le\widehat \omega\le2$. The first derivative is
bounded by the square root estimate and the higher ones by the
smoothness of $\omega$ and the factors $\ell_{\delta_0}^{j-2}$ for orders $j\ge2$.
Divide the field by $\omega_{\delta_0}(x)^2$, writing
$\widehat{\mathbf V}(s,z)=\mathbf V_{\delta_0}(s,x+\ell_{\delta_0}z)/\omega_{\delta_0}(x)^2$ and similarly for $V_{\delta_0},q_{\delta_0}$.
The drift and covariance in this chart are
$\ell_{\delta_0}\widehat \omega\xi(c),\widehat \omega C(c)$, and the costs become
$\widehat \omega^2 f_*,\widehat \omega^2H_*$ at $y$.

We use \eqref{eq:Wvalue} only inside the chart. For a cylinder
$D_R$ in this chart, the closed half-level set of $j(\widehat{\mathbf V})$
occupying at least half of $D'_R$ is reached with probability
bounded below by \eqref{eq:occupylower}. Stop the realizing law
there, at exit or at the time cap. The martingale in
\eqref{eq:actual} gives oscillation decay as in Lemma~\ref{lem:openosc}
with error $CR^2$. Up to the terminal date on a smaller ball
the error from the terminal value is at most $C\sqrt{T-s}$
by the local Lipschitz bound and the $O(T-s)$ exit probability.
Thus \eqref{eq:terminalrate} and its proof give uniform H\"older
bounds for $\widehat{\mathbf V},\widehat q$.

The characteristics in the chart are affine in $c$ and
$\widehat \omega^2 f_*$ is uniformly strongly convex. The minimizing
control is therefore uniformly Lipschitz on bounded sets of
derivatives. The Bellman and linear estimates used in
Lemma~\ref{lem:chartrecover} give, for fixed $a,\alpha>0$,
\begin{equation}\label{eq:Wchart}
\|\widehat V\|_{X_\alpha}+\sup_{\substack{j\in\X^*\\\|j\|\le1}}\|j(\widehat{\mathbf V})\|_{X_\alpha}
        +\|c_{\delta_0}(\cdot,x+\ell_{\delta_0}\,\cdot)\|_{Y_\alpha}\le C
             \quad\text{on } [0,T]\times B_a .
\end{equation}
The constant is independent of $\delta_0$.

\step{Removing the auxiliary variance}
On compact subsets of $\{\omega>0\}$, \eqref{eq:Wvalue} and
\eqref{eq:Wchart} give local uniform subsequential convergence
in $\X$, by compactness in the evaluation time. All derivatives
through parabolic order two converge on smaller compact subsets
by interpolation of the difference quotients using
\eqref{eq:Wchart}. The limiting field $\mathbf V$ satisfies
\eqref{eq:widejets} there. Extend it by zero at the zeros of $\omega$.
In particular
\[
\|D_x\mathbf V\|_\X\le C \omega^{3/2},\qquad
\|D_x^2\mathbf V\|_\X\le C \omega,\qquad \|\mathbf V_s\|_\X\le C \omega^2 .
\]
Since $\omega(y)\le C|y-x|^2$ at any zero $x$, these are true
continuous derivatives of the extension, by difference
quotients. The equations pass to the limit on the positive
set, and hold directly on its complement. The limiting action
is continuous on the positive set, and its physical drift
and covariance extend continuously by zero. The scaled covariance
satisfies \eqref{eq:weightcoeff} by \eqref{eq:Wchart}. Thus
we have built a classical field on the restricted set directly
from the coefficients.

\no\prf{thm:wide}
In \eqref{eq:activeconstruction} take the coordinate projections
$\xi(c),C(c)$ of $c\in\mathcal C$. The limiting control satisfies
\eqref{eq:wideopt}. From the chart estimate,
\[
|(D_xV,\tfrac12 D_x^2V)|+
\|(D_x\mathbf V,\tfrac12 D_x^2\mathbf V)\|_\X\le K_1\omega .
\]
Strong convexity gives
\[
g_c\ge\tfrac12\mu_0 \omega^2|c-c_*|^2,\qquad
   \|\Delta R^{c}[\mathbf V]\|_\X\le C\omega^2|c-c_*|,\qquad g_c\le C\omega^2 .
\]
The residual estimate follows by applying the difference of
generators to $\mathbf V$ and using the Lipschitz bound on $f_*$.
Approximate $c_*$ continuously by using $c_0\in\mathcal C$ on
$\omega\le1/i$ and the minimizer on $\omega\ge2/i$, interpolating
with a continuous cutoff in between. Thus \eqref{eq:wgrowth}
and all other hypotheses of Lemma~\ref{lem:apriori} hold
with zero reference residual. This proves the theorem for
\eqref{eq:wcmodel}.

For \eqref{eq:wcextend} compare first with $\omega{}c_{u}$ and then
with $\omega{}c_*$. Writing $e=u-\omega{}c_{u}$ gives
\[
\begin{aligned}
& g_{u}\ge\frac12\mu_0 \omega^2|c_{u}-c_*|^2+
                    (L-K_1)\omega|e|+\frac12 |e|^2,\\
&\|\Delta R^{u}[\mathbf V]\|_\X\le C_L\big(\omega^2|c_{u}-c_*|+\omega|e|+|e|^2\big).
\end{aligned}
\]
Both inequalities hold also at zero. Take $L_*=K_1$. For
$L\ge L_*$ the first line controls $|u-\omega{}c_*|^2$ and the
second is bounded by $C_L(g_{u}+\omega\sqrt{g_{u}})$. The physical
minimizer $\omega{}c_*$ is continuous, so Lemma~\ref{lem:apriori}
applies to the full model, again with zero residual. Taking
$\delta=0$ gives uniqueness, since existence is guaranteed by
Theorem~\ref{thm:existgraph}.
\stopprf

\no\prf{thm:matrix}
First restrict the action to $u=\omega_{\delta_0}c$,
$\tfrac12 I_{n}\le c\le\tfrac32 I_{n}$, replacing $\omega$
by $\omega_{\delta_0}=\omega+\delta_0$ throughout. This is inside the original
action set since $\omega_{\delta_0}\le5/8$. Apply \eqref{eq:activeconstruction}
with
\[
\xi(c)=(c-I_{n})\gamma_0,\qquad C(c)=c,\qquad
f_{\rm act}=\tfrac12|c-I_{n}|^2+\epsilon B_*:(c-I_{n})+\epsilon f_* ,
\]
and terminal factor $\epsilon H_*$. All bounds through
\eqref{eq:Wchart} are uniform for $|\epsilon|\le1$. We claim
\begin{equation}\label{eq:smallamplitude}
            \sup_{(s,x)\in[0,T]\times\R^n}\frac{\|\mathbf V_{\delta_0}(s,x)\|_\X}{\omega_{\delta_0}(x)^2}\le C|\epsilon|.
\end{equation}
Indeed $f_{\rm act}\ge |c-I_{n}|^2/4-C|\epsilon|$. The discount
has a positive lower bound on the triangle. Under a realizing
law of the restricted field,
\[
\begin{aligned}
&\E\int_t^T \omega_{\delta_0}(X(s))^2|c(s)-I_{n}|^2\,ds
\le C\bigl[V_{\delta_0}(t,x)+C_0|\epsilon|\omega_{\delta_0}(x)^2\bigr],\\
&\|\mathbf V_{\delta_0}(t,x)\|_\X \le C\bigl[V_{\delta_0}(t,x)+C_0|\epsilon|\omega_{\delta_0}(x)^2\bigr].
\end{aligned}
\]
Here $C_0$ is chosen large and the second line uses
$|f_{\rm act}|\le C(|c-I_{n}|^2+|\epsilon|)$ and the evaluation
derivative bounds. Compare $V_{\delta_0}=B_{q_{\delta_0}}$ with $c=I_{n}$.
If $d(t)=\sup_{x\in\R^n}\|\mathbf V_{\delta_0}(t,x)\|_\X/\omega_{\delta_0}(x)^2$, the moment bound on
$\omega_{\delta_0}(X(s))^2$ and $|q_{\delta_0}(s,y)|\le d(s)\omega_{\delta_0}(y)^2$ yield
$d(t)\le C|\epsilon|+C\int_t^T d(s)\,ds$.
This proves \eqref{eq:smallamplitude}.

Interpolation with \eqref{eq:Wchart} now gives
\[
\sup_{\substack{(s,x)\in[0,T]\times\R^n\\0<\delta_0\le1/8}}
\frac{|\mathcal J V_{\delta_0}(s,x)|}{\omega_{\delta_0}(x)}=o(1)
\]
as
$\epsilon\to0$. Indeed the normalized first and second spatial
derivatives tend uniformly to zero at the chart centers.
For sufficiently small $|\epsilon|$ the free matrix minimizer
of the quadratic Hamiltonian, divided by $\omega_{\delta_0}$, lies strictly
between $\tfrac12I_{n}$ and $\tfrac32I_{n}$. Thus the restricted
solution minimizes over the full action set. Pass to the limit
as above. The action \eqref{eq:matrix-action} extends by zero
and is continuous everywhere. Completing the square, including
at $\omega=0$, gives
\[
g_{u}=\tfrac12|u-u_*|^2,\qquad
\|\Delta R^{u}[\mathbf V]\|_\X\le C\big(|u-u_*|^2+\omega|u-u_*|\big).
\]
The second bound uses \eqref{eq:widejets} for the difference
of generators. Lemma~\ref{lem:apriori} gives all assertions.
\stopprf

\step{A restriction of the control set}
There is a related consequence without a prescribed penalty.
Let $U_0\subset U$ be compact. Assume \hypref{H1} for the problem
restricted to $U_0$, with $\ell\equiv1$ on $\R^n$, and take any
structural bound $R$ on the jet of the diagonal value of that problem from
\eqref{eq:recoverchart}. The bound was derived from the data
of the restricted problem alone. Write $\mathfrak b(u)=(b(s,x,u),Q(s,x,u)/2)$,
$\zeta=(p,P)\in\R^{n}\times\mathbb S^{n}$ and assume pointwise that
\begin{equation}\label{eq:extendH}
\min_{u\in U}\bigl[\mathfrak b(u)\cdot \zeta+f^0(s,x,u)\bigr]=
H(\zeta):=\min_{u\in U_0}\bigl[\mathfrak b(u)\cdot \zeta+f^0(s,x,u)\bigr]
                      \quad (|\zeta|\le R+1).
\end{equation}
Then all graph solutions of the full problem give the restricted
field, even if actions outside $U_0$ have zero covariance.
At $\zeta=\mathfrak j V=(D_xV,D_x^2V)$ take a restricted minimizer $u_*$.
By \eqref{eq:mincoeff}, $\mathfrak b_*=\mathfrak b(u_*)=DH(\zeta)$.
For $|h|\le1$, test \eqref{eq:extendH} at $\zeta+h$ to get
\[
g_{u}=\mathfrak b(u)\cdot \zeta+f^0(s,x,u)-H(\zeta)
          \ge (\mathfrak b_*-\mathfrak b(u))\cdot h-C|h|^2
\]
by the Lipschitz gradient estimate in \eqref{eq:mincoeff}.
Taking $h$ a fixed small multiple of $\mathfrak b_*-\mathfrak b(u)$ gives
$|\mathfrak b(u)-\mathfrak b_*|^2\le Cg_{u}$. Also
$|f^0(s,x,u)-f^0(s,x,u_*)|\le g_{u}+R|\mathfrak b(u)-\mathfrak b_*|$, hence
$\|\Delta R^{u}[\mathbf V]\|_\X\le C(g_{u}+\sqrt{g_{u}})$. In
Lemma~\ref{lem:apriori} use $\omega=1$, the zero pseudometric, and
as comparison law at the same data use the restricted realizing
law itself. It has zero gap, so no approximation of the control
is needed. The proof gives $\int_{[t,T]\times\R^n\times U}g_{u}\,d\gamma=0$ and uniqueness
at the fixed data. For example one may replace $\sin x$ in
\eqref{eq:sine} by one and add an isolated action of zero drift,
zero covariance and cost $M>(1+L)(R+1)/2$. Testing $u=1/2$
verifies \eqref{eq:extendH}.

\section{Counterexamples}\label{sec:limits}
\no\leavevmode\proofanchor{thm:border}\proofanchor{prop:interval}%
\textbf{Proof of Theorem~\ref{thm:border} and Proposition~\ref{prop:interval}.}\enspace
\emph{(i)} Take $T=12$ and $L(t)=\exp(\beta(t-12))$. Fix $c>0$. Choose smooth
$0\le\chi\le1$ with $\chi=0$ up to 4, nondecreasing up to 5,
$\chi=1$ on $[17/4,5]$ and $\chi=0$ from 6 onwards. Use
\[
\lambda(t,s)=e^{-\beta(s-t)}[1+c\chi(s-t)],\qquad
           f^0(s,x,u)=L(s)u^2/2,\qquad u\in[-M,M].
\]
With $D=1+c\chi$, choose $\beta$ so large that
$\beta D-D'>0$ and $\beta^2 D-2\beta D'+D''>0$ everywhere.
After division by $L(t)$ the running weight is
$1+c\chi(s-t)$. Take a nonnegative smooth $a$ supported inside
$(17/4,19/4)$, with smooth square root and $\int_4^5 a(s)^2\,ds=1$.
Use $M>3\|a\|_\infty$. In the plane write $Jx=(-x_2,x_1)$ and set
\[
b=0,\quad \sigma(s,x,u)=\sqrt{2a(s)(M+1+u)}\,\theta(x)Jx,\qquad
Y(s)=\log|X(s)|-(M+1)\int_0^s a(v)\,dv .
\]
The smooth radial cutoff $\theta$ has compact support away from
zero and equals one on a sufficiently large annulus. For all
starts with $|Y(0)|\le1$ and all controls the equation in this
annulus is
$dY(s)=a(s)\int_{[-M,M]}u\,\rho(s,du)\,ds$ by It\^o's formula.
Indeed $D\log|x|\cdot Jx=0$ and
$(Jx)^\top D^2\log|x|Jx=1$. Taking the annulus to contain the
range given by this displacement bound with a margin prevents
exit.

Set $H_0(X(T))=\Phi(Y(T))-Y(T)^2/2$ in \eqref{eq:product}, where
$\Phi(z)=\zeta(z)z^2(z-1)^2+(1-\zeta(z))z^2/2$. 
Take $\zeta$ smooth, compactly supported, $0\le\zeta\le1$,
equal to one on $[-1,2]$. The terminal function is smooth,
including at the origin by extension by zero. The two global
minima of $\Phi$ are $0,1$, both nondegenerate.

Let $\mathscr C$ be any graph solution, expressed in the divided units.
The identities \eqref{eq:Bprofile} and \eqref{eq:wdev} hold
after this change, using $\psi/L$ and the product rule in the
latter. After time $5$ the state is fixed. For $s\ge5$ set
\[
p_0^x(\tau)=\frac{h(x)(\tau)}{L(\tau)}=[1+c\chi(T-\tau)]H_0(x),\qquad
d(s,x)=\max_{p\in\mathscr C(s,x)}[p(s)-p_0^x(s)] .
\]
By positivity of the
weights and \eqref{eq:Bprofile} at $T$,
$d\ge0$ and $|p'(s)-(p_0^x)'(s)|\le C_0d(s,x)$. Test zero effort
in \eqref{eq:wdev} with $\psi=1$. Then
$d(t,x)\le C_0\int_t^T d(s,x)\,ds$, whence $d=0$ and every
profile equals $p_0^x$. An earlier realizing occupation also has
zero effort after $5$, by subtracting \eqref{eq:Bprofile}
at $5$ from that at $T$.

For acting dates in $[4,5]$ all remaining costs through $5$
and the terminal payment have weight one, since $T-5=7$.
Thus $p'(s)=0$ for every label at $4<s<5$. Equality and
inequality in \eqref{eq:wdev} with cut $5$ give ordinary
optimality for the running cost $u^2/2$ and terminal cost $H_0$.
For $Y(4)=y$ its minimum is
\begin{equation}\label{eq:short-hopf}
             \min_{z\in\R}\bigl[\Phi(z)-yz+y^2/2\bigr]
\end{equation}
when $|y|$ is sufficiently small. In fact
$\int_4^5\int_{[-M,M]}u^2\,\rho(s,du)\,ds\ge [Y(5)-y]^2$ pathwise.
Equality is attained for any minimizing endpoint near 0 or 1
by $u(s)=a(s)(z-y)$. Compactness of sublevels excludes other
minima for small $|y|$. The two local minimum values have
derivatives 0 and $-1$ at zero, so there is a unique minimizing
endpoint $z(y)$ near zero on the left and near one on the right.
Equality in the energy bound fixes the entire action in either
case, path by path.

Write $x_y=(e^y,0)$. At $x_0$ only $Y(5)=0,1$ are optimal.
Equality in the pathwise energy estimate
requires $u(s)=a(s)Y(5)$ almost everywhere on each path, with
no dispersion within the relaxed action. Their profiles therefore
belong to the segment between zero and
\begin{equation}\label{eq:profilejump}
p_+(\tau)=\frac12\int_4^5 [1+c\chi(s-\tau)]a(s)^2\,ds
                            -\frac12[1+c\chi(T-\tau)] .
\end{equation}
For small nonzero $y$ there is a single profile at $(4,x_y)$.
Replace $a^2$ by $[z(y)-y]^2a^2$ and $-1/2$ by
$\Phi(z(y))-z(y)^2/2$ in \eqref{eq:profilejump}. Its one-sided
limits are zero and $p_+$, with $p_+(0)=c/2$ and $p_+(4)=0$.
Hence a continuous equilibrium is impossible by
Theorem~\ref{thm:existgraph}. The covariance is affine in $u$
and the action Hessian of the Hamiltonian is $L(s)>0$.

For an $(N,\epsilon)$ approximation $w$ in the original units, let $\pr$
realize a profile in $\Rs_{N,\epsilon}[w](v,x)$, $v<4$. On $[v,4]$ the state
is constant and $\lambda(v,s)L(s)=L(v)$. Setting $\rho(s)=\delta_0$ there
leaves the continuation term in \eqref{eq:RN} unchanged. Thus \eqref{eq:setsN} gives
\[
\E^{\pr}\!\int_v^4 S_N(s-v)\!\int_{[-M,M]}u^2\,\rho(s,du)\,ds
\le \frac{2\epsilon(1+|x|)}{NL(v)}
\le \frac{C\epsilon(1+|x|)}{N}.
\]
At $v=T_i<4$ the left-hand side is the expected squared effort on
$[T_i,T_{i+1}\wedge4]$ given the history before sampling the plan,
by independence of the waiting time. For $T_0=t<4$,
sum over $i\ge0$ with $T_i<4$. Since $\nu_N\le N\alpha_+$, the expected
total before $4$ is at most $C\epsilon(1+|x|)(\alpha_+T+1/N)\to0$.
Now \eqref{eq:Bprofile} at $4$ puts every earlier profile
in the segment above and gives the stated one-sided limits.

Fix $t\le4$, $0<\alpha<1$. For each small $\delta>0$, along the defining
sequence the fields at $x_{\pm \delta}$ converge in divided units to
the respective unique profiles. Their evaluations at zero
straddle $\alpha c/2$. Continuity gives that value at some intermediate
state in every sufficiently late approximation. Send $\delta$ to
zero and extract a subsequence with the selected points
$z_j=(t,x_{y_j})\to(t,x_0)$. In the original units,
$w_j(z_j)\in\Rs_{N_j,\epsilon_j}[w_j](z_j)$ by \eqref{eq:coS}.
Thus the limit of $w_j(z_j)/L$ belongs to $\mathscr C(t,x_0)$
in divided units. The segment bound identifies it as $\alpha p_+$.
Closedness adds the endpoints, proving \eqref{eq:filled}.

\step{(ii) The uniform guarantee}
Write $L(\tau)=\lambda(\tau,T)$. Under \eqref{eq:mult} the
discount equals $L(\tau)/L(s)$. Dividing by $L(\tau)$ gives
common running and terminal costs $f^0/L(s),H_0$.
The common evaluation \eqref{eq:common} at $T$ forces all evaluations on $[0,t]$
at a start to coincide. For that single continuous function
\eqref{eq:common} gives the supersolution inequality and \eqref{eq:direct}
gives the subsolution inequality of the ordinary Bellman
equation. The ordinary value provides both tests by dynamic
programming and compactness. Scalar comparison gives uniqueness.

Conversely, failure of \eqref{eq:mult} gives $t<s<T$ with
$L(t)-\lambda(t,s)L(s)\ne0$. Take $U=[1/2,1]$ and set
\begin{equation}\label{eq:tie}
\begin{gathered}
c(u)=2u-u^2,\qquad k(s)=e^{-(T-s)/2},\qquad
b(s,x,u)=\tfrac12 c(u)\cos x,\\
\sigma(s,x,u)=(1-u,\sqrt{c(u)}(\sin(x/2)-\cos(x/2))),\quad
Q(s,x,u)=1-c(u)\sin x,\\
f^0(s,x,u)=-\tfrac12 c(u) k(s)L(s),\quad H_0(x)=\sin x .
\end{gathered}
\end{equation}
The ordinary cost has second derivative $k(s)L(s)>0$. Since
$\LL^{u}\sin x=(c(u)-\sin x)/2$, every smooth schedule $\alpha$
gives a classical continuation
\[
\Theta(\tau,v,x)=L(\tau)k(v)\sin x+
\tfrac12\int_v^T c(\alpha(\ell))k(\ell)
          [L(\tau)-\lambda(\tau,\ell)L(\ell)]\,d\ell .
\]
Its residual at $u=\alpha(v)$ vanishes, and at $\tau=v$ the
residual vanishes for every action. Choose two interior
schedules differing by a nonnegative bump near $s$ where the
bracket for $\tau=t$ has fixed strict sign. Since $c$ is strictly
increasing there, the current values at $t$ differ.

By Theorem~\ref{thm:existgraph}(ii) the two fields give distinct
singleton graphs. Conversely, under \eqref{eq:mult} use the
multiplicative extension. Division by $L$ makes each profile
constant, and \eqref{eq:wdev} at $T$ forces ordinary optimality.
Theorem~\ref{thm:existgraph}(i) covers any other extension.
\stopprf

\medskip\no\prf{thm:boundary}
Use $T=1$, \eqref{eq:mixdisc} and write
\begin{equation}\label{eq:angle}
\begin{gathered}
L(\tau)=\lambda(\tau,1),\quad
g(\tau)=(1+e^{1-\tau})^{-1},\quad
\theta(\tau)=\frac{g(\tau)-g(0)}{g'(0)},\quad
\gamma(s)=g'(0)\sinh(1-s),\\
\frac{\lambda(\tau,s)L(s)}{L(\tau)}
  =1+\gamma(s)[\theta(\tau)-\theta(s)].
\end{gathered}
\end{equation}
The last identity follows by writing the left side as an
affine function of $g(\tau)$ and inserting $\tau=s$.

\step{The limiting problem}
Use coordinates $(x,y)$, and put
$H=\tanh x$, $k=H'$, $K=k^2$. Take $H_0(x,y)=H(x)$,
\[
b(s,x,y,u)=(H+u,0),\qquad \sigma=\operatorname{diag}(1,0),
\qquad f^0(s,x,y,u)=L(s)(u^2/2-k u).
\]
Then $\LL_0=H\partial_x+\tfrac12\partial_{xx}$ satisfies
$\LL_0H=0$. The field $\Theta(\tau,s,x,y)=L(\tau)H(x)$ solves \eqref{eq:ehjb}
with action zero and is unique by Corollary~\ref{cor:occ}(i).
The same argument works with any independent constant noise
in $y$. The construction below changes the drift in $y$ as
well. All examples are ordinary product costs.

\step{A local identity}
For a small constant $d>0$, set
\[
v(z)=d\cos z,\quad D_0=\sqrt{12},\quad w(z)=-4v(z)+D_0v'(z),
\quad B=7D_0/\gamma(0).
\]
Fix a small $s_0>0$. For $0\le s<s_0$ put $r=s_0-s$ and
\[
D=K'/k=-4Hk,\qquad E=\LL_0K/K=6H^2-2,\qquad
C=Bv'+r^2Dv .
\]
Define $d_1,\ell$ as functions of $(s,x,z)$ by
\begin{equation}\label{eq:twobytwo}
\begin{aligned}
d_1v'+\ell v''&=3v+\theta'(s)w-rEv+C^2/2,\\
d_1w'+\ell w''&=2w-rEw+r^2DCw+BCw'-\gamma(s)(C+rC^2/2).
\end{aligned}
\end{equation}
The determinant is $-D_0d^2$. Divide both equations by $d$.
As $s_0,d\downarrow0$, the solutions converge uniformly to
$(D_0,1)$. In fact $\theta'(0)=1$ and
\[
D_0v'+v''=3v+w,\qquad D_0w'+w''=2w-7D_0v'.
\]
The divided matrix has bounded inverse uniformly in the phase.
Fix $s_0,d$ small enough that $\ell\ge1/2$ and $|rkC|<1/2$.
All derivatives of these coefficients are bounded up to $r=0$.
For specific choices one can take $s_0=10^{-3},d=10^{-6}$.
Indeed $B<110$, $|C|\le111d$, $|D|,|E|\le4$,
$|\theta'-1|\le2s_0$ and $|\gamma-\gamma(0)|\le0.32s_0$.
In the divided system the deviations of the two right sides
from their limits are bounded by $0.027$ and $0.17$,
respectively, using $|w|,|w'|\le8d$. Each component of the
solution changes by at most $(8\cdot0.027+0.17)/D_0<1/8$.

For a scale $\varepsilon>0$ and phase $\psi$, use
$z=y/\varepsilon+\psi$, $\Delta(\tau,s)=\theta(\tau)-\theta(s)$.
On this interval consider the formal field and operator
\begin{equation}\label{eq:singtrial}
\begin{cases}
\ds\Psi(\tau,s,x,y)/L(\tau) =H+K[r^3v+\Delta(\tau,s) r^2w],\\
\ns\ds \LL^{u} =\LL_0+u\partial_x+
\varepsilon\left(\frac{d_1}{r}+\frac{B u}{r^2 k}\right)\partial_y +\frac{\varepsilon^2\ell}{r}\partial_{yy}.
\end{cases}
\end{equation}
We use these formulas solely to obtain a pointwise identity.
No process with singular coefficients needs to be constructed.
For the scalar residual write
\[
R^{u}[\Psi](\tau,s,x,y)
=\Psi_s+\LL^{u}\Psi+F(s,x,y,u)(\tau).
\]
Substitution gives $R^{u}[\Psi](\tau,s,x,y)/L(\tau)
=R_0(u)+\Delta(\tau,s)R_1(u)$, where
\begin{align*}
R_0(u)&=\tfrac12u^2+rkCu+r^2 K
(-3v-\theta'w+rEv+d_1v'+\ell v'')
         =\tfrac12(u+rkC)^2,\\
R_1(u)&=rK(-2w+rEw+d_1w'+\ell w'')
  +u(r^2K'w+B k w')+\gamma(s)(u^2/2-k u).
\end{align*}
The second equation in \eqref{eq:twobytwo} gives $R_1(-rkC)=0$.

\step{Smooth approximations}
Let $0<h<s_0/2$, $\varepsilon=h^4$ and $\chi=\chi_0(r/h)$,
where $\chi_0$ is a smooth function taking values in $[0,1]$,
zero on $(-\infty,1]$ and one on $[2,\infty)$. Set
\[
R_h=h+(r-h)\chi,\qquad
(d_h,\ell_h)=\chi(d_1,\ell)+(1-\chi)(D_0,1),
\]
using only the second term when $\chi=0$. Use $r=s_0-s$
on all of $[0,T]$. In \eqref{eq:singtrial} multiply both oscillating
terms by $\chi$ to obtain $\Psi_h$, and use the smooth generator
\[
\LL_h^{u}=\LL_0+u\partial_x+
\varepsilon\left[\frac{d_h}{R_h}+
         \frac{B u}{R_h^2(k+h)}\right]\partial_y
         +\frac{\varepsilon^2\ell_h}{R_h}\partial_{yy}.
\]
The added drift and diffusion factor are bounded respectively
by $C_1 h$ and $C_1 h^{7/2}$ because $R_h\ge h$. The factor is
$\varepsilon\sqrt{2\ell_h/R_h}$ and is bounded away from zero
for each fixed $h$. Write $R_{0h},R_{1h}$ for the two residual
coefficients with the unchanged costs. The minimizing action is
\[
u_h=-\chi\left[r^3 K'v+
               \frac{B r^3K}{R_h^2(k+h)}v'\right].
\]
It lies in the interior for small $h$. We claim that
\begin{equation}\label{eq:cutres}
m_h=R_{0h}(u_h),\qquad n_h=R_{1h}(u_h),\qquad
                 \|m_h\|_\infty+\|n_h\|_\infty\le C_1 h .
\end{equation}
For $r\ge2h$ the only change in either residual is the
replacement of $K/k$ by $K/(k+h)$ in the controlled $y$-term.
The difference is at most $h$. The minimizing action changes
by $O(h)$ and $R_1$ is uniformly Lipschitz in $u$. For $h<r<2h$
the factors $r^3\chi,r^2\chi$ have time derivatives of orders
$h^2,h$. We also have $|u_h|\le C_1 h$, $K/(k+h)\le k$,
$R_h\ge h$. Substitution gives bounds $C_1 h^2,C_1 h$ for the
two residuals at $u_h$. When $r\le h$ the two vanish there.
This proves \eqref{eq:cutres}.

\step{Exact correction with unchanged action differences}
Solve the scalar terminal problem
\begin{equation}\label{eq:corr}
\left\{\begin{aligned}
&(\partial_s+\LL_h^{u_h}+\gamma\theta')\zeta_h=-n_h+\gamma m_h,\\
&\zeta_h(1,x,y)=0,
\end{aligned}\right.
\qquad c_h=\theta'\zeta_h-m_h .
\end{equation}
For fixed $h$ all coefficients and sources are smooth bounded
with bounded derivatives. The stochastic representation with
the bounded potential gives a smooth solution and
$\|\zeta_h\|_\infty+\|c_h\|_\infty\le C_2 h$. For instance,
spatial smoothness follows by differentiating the stochastic
flow, with constants allowed to depend on $h$, and time
regularity follows from the equation. Take
\[
\begin{aligned}
\Theta_h(\tau,s,x,y)&=\Psi_h(\tau,s,x,y)
            +L(\tau)\Delta(\tau,s)\zeta_h(s,x,y),\\
f_h^0(s,x,y,u)&=f^0(s,x,y,u)+L(s)c_h(s,x,y).
\end{aligned}
\]
The divided current residual is now $R_{0h}(u)-m_h=
(u-u_h)^2/2$. The second coefficient at $u_h$ equals
$n_h+(\partial_s+\LL_h^{u_h})\zeta_h+\gamma c_h=0$ by
\eqref{eq:corr}. Thus the corrected fields solve
\eqref{eq:ehjb} exactly with the original terminal field.
The drift is affine and $Q_h$ is action independent and
uniformly positive for each $h$. Corollary~\ref{cor:occ}(i)
gives uniqueness. Its domination constant need not stay bounded.
For example at $x=0$, $r=2h$, the ratio of the controlled
$y$-drift coefficient to the $y$-diffusion factor is of
order $h^{-3/2}$.

Finally $\Delta(s,s)=0$, so the correction does not change the
diagonal. At the prescribed start one gets
\[
          V_h(0,0,0)=L(0)s_0^3d\cos\psi,\qquad V(0,0,0)=0 .
\]
Varying $\psi$ proves both assertions about limits.
Multiplying all running and terminal costs by the same fixed
positive constant $(L(0)s_0^3d)^{-1}$ normalizes this interval
of limiting values to $[-1,1]$ without changing any control.
\stopprf


\begin{thebibliography}{99}

\bibitem{BHWZ}
E. Bayraktar, Y.-J. Huang, Z. Wang, and Z. Zhou,
\dlink{10.1287/moor.2023.0209}{\emph{Relaxed equilibria for
time-inconsistent Markov decision processes}}, Math. Oper. Res.,
\textbf{50} (2025), 2666--2687.

\bibitem{BKM}
T. Bj\"ork, M. Khapko, and A. Murgoci,
\dlink{10.1007/s00780-017-0327-5}{\emph{On time-inconsistent stochastic
control in continuous time}},
Finance Stoch., \textbf{21} (2017), 331--360.

\bibitem{BKT}
B. Bouchard, N. El Karoui, and N. Touzi,
\dlink{10.1214/105051605000000593}{\emph{Maturity randomization
for stochastic control problems}}, Ann. Appl. Probab.,
\textbf{15} (2005), 2575--2605.
Preprint \href{https://arxiv.org/abs/math/0602462}{arXiv:math/0602462}.

\bibitem{BDoG}
W. D. Bradford, P. Dolan, and M. M. Galizzi,
\dlink{10.1007/s11166-019-09298-1}{\emph{Looking ahead: Subjective
time perception and individual discounting}},
J. Risk Uncertain., \textbf{58} (2019), 43--69.

\bibitem{Brunick}
G. Brunick, \dlink{10.1007/s00440-011-0398-8}{\emph{Uniqueness
in law for a class of degenerate diffusions with continuous covariance}},
Probab. Theory Related Fields, \textbf{155} (2013), 265--302.
Preprint \href{https://arxiv.org/abs/1105.1821}{arXiv:1105.1821}.

\bibitem{CGPT}
P. Cardaliaguet, P. J. Graber, A. Porretta, and D. Tonon,
\dlink{10.1007/s00030-015-0323-4}{\emph{Second order mean field games
with degenerate diffusion and local coupling}},
NoDEA Nonlinear Differential Equations Appl., \textbf{22} (2015),
1287--1317.
Preprint \href{https://arxiv.org/abs/1407.7024}{arXiv:1407.7024}.

\bibitem{CIL}
M. G. Crandall, H. Ishii, and P.-L. Lions,
\dlink{10.1090/S0273-0979-1992-00266-5}{\emph{User's guide to viscosity
solutions of second order partial differential equations}},
Bull. Amer. Math. Soc. (N.S.), \textbf{27} (1992), 1--67.

\bibitem{EKT}
N. El Karoui and X. Tan, \emph{Capacities, measurable selection
and dynamic programming. Part II. Application in stochastic
control problems}, \href{https://arxiv.org/abs/1310.3364}{arXiv:1310.3364} (2013).

\bibitem{EP}
I. Ekeland and T. A. Pirvu,
\dlink{10.1007/s11579-008-0014-6}{\emph{Investment and consumption
without commitment}}, Math. Financ. Econ.,
\textbf{2} (2008), 57--86.

\bibitem{IZ}
M. {\.I}\c{s}eri and J. Zhang,
\dlink{10.1090/tran/9255}{\emph{Set values for mean field games}},
Trans. Amer. Math. Soc., \textbf{377} (2024), 7117--7174.
Preprint \href{https://arxiv.org/abs/2107.01661}{arXiv:2107.01661}.

\bibitem{IZH}
M. {\.I}\c{s}eri and J. Zhang,
\emph{Set valued Hamilton--Jacobi--Bellman equations},
Ann. Probab., to appear,
\href{https://arxiv.org/abs/2311.05727}{arXiv:2311.05727}.

\bibitem{Kechris}
A. S. Kechris,
\dlink{10.1007/978-1-4612-4190-4}{\emph{Classical Descriptive Set
Theory}}, Graduate Texts in Mathematics, vol.~156, Springer,
New York, 1995.

\bibitem{Krylov}
N. V. Krylov,
\dlink{10.1070/IM1973v007n03ABEH001971}{\emph{On the selection of a
Markov process from a system of processes and the construction of
quasi-diffusion processes}}, Math. USSR-Izv., \textbf{7} (1973),
691--709.

\bibitem{KrylovTime}
N. V. Krylov,
\emph{On diffusion processes with drift in $L_{d+1}$},
\href{https://arxiv.org/abs/2102.11465}{arXiv:2102.11465}
(2021).

\bibitem{LPJ}
Q. Lei and C. S. Pun,
\dlink{10.1016/j.jde.2023.02.025}{\emph{Nonlocal fully nonlinear
parabolic differential equations arising in time-inconsistent
problems}}, J. Differential Equations, \textbf{358} (2023), 339--385.

\bibitem{LPG}
Q. Lei and C. S. Pun,
\dlink{10.1111/mafi.12420}{\emph{Nonlocality, nonlinearity, and
time inconsistency in stochastic differential games}},
Math. Finance, \textbf{34} (2024), 190--256.

\bibitem{LP}
Q. Lei and C. S. Pun,
\emph{On the well-posedness of Hamilton--Jacobi--Bellman equations
of the equilibrium type},
\href{https://arxiv.org/abs/2307.01986v2}{arXiv:2307.01986v2} (2026).

\bibitem{LMW}
Q. L\"u, B. Ma, and H. Wang,
\emph{Global well-posedness of fully nonlinear equilibrium HJB equations},
\href{https://arxiv.org/abs/2612.24784v1}{arXiv:2612.24784v1} (2026).

\bibitem{MY}
H. Mei and J. Yong,
\dlink{10.1051/cocv/2018051}{\emph{Equilibrium strategies for
time-inconsistent stochastic switching systems}},
ESAIM Control Optim. Calc. Var., \textbf{25} (2019), article~64.

\bibitem{Trevisan}
D. Trevisan, \dlink{10.1214/16-EJP4453}{\emph{Well-posedness
of multidimensional diffusion processes with weakly differentiable
coefficients}}, Electron. J. Probab., \textbf{21} (2016), paper~22.
Preprint \href{https://arxiv.org/abs/1507.01357}{arXiv:1507.01357}.

\bibitem{WY}
H. Wang and J. Yong,
\dlink{10.1051/cocv/2021027}{\emph{Time-inconsistent stochastic
optimal control problems and backward stochastic Volterra integral
equations}}, ESAIM Control Optim. Calc. Var., \textbf{27} (2021),
article~22.

\bibitem{WYZ}
H. Wang, J. Yong, and C. Zhou,
\dlink{10.1016/j.matpur.2024.103603}{\emph{Optimal controls for
forward--backward stochastic differential equations:
Time-inconsistency and time-consistent solutions}},
J. Math. Pures Appl., \textbf{190} (2024), article~103603.

\bibitem{WYZZ}
Z. Wang, X. Yu, J. Zhang, and Z. Zhou,
\emph{Equilibrium under time-inconsistency. A new existence theory
by vanishing entropy regularization},
\href{https://arxiv.org/abs/2603.10321}{arXiv:2603.10321} (2026).

\bibitem{WYY}
Q. Wei, J. Yong, and Z. Yu,
\dlink{10.1137/16M1079415}{\emph{Time-inconsistent recursive
stochastic optimal control problems}},
SIAM J. Control Optim., \textbf{55} (2017), 4156--4201.

\bibitem{Yong}
J. Yong,
\dlink{10.3934/mcrf.2012.2.271}{\emph{Time-inconsistent optimal control
problems and the equilibrium HJB equation}},
Math. Control Relat. Fields, \textbf{2} (2012), 271--329.

\end{thebibliography}
\end{document}